\documentclass[preprint]{elsarticle}

\usepackage[bookmarks=true,colorlinks=true,linkcolor=blue]{hyperref}

\usepackage{amsmath,amssymb,mathabx,mathtools}
\usepackage{graphicx,esint,ulem}

\biboptions{sort&compress}
\usepackage[usenames,dvipsnames,svgnames,table]{xcolor}

\usepackage{color}
\definecolor{jwbGreen}{rgb}{0, .6, 0}
\definecolor{jbaPurple}{HTML}{6600FF}
\definecolor{purple}{rgb}{.7, 0., .8}

\usepackage{calc}
\usepackage[margin=1.in]{geometry}

\usepackage{fancyvrb}

\usepackage[most]{tcolorbox}
\usepackage[ntheorem]{empheq}

\newtcbox{\mymath}[1][]{%
	nobeforeafter, math upper, tcbox raise base,
	enhanced, colframe=blue!60!black,
	colback=blue!20, boxrule=1pt,
	#1}

\usepackage{algorithm,algpseudocode}
\usepackage{algorithmicx}
\algrenewcommand\alglinenumber[1]{\footnotesize #1:} 

\usepackage{tcolorbox}
\usepackage[english]{babel}
\usepackage{amsmath}
\usepackage{amsfonts}
\usepackage{fullpage}
\usepackage{graphicx}
\usepackage{setspace}
\usepackage{float}
\usepackage{comment}
\usepackage{tabu}

\usepackage{multirow}

\usepackage{mdframed}

\allowdisplaybreaks

\usepackage{tikz}

\newcommand{\citeCount}[1]{}

\newcommand{\bogus}[1]{{}}

\usepackage{cleveref}
\crefformat{equation}{(#2#1#3)}
\crefformat{figure}{#2#1#3}
\crefformat{section}{#2#1#3}
\crefformat{appendix}{#2#1#3}

\newcommand{\mni}{\medskip\noindent}

\newcommand{\shadedBoxWithShadow}[3]{\begin{empheq}[box={\mymath[colback=#2!20,colframe=#2!60!black,drop lifted shadow, sharp corners]}]{#1} #3\end{empheq}}

\renewcommand{\Im}{{\rm Im}}
\renewcommand{\Re}{{\rm Re}}

\newcommand{\p}{\partial}

\newcommand{\f}[2]{\frac{#1}{#2}}

\def\ba#1\ea{\begin{align}#1\end{align}}

\def\bas#1\eas{\begin{align*}#1\end{align*}}

\def\bat#1\eat{\begin{alignat}{3}#1\end{alignat}}

\def\bats#1\eats{\begin{alignat*}{3}#1\end{alignat*}}

\newcommand{\bse}{\begin{subequations}}
\newcommand{\ese}{\end{subequations}}

\newcommand{\dx}{\Delta x}

\newcommand{\eqdef}{\overset{{\rm def}}{=}}

\newcommand{\fv}{\mathbf{ f}}
\newcommand{\gv}{\mathbf{ g}}

\newcommand{\mv}{\mathbf{ m}}

\newcommand{\xv}{\mathbf{ x}}
\newcommand{\yv}{\mathbf{ y}}
\newcommand{\zv}{\mathbf{ z}}
\newcommand{\Av}{\mathbf{ A}}
\newcommand{\Bv}{\mathbf{ B}}

\newcommand{\Dv}{\mathbf{ D}}

\newcommand{\Lv}{\mathbf{ L}}
\newcommand{\Mv}{\mathbf{ M}}

\newcommand{\Uv}{\mathbf{ U}}
\newcommand{\Vv}{\mathbf{ V}}

\newcommand{\half}{\frac{1}{2}}

\newcommand{\Real}{{\mathbb R}}

\newcommand{\Complex}{{\mathbb C}}

\newcommand{\Bc}{{\mathcal B}}

\newcommand{\Ec}{{\mathcal E}}

\newcommand{\Phiv}{\boldsymbol{\Phi}}

\newcommand{\Chiv}{\boldsymbol{\Chiv}}

\newcommand{\grad}{\nabla}

\newcommand{\eps}{\epsilon}

\newcommand{\Log}{\operatorname{Log}}

\newcommand{\Dpx}{D_{+x}}
\newcommand{\Dmx}{D_{-x}}
\newcommand{\Dzx}{D_{0x}}

\newcommand{\ssf}{\scriptscriptstyle}

\newcommand{\lamx}{\lambda_x}
\newcommand{\lamy}{\lambda_y}
\newcommand{\lamz}{\lambda_z}

\DeclareMathOperator{\sign}{sign}

\newcommand{\mHat}{\hat m}

\newcommand{\gammad}{\gamma_d}

\newcommand{\spectrum}{\Lambda}

\newcommand{\mTilde}{\tilde{m}}

\newcommand{\phix}{X}
\newcommand{\phiy}{Y}

\newcommand{\mx}{m_x}
\newcommand{\my}{m_y}
\newcommand{\mz}{m_z}

\newcommand{\mHatx}{\mHat_x}
\newcommand{\mHaty}{\mHat_y}
\newcommand{\mHatz}{\mHat_z}

\newcommand{\mTildex}{\mTilde_x}%
\newcommand{\mTildey}{\mTilde_y}%
\newcommand{\mTildez}{\mTilde_z}%

\newcommand{\gammat}{\tilde{\gamma}}

\usepackage{xargs}

\usepackage{todonotes}

\definecolor{jwbGreen}{rgb}{0, .6, 0}
\definecolor{jbaPurple}{HTML}{6600FF}
\definecolor{purple}{rgb}{.7, 0., .8}
\definecolor{pinegreen}{rgb}{0.0, 0.47, 0.44}

\newlength{\tfwidth}
\newlength{\tfheight}
\newlength{\tfxa}
\newlength{\tfxb}
\newlength{\tfya}
\newlength{\tfyb}
\newcommand{\trimFigWithBox}[6]{%
\setlength\fboxsep{0pt}%
\setlength\fboxrule{1.0pt}
\fbox{\includegraphics[width=#2, clip, trim=#3 #4 #5 #6]{#1}}%
}
\newcommand{\trimFigNoBox}[6]{%
\setlength\fboxsep{1pt}
\setlength\fboxrule{0.0pt}
\fbox{\includegraphics[width=#2, clip, trim=#3 #4 #5 #6]{#1}}%
}
\newcommand{\trimFigHeightWithBox}[6]{%
\setlength\fboxsep{0pt}%
\setlength\fboxrule{1.0pt}
\fbox{\includegraphics[height=#2, clip, trim=#3 #4 #5 #6]{#1}}%
}
\newcommand{\trimFigHeightNoBox}[6]{%
\setlength\fboxsep{1pt}
\setlength\fboxrule{0.0pt}
\fbox{\includegraphics[height=#2, clip, trim=#3 #4 #5 #6]{#1}}%
}

\newsavebox\figBox

\newcommand{\trimw}[6]{%
\sbox\figBox{\includegraphics{#1}}
\setlength{\tfwidth}{\the\wd\figBox}
\setlength{\tfheight}{\the\ht\figBox}
\setlength{\tfxa}{\tfwidth*\real{#3}}%
\setlength{\tfxb}{\tfwidth*\real{#4}}%
\setlength{\tfya}{\tfheight*\real{#5}}%
\setlength{\tfyb}{\tfheight*\real{#6}}%
\trimFigNoBox{#1}{#2}{\tfxa}{\tfya}{\tfxb}{\tfyb}%
}

\newcommand{\trimwb}[6]{%

\sbox\figBox{\includegraphics{#1}}
\setlength{\tfwidth}{\the\wd\figBox}
\setlength{\tfheight}{\the\ht\figBox}
\setlength{\tfxa}{\tfwidth*\real{#3}}%
\setlength{\tfxb}{\tfwidth*\real{#4}}%
\setlength{\tfya}{\tfheight*\real{#5}}%
\setlength{\tfyb}{\tfheight*\real{#6}}%
\trimFigWithBox{#1}{#2}{\tfxa}{\tfya}{\tfxb}{\tfyb}%
}

\newcommand{\trimh}[6]{%
\sbox\figBox{\includegraphics{#1}}
\setlength{\tfwidth}{\the\wd\figBox}
\setlength{\tfheight}{\the\ht\figBox}
\setlength{\tfxa}{\tfwidth*\real{#3}}%
\setlength{\tfxb}{\tfwidth*\real{#4}}%
\setlength{\tfya}{\tfheight*\real{#5}}%
\setlength{\tfyb}{\tfheight*\real{#6}}%
\trimFigHeightNoBox{#1}{#2}{\tfxa}{\tfya}{\tfxb}{\tfyb}%
}

\newcommand{\trimhb}[6]{%

\sbox\figBox{\includegraphics{#1}}
\setlength{\tfwidth}{\the\wd\figBox}
\setlength{\tfheight}{\the\ht\figBox}
\setlength{\tfxa}{\tfwidth*\real{#3}}%
\setlength{\tfxb}{\tfwidth*\real{#4}}%
\setlength{\tfya}{\tfheight*\real{#5}}%
\setlength{\tfyb}{\tfheight*\real{#6}}%
\trimFigHeightWithBox{#1}{#2}{\tfxa}{\tfya}{\tfxb}{\tfyb}%
}
\newcommandx{\figByHeight}[9][5=0, 6=0, 7=0, 8=0,9=]{
\draw (#1,#2) node[anchor=south west,xshift=-16pt,yshift=-4pt] {\trimh{#3}{#4}{#5}{#6}{#7}{#8}};}
\newcommandx{\figByHeightb}[9][5=0, 6=0, 7=0, 8=0,9=]{
\draw (#1,#2) node[anchor=south west,xshift=-16pt,yshift=-4pt] {\trimhb{#3}{#4}{#5}{#6}{#7}{#8}};}

\newcommandx{\figByHeightWithLabel}[9][5=0, 6=0, 7=0, 8=0,9=]{
\draw (#1,#2) node[anchor=south west,xshift=-16pt,yshift=-4pt] {\trimh{#3}{#4}{#5}{#6}{#7}{#8}} node[draw=white,fill=white,inner sep=1pt,anchor=south west] {#9};}
\newcommandx{\figByHeightWithLabelb}[9][5=0, 6=0, 7=0, 8=0,9=]{
\draw (#1,#2) node[anchor=south west,xshift=-16pt,yshift=-4pt] {\trimhb{#3}{#4}{#5}{#6}{#7}{#8}} node[draw=white,fill=white,inner sep=1pt,anchor=south west] {#9};}

\newcommandx{\figByWidth}[9][5=0, 6=0, 7=0, 8=0,9=]{
\draw (#1,#2) node[anchor=south west,xshift=-16pt,yshift=-4pt] {\trimw{#3}{#4}{#5}{#6}{#7}{#8}};}
\newcommandx{\figByWidthb}[9][5=0, 6=0, 7=0, 8=0,9=]{
\draw (#1,#2) node[anchor=south west,xshift=-16pt,yshift=-4pt] {\trimwb{#3}{#4}{#5}{#6}{#7}{#8}};}

\newcommandx{\figByWidthWithLabel}[9][5=0, 6=0, 7=0, 8=0,9=]{
\draw (#1,#2) node[anchor=south west,xshift=-16pt,yshift=-4pt] {\trimw{#3}{#4}{#5}{#6}{#7}{#8}} node[draw=white,fill=white,inner sep=1pt,anchor=south west] {#9};}
\newcommandx{\figByWidthWithLabelb}[9][5=0, 6=0, 7=0, 8=0,9=]{
\draw (#1,#2) node[anchor=south west,xshift=-16pt,yshift=-4pt] {\trimwb{#3}{#4}{#5}{#6}{#7}{#8}} node[draw=white,fill=white,inner sep=1pt,anchor=south west] {#9};}

\begin{document}
	
	\begin{frontmatter}
		\title{Notes on Eigenvalue Problems Associated with a Wave Equation on Open Domains}

		\author[rpi]{Jeffrey W.~Banks\fnref{DOE}}
		\ead{banksj3@rpi.edu}
		
		\author[rpi]{William D.~Henshaw\corref{cor}\fnref{NSFgrants}}
		\ead{henshw@rpi.edu}
		
		\author[rpi]{Ngan~Le\fnref{NSFgrants}}
		\ead{leb2@rpi.edu}
		
		\author[rpi]{Donald~W.~Schwendeman\fnref{NSFgrants}}
		\ead{schwed@rpi.edu}

		\address[rpi]{Department of Mathematical Sciences, Rensselaer Polytechnic Institute, Troy, NY 12180, USA}
		
		\cortext[cor]{Corresponding author}

		\fntext[NSFgrants]{Research supported by the National Science Foundation under grants DMS-1519934 and DMS-1818926.}

		\begin{abstract}
			This note contains a brief discussion of eigenvalue problems associated with the wave equation on open domains. 
			These eigenvalue problems play an important role in understanding the stability of numerical schemes for solving the wave equation, 
			as well as the convergence theory of the WaveHoltz algorithm for solving Helmholtz problems. 
			We consider continuous problems on infinite or semi-infinite domains subject to a far field condition such as the Sommerfeld radiation condition. 
			For numerical simulations, unbounded domains are often truncated using absorbing boundary conditions (ABCs) or radiation boundary conditions (RBCs). 
			Thus, we also consider associated eigenvalue problems for these bounded domains subject to RBCs, and
			their discrete counterparts using finite difference approximations. 
			Some of the continuous problems are shown to have no finite eigenvalues whereas the discrete versions always have eigenvalues.
			Energy estimates for the wave equation on domains with open boundaries are also given.
			These estimates show that the energy generally decays for problems on open domains, and for problems on bounded domains with RBCs.
			This implies that, in general, the eigenvalues are expected to lie in a certain half of the complex plane.
		\end{abstract}
		
		
	\end{frontmatter}

	\tableofcontents

	\clearpage


\section{Introduction} \label{sec:introduction}

Eigenvalue problems arise in a large number of engineering and scientific disciplines. 
They are fundamental for simplifying the complexity of a system and useful for the modeling and analysis of physical phenomena including the long time stability and resonant behavior of dynamical systems. 
For instance, after a spatial discretization of a time-dependent PDE problem, e.g., using finite difference or finite element methods, 
one may end up with a system of ODEs of the form $\yv' = A\yv+ \fv(t)$, where $A$ is a square matrix. 
The eigenvalues, $\lambda$, of the matrix $A$ can be helpful in understanding the dynamical behavior of solutions and the stability of the numerical scheme.
The eigenvalues can also be used in determining the maximum stable time-step when an ODE solver is used.
Moreover, if $A$ has an eigenvalue decomposition $A = R \Lambda R^{-1}$, 
the system can be decoupled into scalar ODEs by the change of variables $\zv=R^{-1}\yv$, simplifying the problem significantly since each mode can be treated separately.
The study of the eigenvalue problem for the wave equation on closed domains with Dirichlet and Neumann boundary conditions is classical and appears in
standard textbooks~\cite{StraussBook2007,Haberman}. There are in general an infinite number of discrete eigenvalues and a complete set of orthonormal eigenfunctions.
The situation with impedance boundary conditions (which can represent a simple radiation condition that mimics an open boundary) is not as simple.
The eigenvalues are complex valued in general and the eigenfunctions need not be orthogonal.

In this note, we examine eigenvalue problems associated with the wave equation on open domains. 
For numerical simulations, we truncate the domain and introduce radiation boundary conditions.
The eigenvalue problems associated with these systems are fundamental 
for the understanding of solution behavior as well as the stability of the discrete systems resulting from a spatial discretization by a numerical scheme. 
These continuous eigenvalue problems may have  continuous or discrete spectra. In some cases there may be no eigenvalues. 
 The corresponding discrete eigenvalue problems on truncated domains always have discrete eigenvalues.
 In the case that the continuous problem has eigenvalues, then the discrete eigenvalues  converge to the continuous ones, 
 given the discretization is well resolved, i.e., as we refine the mesh, the discrete eigenvalues corresponding to the well-resolved modes  converge to their continuous counterparts. However, sometimes the discrete problems may introduce spurious eigenvalues that are irrelevant to the continuous problem and can make a scheme unstable.

Continuous and discrete energy estimates for the wave equation on domains with open boundaries are also given.
These show that the energy generally decays for problems on open domains, and for problems on bounded domains with RBCs.
This implies that, in general, the eigenvalues are expected to lie in a certain half of the complex plane.

 
 The rest of the note is organized as follows. Section~\ref{sec:summaryCartoon} summarizes various eigenvalue problems that will be presented in the subsequent sections. 
 Section~\ref{sec:waveEquation} introduces the wave equation in second-order form on open domains and shows how we shorten the domains for computational modeling using absorbing radiation boundary conditions. Then we discuss the derivation of the corresponding eigenvalue problems. 
 We will discuss the eigenvalue problem in one dimension in Section~\ref{sec:eigenvalueProblems1D}.
 Section~\ref{sec:eigenvalueProblems2D} discusses eigenvalue problems in two and three dimensions in Cartesian and polar coordinates.
 Section~\ref{sec:discretized_eigenvalue_problems_on_open_domains} computes some selected discretized eigenvalue problems in one dimension. 
 Finally, in Section~\ref{sec:energyEstimates}, we discuss how to use an energy estimate to show that the real part of the eigenvalues lies on the left-half of the complex plane.

\section{Cartoon summary for eigenvalue problems in open domains} \label{sec:summaryCartoon}

The cartoons in Figures~\ref{fig:eigenvalueProblems}, \ref{fig:eigenvalueProblems2Dinfinite}, and~\ref{fig:discretizedEigenvalueProblems2Dinfinite} 
summarize the form of the eigenvalues for some representative open domain problems in one and two space dimensions.

{
\newcommand{\figWidth}{4.5cm}
\newcommand{\figHeight}{4.5cm}
\newcommand{\eigI}{{$\begin{aligned} & \p_x^2 \phi=-\lambda^2 \phi, ~~x\in(0,\infty),\\ &  \phi(0)=0, \\ & |\phi(x)|< \infty, ~ x\rightarrow\infty \end{aligned}$}}
\newcommand{\eigII}{{$\begin{aligned} & \p_x^2 \phi=-\lambda^2 \phi, ~~x\in(0,\infty),\\ &  \phi(0)=0, \\ & -i\lambda \phi(x) +\partial_x \phi(x) = 0, ~x\rightarrow\infty\end{aligned}$}}
\newcommand{\eigIII}{{$\begin{aligned} & \p_x^2 \phi=-\lambda^2 \phi, ~~x\in(0,L),\\ &  \phi(0)=0, \\ & -i\lambda \phi(L) + \partial_x\phi(L) = 0\end{aligned}$}}
\newcommand{\eigIV}{{$\begin{aligned} & \p_x^2 \phi=-\lambda^2 \phi, ~~x\in(0,L),\\ &  \phi(0)=0, \\ & -i \gamma \lambda \phi(L) + \partial_x\phi(L) = 0\end{aligned}$}}
\newcommand{\myBox}{\draw[black!30,thick] (-2.5,-1.2) rectangle (9.3,1.1);} 
\newcommand{\complexAxes}{
\draw[thick,black!50,<->,yshift=0pt] (-3,0) node[anchor=north,black] {\scriptsize $-\infty$} -- (3,0) node[anchor=north,black] {\scriptsize $+\infty$}
      node[anchor=south,black,xshift=-5pt] {\scriptsize $\Re(\lambda)$};  
\draw[thick,black!50,->,xshift=0pt] (0,-.2) -- (0,1) node[anchor=west,black,yshift=-4pt] {\scriptsize $\Im(\lambda)$}; 
}
\begin{figure}[htb]
\begin{center}
\begin{tikzpicture}
   \useasboundingbox (3,1.75) rectangle (14cm,11cm);  
 
   \begin{scope}[xshift=5cm,yshift=10cm]
      \draw (0,0) node {\eigI};
      \begin{scope}[xshift=6cm,yshift=0]
         \draw[red!20,-,line width=5pt] (-3,0) -- (0,0) node[anchor=north,red,yshift=-5pt] {$\spectrum=\{ \lambda\in \Real \}$} -- (3,0); 
         \complexAxes 
      \end{scope} 
      \myBox
   \end{scope}

   \begin{scope}[xshift=5cm,yshift=7.5cm]
      \draw (0,0) node {\eigII};
      \begin{scope}[xshift=6cm,yshift=0]
         \draw[fill,orange!20] (-2.75,-1.2) rectangle (2.75,-.05);
         \complexAxes 
         \draw[] (0,0) node[anchor=north,orange,yshift=-10pt] {$\spectrum=\{ \Im(\lambda)<0 \}$}; 
      \end{scope} 
      \myBox
   \end{scope}

   \begin{scope}[xshift=5cm,yshift=5cm]
      \draw (0,0) node {\eigIII};
      \begin{scope}[xshift=6cm,yshift=0]
         \complexAxes 
         \draw[] (0,0) node[anchor=north,purple] {$\spectrum=\{  \}$}; 
      \end{scope} 
      \myBox
   \end{scope}

   \begin{scope}[xshift=5cm,yshift=2.5cm]
      \draw (0,0) node {\eigIV};
      \begin{scope}[xshift=6cm,yshift=0]
         \complexAxes 
         \draw[] (0,0) node[anchor=north,blue,yshift=-3pt] {\footnotesize $\lambda_n = \f{n\pi}{L} - \f{i}{2L}\Log\big((\gamma-1)/(\gamma+1)\big)$};          
         \foreach \x in {-2,-1.5,-1,-.5,0,.5,1,1.5,2} 
         {
            \draw[blue] (\x,-1)  circle (2pt);
         }
      \end{scope} 
      \myBox
   \end{scope}

\end{tikzpicture}
\end{center}
\caption{Spectrum, $\spectrum$, for several eigenvalue problems on semi-infinite and finite domains.
  In each case the eigenfunctions have the form $\phi(x) = \sin( \lambda x)$.
    }
\label{fig:eigenvalueProblems}
\end{figure}
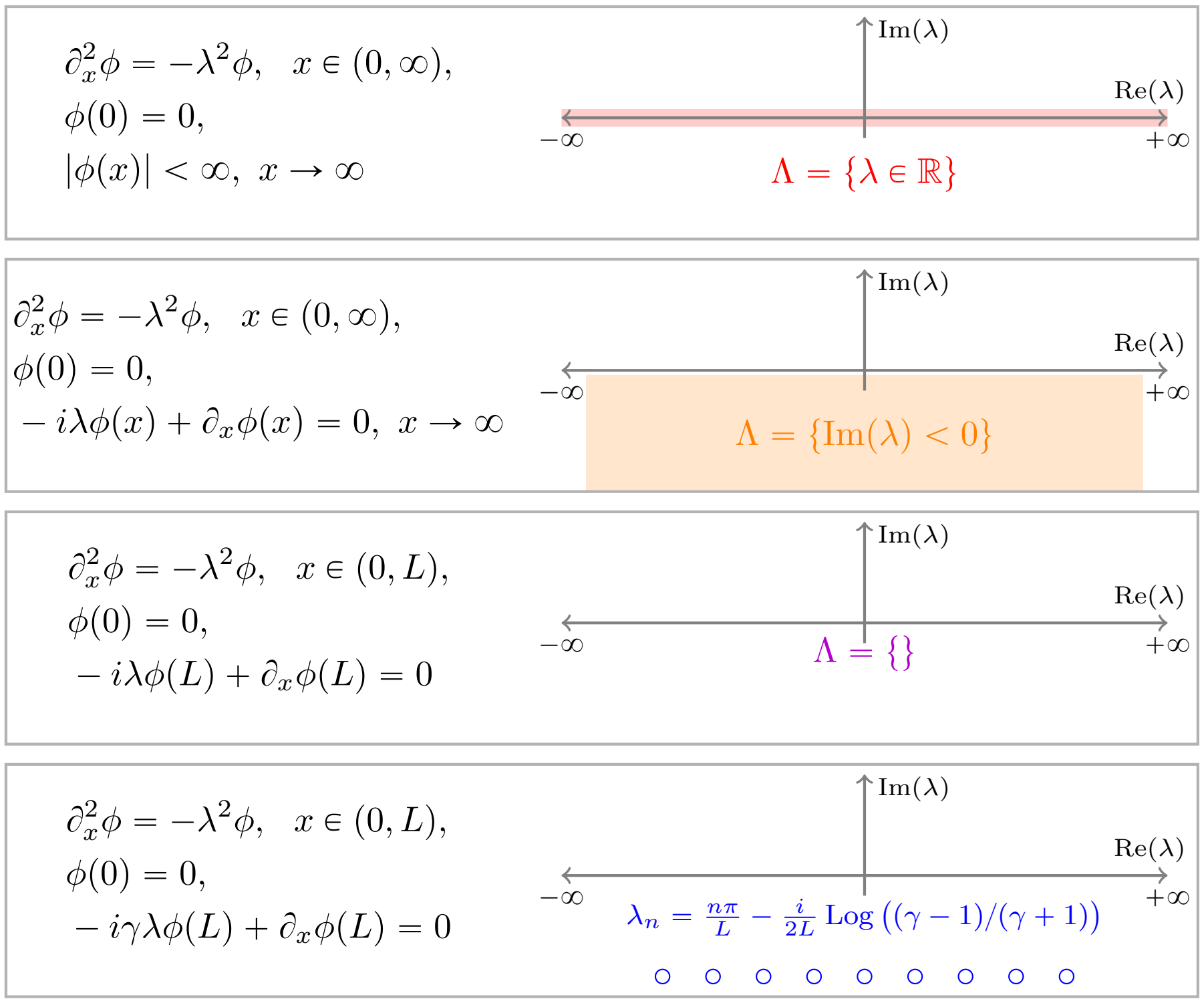
}


%
{
\newcommand{\figWidth}{4.5cm}
\newcommand{\figHeight}{4.5cm}
\newcommand{\eigI}{{$\begin{aligned} & \qquad \Delta \phi=-\lambda^2 \phi\\ & |\phi| < \infty, ~ r\rightarrow \infty \\ & \phi=J_m(\lambda r) e^{i m\theta},\\ &\quad ~m=0,\pm1,\ldots \end{aligned}$}}
\newcommand{\eigII}{{$\begin{aligned}  & \qquad\qquad \Delta \phi=-\lambda^2 \phi\\ & r^{1/2-\delta} (\p_r\phi -  i \lambda \phi) \rightarrow 0, ~ r\rightarrow \infty \\ & \qquad\phi=J_m(\lambda r) e^{i m\theta}, \\ & \qquad ~m=0,\pm1,\ldots  \end{aligned}$}}
\newcommand{\eigIII}{{$\begin{aligned}  & \qquad\qquad \Delta \phi=-\lambda^2 \phi \\  &\qquad\qquad \phi=0, ~ r=a \\ & r^{1/2-\delta} (\p_r\phi -  i \lambda \phi) \rightarrow 0, ~ r\rightarrow \infty \\  & \phi=\Big[J_m(\lambda r) + \beta Y_m(\lambda r)\Big] e^{i m\theta}\\    \end{aligned}$}}
\newcommand{\complexAxes}{
\draw[thick,black!50,<->,yshift=0pt] (-3,0) node[anchor=north,black] {\scriptsize $-\infty$} -- (3,0) node[anchor=north,black] {\scriptsize $+\infty$}
      node[anchor=south,black,xshift=-5pt] {\scriptsize $\Re(\lambda)$};  
\draw[thick,black!50,->,xshift=0pt] (0,-.2) -- (0,1) node[anchor=west,black,yshift=-4pt] {\scriptsize $\Im(\lambda)$}; 
}
\begin{figure}[htb]
\begin{center}
\resizebox{10cm}{!}{
\begin{tikzpicture}
   \useasboundingbox (3,-2.0) rectangle (14cm,11cm);  
 
   \begin{scope}[xshift=5cm,yshift=10.2cm]
     \shade[inner color=blue!50, outer color=blue!5] (0,0) circle (2.4cm);
     \draw[black!30,thick] (-3,-2.5) rectangle (9.5,2.5); 
      \draw (0,0) node {\eigI};
     \begin{scope}[xshift=6cm,yshift=0]
         \draw[red!20,-,line width=5pt] (-3,0) -- (0,0) node[anchor=north,red,yshift=-5pt] {$\spectrum=\{ \lambda\in \Real \}$} -- (3,0); 
         \complexAxes 
      \end{scope}       
   \end{scope}

   \begin{scope}[xshift=5cm,yshift=5.1cm]
     \shade[inner color=blue!50, outer color=blue!5] (0,0) circle (2.4cm);
     \draw[black!30,thick] (-3,-2.5) rectangle (9.5,2.5); 
      \draw (0,0) node {\eigII};
      \begin{scope}[xshift=6cm,yshift=0]
        \draw[red!20,-,line width=5pt] (-3,0) -- (0,0) node[anchor=north,red,yshift=-5pt] {$\spectrum=\{ \lambda\in \Real \}$} -- (3,0);  
        \complexAxes 
      \end{scope}      
   \end{scope}

   \begin{scope}[xshift=5cm,yshift=0cm]
     \shade[inner color=blue!50, outer color=blue!5] (0,0) circle (2.4cm);
     \shade[inner color=white, outer color=white] (0,0) circle (1cm);
     \draw[color=green!20,line width=2pt] (0,0) circle (1cm);
     \draw[black!30,thick] (-3,-2.5) rectangle (9.5,2.5); 
      \draw (0,0) node {\eigIII};
      \begin{scope}[xshift=6cm,yshift=0]
         \draw[red!20,-,line width=5pt] (-3,0) -- (0,0) node[anchor=north,red,yshift=-5pt] {$\spectrum=\{ \lambda\in \Real \}$} -- (3,0);  
        \complexAxes 
      \end{scope}          
   \end{scope}

\end{tikzpicture}
}
\end{center}
\caption{Spectrum, $\spectrum$, for several eigenvalue problems on infinite and semi-infinite  in two dimensions, where the limit in $\delta$ (middle and bottom) is taken as $\delta\to 0^{+}$.
    }
\label{fig:eigenvalueProblems2Dinfinite}
\end{figure}
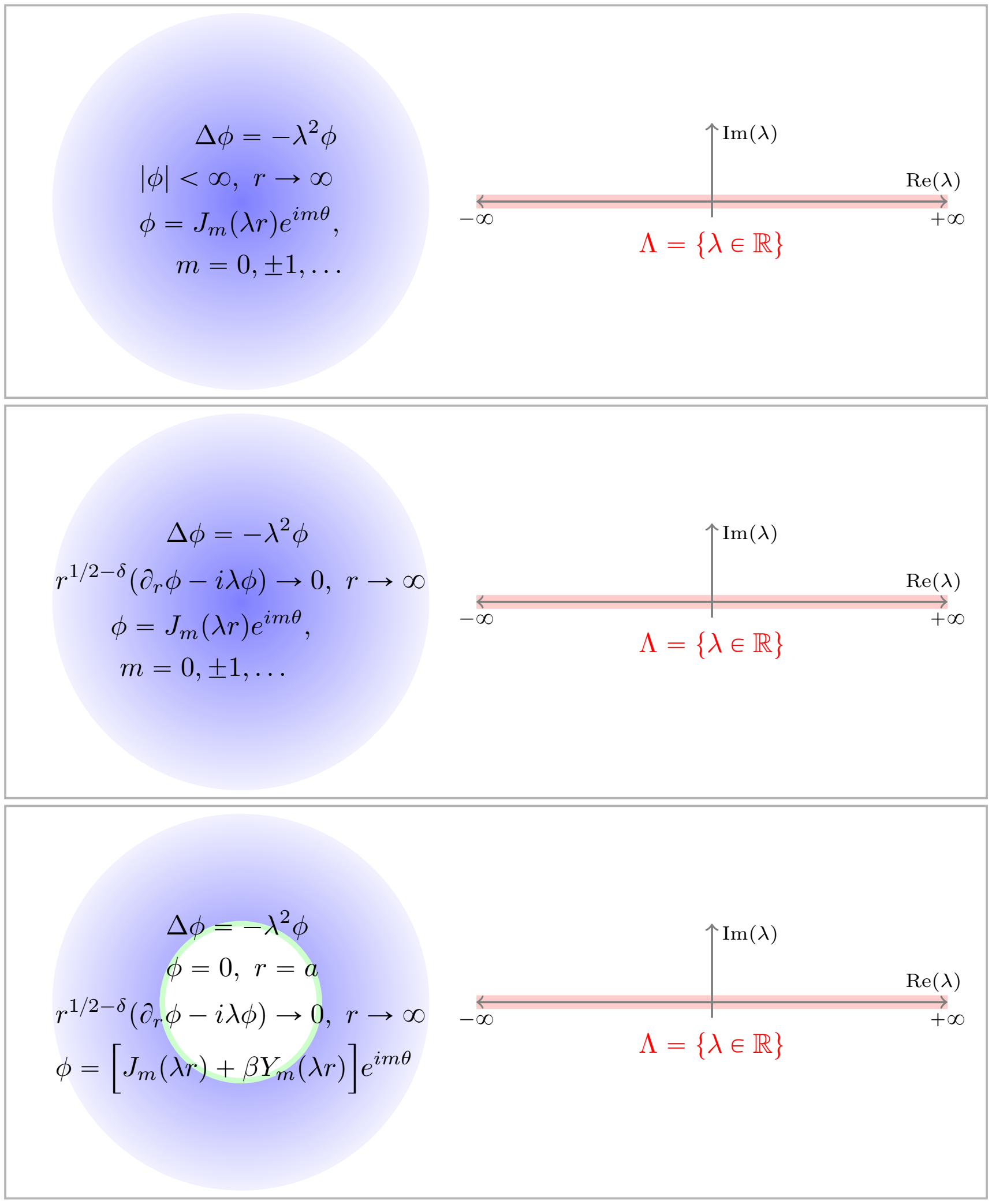
}

{
\newcommand{\figWidth}{4.5cm}
\newcommand{\figHeight}{4.5cm}
\newcommand{\eigI}{{$\begin{aligned} & \Delta \phi  =-\lambda^2 \phi\\  &\p_r\phi -  i \lambda \gamma \phi=0, ~~r=a\\ & \phi =J_m(\lambda r) e^{i m\theta} \end{aligned}$}}
\newcommand{\eigII}{{$\begin{aligned} \qquad &\Delta \phi  =-\lambda^2 \phi\\ & \phi=0, ~ r=a \\ & \p_r\phi -  i \lambda \gamma \phi=0, ~~r=b\\ & \phi=\Big[J_m(\lambda r) + \beta Y_m(\lambda r)\Big] e^{i m\theta} \end{aligned}$}}
\newcommand{\eigIII}{{$\begin{aligned}  &\Delta \phi  =-\lambda^2 \phi\\  &\phi=0, ~ x=0,~y=0\\ & \p_x\phi -  i \lambda \gamma \phi  =0 , ~x=L_x \\ &\p_y\phi -  i \lambda \gamma \phi =0 , ~y=L_y\\  &\phi=\sin(\lambda_x x) \sin(\lambda_y y) \\ & \lambda^2 = \lambda_x^2 + \lambda_y^2\end{aligned}$}}
%
\newcommand{\eigIV}{{$\begin{aligned}  &\Delta \phi  =-\lambda^2 \phi\\  &\phi=0, ~ y=0,~y=L_y\\ & \p_x\phi +  i \lambda \gamma \phi  =0 , ~x=-L_x \\ &\p_x\phi -  i \lambda \gamma \phi =0 , ~x=L_x\\  &\phi=\sin(\lambda_x x) \sin(\lambda_y y) \\ & \lambda^2 = \lambda_x^2 + \lambda_y^2\end{aligned}$}}
\newcommand{\complexAxes}{
\draw[thick,black!50,<->,yshift=0pt] (-3,0) node[anchor=north,black] {\scriptsize $-\infty$} -- (3,0) node[anchor=north,black] {\scriptsize $+\infty$}
      node[anchor=south,black,xshift=-5pt] {\scriptsize $\Re(\lambda)$};  
\draw[thick,black!50,->,xshift=0pt] (0,-.2) -- (0,1) node[anchor=west,black,yshift=-4pt] {\scriptsize $\Im(\lambda)$}; 
}
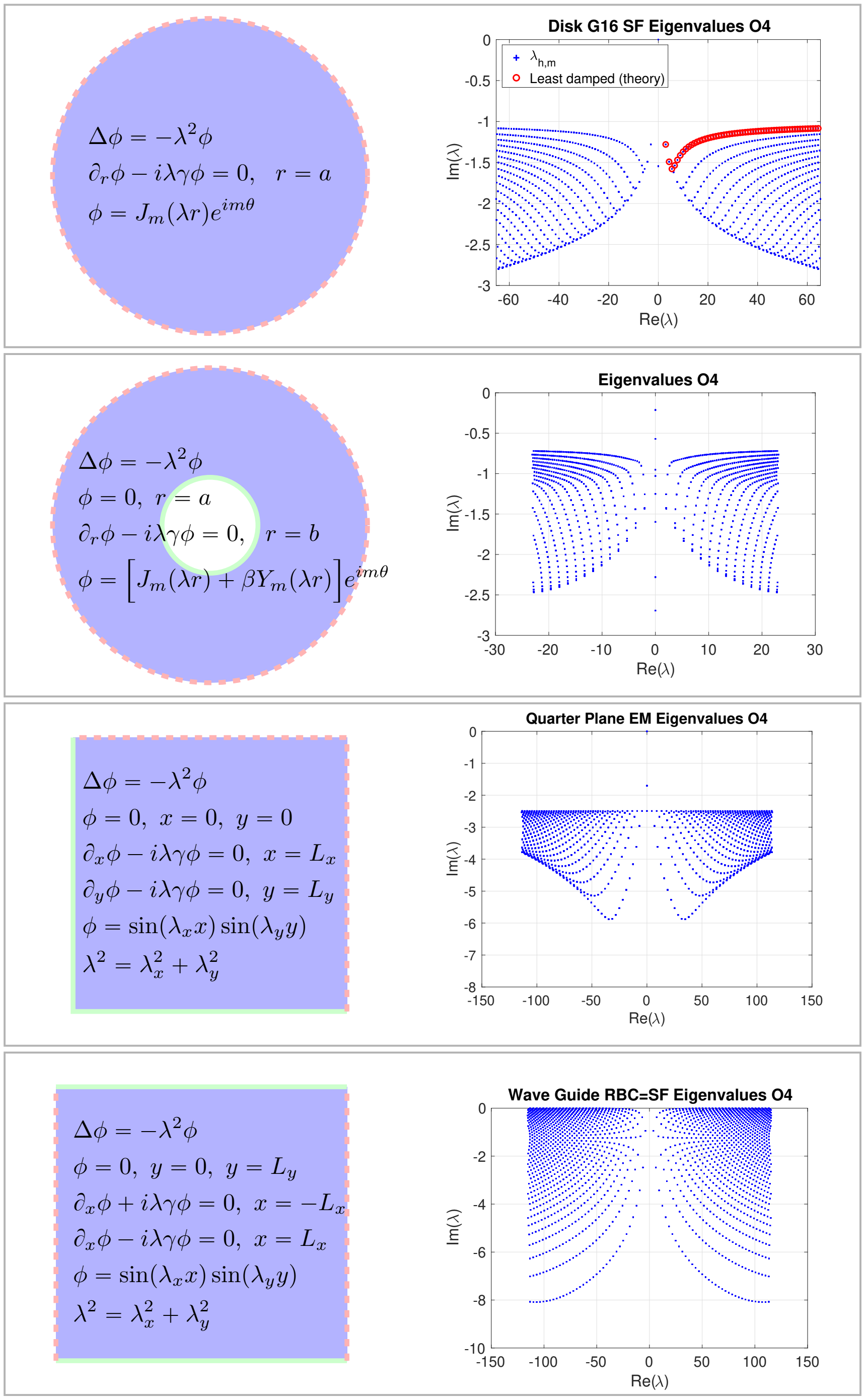
\begin{figure}[htb]
\begin{center}
\resizebox{10cm}{!}{
\begin{tikzpicture}
   \useasboundingbox (3,-7.25) rectangle (14cm,11cm);  
 
   \begin{scope}[xshift=5cm,yshift=10.2cm]
     \shade[inner color=blue!30, outer color=blue!30] (0,0) circle (2.3cm);
     \draw[dashed,color=red!30,line width=2pt] (0,0) circle (2.3cm);
     \draw[black!30,thick] (-3,-2.5) rectangle (9.5,2.5); 
      \draw (0,0) node {\eigI};
      \begin{scope}[xshift=3.5cm,yshift=-2.25cm]
        \figByWidth{0}{0}{fig/diskG16O4SFEigenvaluesZoom}{5.5cm}[0.][0.][0.][0.]
      \end{scope}       
   \end{scope}

   \begin{scope}[xshift=5cm,yshift=5.1cm]
     \shade[inner color=blue!30, outer color=blue!30] (0,0) circle (2.3cm);
     \shade[inner color=white, outer color=white] (0,0) circle (0.7);
     \draw[dashed,color=red!30,line width=2pt] (0,0) circle (2.3cm);
     \draw[color=green!20,line width=2pt] (0,0) circle (0.7cm);
     \draw[black!30,thick] (-3,-2.5) rectangle (9.5,2.5); 
      \draw (0,0) node {\eigII};
      \begin{scope}[xshift=3.5cm,yshift=-2.25cm]
        \figByWidth{0}{0}{fig/annulusScatG8O4Kx9FD24TSENp1EigenvaluesZoom}{5.5cm}[0.][0.][0.][0.]
      \end{scope}       
   \end{scope}

   \begin{scope}[xshift=5cm,yshift=0cm]
     \shade[inner color=blue!30, outer color=blue!30]  (-2,-2) rectangle (2cm,2cm);
     \draw[green!20,thick,line width=2pt] (-2,2) -- (-2,-2) -- (2,-2);
     \draw[dashed,red!30,thick,line width=2pt] (2,-2) -- (2,2) -- (-2,2);
     \draw[black!30,thick] (-3,-2.5) rectangle (9.5,2.5); 
      \draw (0,0) node {\eigIII};
      \begin{scope}[xshift=3.5cm,yshift=-2.25cm]
        \figByWidth{0}{0}{fig/square256O4BdrdrEigenvaluesZoom}{5.5cm}[0.][0.][0.][0.]
      \end{scope}       
   \end{scope}

   \begin{scope}[xshift=5cm,yshift=-5.1cm]
     \shade[inner color=blue!30, outer color=blue!30]  (-2.25,-2) rectangle (2cm,2cm);
     \draw[green!20,thick,line width=2pt] (-2.25,-2) -- (2,-2);
     \draw[green!20,thick,line width=2pt] (-2.25,2) -- (2,2);
     \draw[dashed,red!30,thick,line width=2pt] (-2.25,-2) -- (-2.25,2);
     \draw[dashed,red!30,thick,line width=2pt] (2,-2) -- (2,2);
     \draw[black!30,thick] (-3,-2.5) rectangle (9.5,2.5); 
      \draw (0,0) node {\eigIV};
      \begin{scope}[xshift=3.5cm,yshift=-2.45cm]
        \figByWidth{0}{0}{fig/square256O4BrrddEigsEigenvalues}{5.45cm}[0.][0.][0.][0.]
      \end{scope}       
   \end{scope}

\end{tikzpicture}
}
\end{center}
\caption{Spectrum, $\spectrum$, for several discretized eigenvalue problems with open boundaries in two dimensions.
    As the domain size increases the eigenvalues will become more closely spaced.
    }
\label{fig:discretizedEigenvalueProblems2Dinfinite}
\end{figure}
}

\clearpage


\section{Eigenvalue problems derived from the wave equation}\label{sec:waveEquation}

In this section, we derive eigenvalue problems associated with the wave equation in open domains.
The initial boundary value problem (IBVP) for the wave equation in second-order form is
\bse
	\label{eq:1dWaveEquation}
	\bat
		&\partial_t^2 w = c^2 \Delta w + f(\xv,t),        \qquad && \xv \in \Omega,        \qquad&& t>0, 	\label{eq:1dWaveEquationA}          \\
		& \Bc (\xv,t) = 0,                              \qquad && \xv \in \partial \Omega, \qquad&& t>0,  \label{eq:1dWaveEquationB}  \\
		& w(\xv,0) = w_0(\xv)                           \qquad && \xv \in  \Omega,               \label{eq:1dWaveEquationIC1}             \\
		& \p_t w(\xv,0) = w_1(\xv)                      \qquad && \xv \in  \Omega,               \label{eq:1dWaveEquationIC2}
	\eat
\ese
where $c>0$ is the wave speed, $\Delta$ is the Laplacian operator, and $\Bc$ is a general boundary condition operator, which will be described in more detail below.
The domain $\Omega$ can be of infinite or semi-infinite extent, or be a bounded domain with radiation boundary conditions.
For example, in one space dimension the domain could be bounded as in $\Omega=(0,L)$, or unbounded as in the semi-infinite $\Omega=(0,\infty)$ and infinite $\Omega=(-\infty, \infty)$ cases.

Let us continue in one dimension for simplicity. At finite boundaries such as $x=0$, 
one could impose standard boundary conditions such as Dirichlet or Neumann, e.g.,
\ba
	w(x, t) = 0 \quad \text{or}\quad 	\partial_x w(x, t) = 0, \quad   x=0,  \quad  t>0. 	\label{bc:DirichletOrNeumann}
\ea
There are several possible options to impose on the solution as a \textsl{boundary condition at infinity}. 
One option is to enforce that the solution remain bounded,
\ba  
	|w(x, t)|<\infty, \quad  x\to \pm \infty, \quad  t>0, 	\label{bc:boundedness}
\ea
or that the solutions decay to zero at infinity, 
\ba
	w(x, t)=0, \quad   x\to \pm \infty, \quad  t>0,	 \label{bc:zero}
\ea
or that the solution has a bounded $L_2$-norm.
Alternatively, Sommerfeld radiation conditions can be imposed to indicate the far-field behavior, only allowing outgoing waves in the solution,
\bse
	\label{bc:Sommerfeld}
	\bat
		&  \partial_t w(x, t) - c  \partial_x w(x, t) = 0,   \quad&&  x\to - \infty,  \quad&& t>0, 	\label{bc:SommerfeldA} \\
		&  \partial_t w(x, t) + c \partial_x w(x, t) = 0,    \quad&&  x\to  +\infty,   \quad&& t>0. 	\label{bc:SommerfeldB}
	\eat
\ese
When the physical domain is unbounded,  one generally truncates the domain and introduces an artificial boundary condition for computational purposes.
Radiation boundary conditions (RBCs) (also known as absorbing boundary conditions)
can be used to approximate the Sommerfeld boundary conditions. 
For instance, the domain $\Omega=(0, \infty)$ can be truncated to the interval $(0, L)$ and
the Sommerfeld-type RBC can be imposed at $x=L$
\ba
	\partial_t w(x, t) +  c \, \partial_x w(x, t) =0, \quad x= L, \quad t>0, 	\label{bc:first-orderEM}
\ea
which is also known as an impedance boundary condition.
This Sommerfeld-type condition is very accurate in one dimension but not very accurate in more space dimensions.
Equation~\cref{bc:first-orderEM} is also the first-order Engquist-Majda (EM) radiation boundary condition~\cite{EngquistMajda}. 
The second-order EM RBC is
\ba
	\partial_t\partial_x w(x, t) + c \,  \partial^2_x w(x, t) =0, \quad x= L, \quad t>0. 	\label{bc:second-orderEM}
\ea

The corresponding eigenvalue problem to the wave equation in~\eqref{eq:1dWaveEquation} is derived by seeking solutions of the form 
\ba
	w(x,t)=e^{-i\lambda t}\phi(x).	\label{eq:waveSolutionFormula}
\ea
Note that we may use a different ansatz $w(x,t)=e^{\nu t}\phi(x)$, so $\nu=-i\lambda$. For a well-posed problem, we expect eigenvalues with $\text{Im}(\lambda)\leq 0$ corresponding to $\text{Re}(\nu)\leq 0$.
We can think of $\phi(x)$ as a ``stationary'' mode of~\eqref{eq:1dWaveEquation} in the sense that if the initial conditions are given by $w(x,0)=\phi(x)$ and $\partial_t w(x,0)=-i\lambda \phi(x)$ then the solution to~\eqref{eq:1dWaveEquation} is $w(x,t) = e^{-i\lambda t}\phi(x)$ (assume the forcing $f(\xv,t)$ set to be zero). 
Substituting the form for $w(x,t)$ in~\eqref{eq:waveSolutionFormula} into~\eqref{eq:1dWaveEquationA} and any of the boundary conditions~\eqref{bc:DirichletOrNeumann}--\eqref{bc:second-orderEM} leads to the eigenvalue problem 
\shadedBoxWithShadow{align}{orange}{
	c^2\partial_x^2\phi = -\lambda^2 \phi(x), \quad x \in \Omega, 
}
with the boundary conditions chosen from the following options
\bse
	\label{eq:1dEigenBcs}
		\shadedBoxWithShadow{alignat=3}{orange}{
			&\text{~\eqref{bc:DirichletOrNeumann}} && \Rightarrow\quad \phi(x) = 0 \quad \text{or} \quad \partial_x \phi(x)=0, \quad && x=0,	                \label{eq:1dEigenBcDirichletOrNeumann}\\
			&\text{~\eqref{bc:boundedness}}        && \Rightarrow\quad  |\phi(x) |< \infty ,                                    \quad &&    x \to \pm\infty,	\label{eq:1dEigenBcBoundedness} \\
			&\text{~\eqref{bc:zero}}               && \Rightarrow\quad  \phi(x) = 0 ,                                        \quad && x \to \pm \infty , 	\label{eq:1dEigenBcZero} \\
			&\text{~\eqref{bc:SommerfeldA}}        && \Rightarrow\quad -i\lambda \phi(x) - c \partial_x\phi (x)= 0,              \quad && x \to - \infty ,    	\label{eq:1dEigenBcSommerfeldA} \\
			&\text{~\eqref{bc:SommerfeldB}}        && \Rightarrow\quad -i\lambda \phi(x) + c \partial_x\phi (x)= 0,              \quad && x \to  +\infty ,    	\label{eq:1dEigenBcSommerfeldB} \\
			&\text{~\eqref{bc:first-orderEM}}      && \Rightarrow\quad -i\lambda \phi(x) + c\partial_x\phi (x)=0,               \quad && x = L,               \label{eq:1dEigenBcFirst-orderEM}\\
			&\text{~\eqref{bc:second-orderEM}}     && \Rightarrow\quad -i\lambda\partial_x \phi(x) + c\partial^2_x\phi (x)=0,   \quad &&  x = L.              \label{eq:1dEigenBcSecond-orderEM}
		} 
	\ese
	For example, if the domain is semi-infinite $\Omega=(0, \infty)$ with Dirichlet boundary condition on the left and Sommerfeld radiation boundary condition on the right, then the eigenvalue problem would be
	\bse
		\label{eq:1dEigenProblemExample}
		\shadedBoxWithShadow{alignat=3}{orange}{
			& c^2\partial_x^2\phi = -\lambda^2 \phi(x),     \quad && x \in (0,\infty),  \label{eq:1dEigenProblemExampleA} \\
			& \phi(0) = 0	\label{eq:1dEigenBcDirichlet},                                                                 \\
			&  -i\lambda \phi(x) + c \partial_x\phi (x)= 0, \quad && x \to  \infty .	\label{eq:1dEigenProblemExampleB} 
		}
	\ese


\section{Continuous eigenvalue problems for open domains in one dimension}  \label{sec:eigenvalueProblems1D}

In this section, we discuss some selected eigenvalue problems having radiation boundary conditions given in Section~\ref{sec:waveEquation}. Figure \ref{fig:eigenvalueProblems} summarizes the spectra of several representative eigenvalue problems.
For simplicity, we set $c=1$ for the rest of this section. To recover the corresponding $\lambda$ for general $c$, simply substitute $\lambda$ with $\lambda/c$.




\subsection{Semi-infinite domain with boundedness condition at infinity}

Consider the following eigenvalue problem on the semi-infinite domain 
with a Dirichlet or Neumann boundary condition at $x=0$ and
with a boundedness condition at infinity,

\bse
\label{eq:semiInfiniteEigenvalueProblem}
\shadedBoxWithShadow{alignat=2}{orange}{
   & \p_x^2 \phi = -\lambda^2 \phi ,   \qquad&  x\in(0,\infty), \\
   & \phi(0) = 0 \quad \text{or}  \quad  \p_x \phi(0)=0, \\
   & |\phi(x)| <\infty,                \qquad&  x\rightarrow \infty.
}
\ese
The solution satisfying the PDE and Dirichlet boundary condition at $x=0$ is 
\ba
   \phi(x) = A \sin( \lambda x )   \label{eq:semiInfiniteEigenvalueProblemSolution}
\ea
for any $\lambda\in\Complex$ with $\lambda\ne 0$. If 
\ba
\lambda=\alpha+ i\beta,  \qquad \alpha,\beta\in\Real,
\ea 
then
\shadedBoxWithShadow{align}{orange}{
    \phi(x)  & = A \Big( \sin(\alpha x)\cosh(\beta x) + i \, \cos(\alpha x) \sinh(\beta x) \Big). \label{eq:sineSolution}
}
Note that for each eigenfunction \cref{eq:semiInfiniteEigenvalueProblemSolution} there are two eigenvalues $\pm\lambda$.
For boundedness we require $\beta=0$ and thus~\eqref{eq:semiInfiniteEigenvalueProblemSolution} is a solution
to~\eqref{eq:semiInfiniteEigenvalueProblem} for any $\lambda\in\Real$.
There is thus a continuous spectrum.

\mni
\textbf{Summary: Dirichlet BC.} The eigenvalue problem~\eqref{eq:semiInfiniteEigenvalueProblem} 
has eigenfunction $\phi(x)=\sin(\lambda x)$ for all $\lambda\in\Real$, $\lambda\ne 0$.

\mni
\textbf{Summary: Neumann BC.} The eigenvalue problem~\eqref{eq:semiInfiniteEigenvalueProblem} with Neumann BC
has eigenfunction $\phi(x)=\cos(\lambda x)$ for all $\lambda\in\Real$.

\subsection{Semi-infinite domain with a Sommerfeld RBC at infinity}

Next, consider the following eigenvalue problem on the semi-infinite domain with a Sommerfeld RBC,
\bse
\label{eq:semiInfiniteEigenvalueSommerfeld}
\shadedBoxWithShadow{alignat=2}{orange}{
   & \p_x^2 \phi = -\lambda^2 \phi ,  \quad && x\in(0,\infty), \\
    & \phi(0) = 0 \quad \text{or} \quad \p_x \phi(0)=0, \\
   & i \gamma \lambda \phi(x) + \p_x \phi(x) = 0, \quad &&  x\rightarrow \infty. \label{eq:sommerfeld1d}
}
\ese
The standard Sommerfeld condition has $\gamma=-1$, but we will consider other values for $\gamma$ for the purposes of the analysis.
The solution for the Dirichlet BC again takes the form
\bse
\ba
    \phi(x) &= \sin( \lambda x ) =  \sin(\alpha x)\cosh(\beta x) + i \, \cos(\alpha x) \sinh(\beta x) 
         \eqdef s_\alpha C_\beta + i c_\alpha S_\beta, 
\ea
where $\lambda = \alpha + i \beta, \; \alpha,\beta\in\Real$ and
\ba
   & s_\alpha \eqdef \sin(\alpha x), \quad c_\alpha \eqdef \cos(\alpha x), \qquad
    C_\beta \eqdef \cosh(\beta x), \quad S_\beta \eqdef \sinh(\beta x).
\ea
\ese
To evaluate the Sommerfeld condition we use 
\bse
\ba
  \p_x \phi &=  \alpha c_\alpha C_\beta + \beta s_\alpha S_\beta + i\bigl( -\alpha s_\alpha S_\beta + \beta c_\alpha C_\beta \bigr), \\
  i (\alpha + i\beta) \phi &= (-\beta + i\alpha)( s_\alpha C_\beta + i c_\alpha S_\beta )
     = -\alpha c_\alpha S_\beta  -\beta s_\alpha C_\beta + i\bigl( \alpha s_\alpha C_\beta -\beta c_\alpha S_\beta \bigr)
\ea
\ese
Whence,
\ba
  \p_x \phi(x) + i \gamma \lambda \phi(x)& =
        \alpha c_\alpha C_\beta + \beta s_\alpha S_\beta -\gamma \alpha c_\alpha S_\beta  -\gamma \beta s_\alpha C_\beta \nonumber\\
     & \qquad +i\bigl(  -\alpha s_\alpha S_\beta + \beta c_\alpha C_\beta + \gamma \alpha s_\alpha C_\beta -\gamma \beta c_\alpha S_\beta \bigr) .
\ea
Consider the case when $\beta=\Im(\lambda)=0$ then 
\ba
\p_x \phi(x) + i \gamma \lambda \phi(x)& =
        \alpha \cos(\alpha x)  + i  \gamma \alpha \sin(\alpha x),
\ea
but this cannot go to zero as $x\rightarrow \infty$ unless $\alpha=\beta=0$ which gives the trivial solution.
Now suppose $\beta>0$, then as $x\rightarrow\infty$, $C_\beta$ and $S_\beta$ equal $\half e^{\beta x} + O(e^{-\beta x})$ and thus as $x\rightarrow \infty$ 
\ba
 \p_x \phi(x) + i \gamma \lambda \phi(x) &=
     \half e^{\beta x} \Big[  \alpha (1-\gamma) c_\alpha + \beta(1-\gamma) s_\alpha 
                          + i\Big( (\gamma-1) \alpha s_\alpha + \beta(1-\gamma) c_\alpha \Big) \Big] + O(e^{-\beta x}),
\ea
and we see that we need $\gamma=1=\sign(\beta)$.
If $\beta<0$ then a similar argument shows that $\gamma=-1=\sign(\beta)$.

\mni
 Note that the eigenfunctions with the Sommerfeld RBC are {\bf not} bounded as $x\rightarrow \infty$ but grow exponentially.

\mni
\textbf{Summary.} The eigenvalue problem~\eqref{eq:semiInfiniteEigenvalueSommerfeld} 
has eigenfunction $\phi(x)=\sin(\lambda x)$, Dirichlet BC case, or $\phi(x)=\cos(\lambda x)$, Neumann BC case,
for all $\lambda\in\Complex$ with $\Im(\lambda)>0$ if $\gamma=1$ or
for all $\lambda\in \Complex$ with $\Im(\lambda)<0$ if $\gamma=-1$.
Thus, there is a continuous spectrum that lies in the upper half complex plane if $\gamma=1$, 
or the lower half plane if $\gamma=-1$. For $|\gamma|\ne1$, there are no eigenvalues.

\subsection{Infinite domain with Sommerfeld RBCs at infinity}

Next, consider the following eigenvalue problem on the infinite domain with Sommerfeld radiation conditions,
\bse
\label{eq:infiniteEigenvalueSommerfeld}
\shadedBoxWithShadow{alignat=2}{orange}{
   & \p_x^2 \phi = -\lambda^2 \phi ,  \quad && x\in(-\infty,\infty), \\
   & - i \gamma \lambda \phi(x)  + \p_x \phi(x) = 0,  \quad &&  x\rightarrow -\infty,  \label{eq:sommerfeld1dLeft} \\
   &  \quad\; i \gamma \lambda \phi(x) +\p_x \phi(x) = 0,  \quad &&  x\rightarrow  +\infty.  \label{eq:sommerfeld1dRight}
}
\ese
Now the general solution is
\ba
    \phi(x)= A \sin(\lambda x) + B \cos(\lambda x) = C e^{i \lambda x},
\ea
for any $\lambda\in\Complex$. Following previous arguments leads to the following result.

\mni
\textbf{Summary.} The eigenvalue problem~\eqref{eq:infiniteEigenvalueSommerfeld} 
has eigenfunction
\ba
   \phi(x)= A \sin(\lambda x) + B \cos(\lambda x)  = C e^{i \lambda x}
\ea 
for all $\lambda\in\Complex$ with $\Im(\lambda)>0$ if $\gamma=1$, or
for all $\lambda\in \Complex$ with $\Im(\lambda)<0$ if $\gamma=-1$.
Thus, there is a continuous spectrum that lies in the upper half complex plane if $\gamma=1$, 
or the lower half plane if $\gamma=-1$.

\subsection{Finite domain with Sommerfeld-type radiation boundary condition} \label{sec:finiteDomainEigenvalueRaditionBCs}

Consider the following eigenvalue problem on the finite domain $x\in[0,L]$
with a Dirichlet boundary condition at $x=0$ and
 a Sommerfeld-type condition at $x=L$ 
\bse
\label{eq:finiteEigenvalueSommerfeld}
\shadedBoxWithShadow{alignat=2}{orange}{
   & \p_x^2 \phi = -\lambda^2 \phi ,  \quad && x\in(0,L), \\
    & \phi(0) = 0, \\
   &  i \gamma \lambda \phi(x) + \p_x \phi(x)= 0, \quad &&  x=L. \label{eq:finiteDomainSommerfeld1d}
}
\ese
The general solution satisfying the Dirichlet boundary condition is $\phi(x) = A \sin(\lambda x)$ and thus
applying the BC at $x=L$ implies,
\ba
\label{eq:finiteDomainCond}
      \lambda \bigl( \cos(\lambda L) + i \gamma  \sin(\lambda L) \bigr)  =0.
\ea
The choice $\lambda=0$ gives the trivial solution $\phi(x)\equiv0$ and is thus not an eigenvalue. For $\gamma=\pm 1$, \eqref{eq:finiteDomainCond} becomes
\ba
     e^{ \pm i\lambda L}=0.
\ea
But this last condition has no (finite) solutions and we are led to the conclusion that 
\textbf{there are no eigenvalues} to problem~\eqref{eq:finiteEigenvalueSommerfeld} for $\gamma=\pm 1$.
One way to interpret this result is that the imaginary part of the eigenvalues which are finite for $\gamma \ne \pm 1$ have moved to have infinite imaginary part as $\gamma\rightarrow \pm 1$.

\mni
Now suppose $|\gamma| \ne 1$. 
The eigenvalues are solutions to 
\shadedBoxWithShadow{align}{blue}{
   \cos(\lambda L) + i \gamma  \sin(\lambda L) =0 , \label{eq:1dContinuousEigenValueEquation}
}
and these solutions can be found explicitly by rewriting equation~\eqref{eq:1dContinuousEigenValueEquation} as
\shadedBoxWithShadow{align}{blue}{
	e^{2i\lambda L}=\f{\gamma - 1}{\gamma + 1}. \label{eq:1dContinuousEigenValueEquationClosedForm}
}
The solution is
\ba
   \lambda_n = \dfrac{n\pi}{L} - \dfrac{i}{2L} \Log \left( \dfrac{\gamma - 1}{\gamma + 1} \right), \quad  n =0,\pm 1, \pm 2, \ldots,
   \label{eq:finiteEigenvalueSommerfeldEigenvaluesSol}
\ea 
 where $\Log(z)$ is the principal branch of the natural logarithm for a complex argument.
 Note that when $\gamma<0$ the imaginary part of~\cref{eq:finiteEigenvalueSommerfeldEigenvaluesSol} is negative while if $\gamma>0$ the imaginary part is positive.
This relates to the well-posedness of the corresponding wave equation.

The results are summarized as follows.
{
\newcommand{\figw}{6.cm}
\newcommand{\figh}{5.5cm}

\begin{figure}[htb]
\begin{center}
\begin{tikzpicture}
  \useasboundingbox (0,.65) rectangle (2.2*\figw,1*\figh);  
 \begin{scope}[yshift=0*\figh]
   \figByWidth{0.0*\figw}{0}{fig/finiteDomainDirichletSommerfeldEigenfunctionsRealPart}{\figw}[0.][0.][0.][0.]    
    \figByWidth{1.1*\figw}{0}{fig/finiteDomainDirichletSommerfeldEigenfunctionsImagPart}{\figw}[0.][0.][0.][0.]
  \end{scope}      

\end{tikzpicture}
\end{center}
\caption{Selected eigenfunctions for the finite domain problem with a Dirichlet boundary condition on the left and a 
Sommerfeld-type condition on the right ($\gamma=1.1$). Left: real parts. Right: imaginary parts.
   }
\label{fig:finiteDomainDirichletSommerfeldEigenfunctions}
\end{figure}
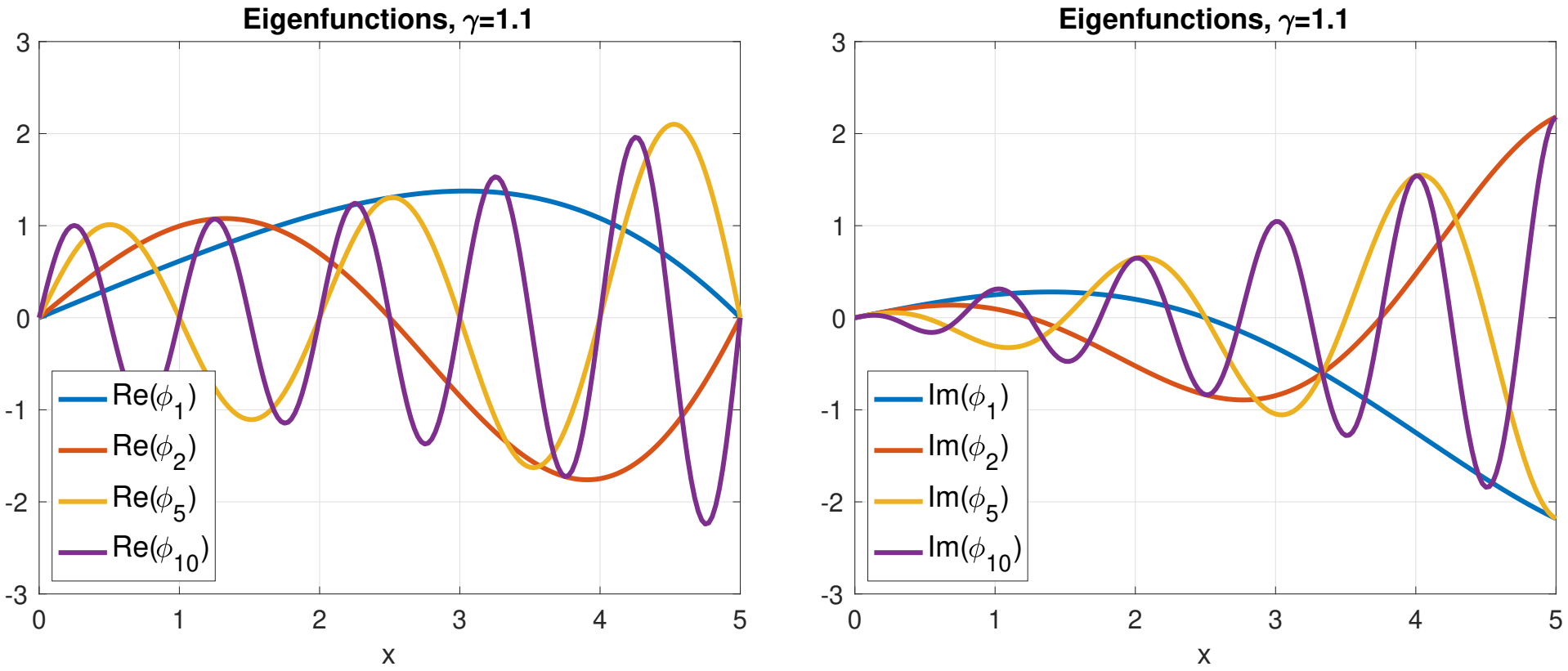
}

\mni
\textbf{Summary.} The eigenvalue problem~\eqref{eq:finiteEigenvalueSommerfeld}
 has solutions 
\bse
\ba
   &  \phi_n(x) = A \sin(\lambda_n x), \\
   & \lambda_n = \dfrac{n\pi}{L} - \dfrac{i}{2L} \Log \left( \dfrac{\gamma - 1}{\gamma + 1} \right), \quad  n = 0,\pm 1, \pm 2, \ldots.   \label{eq:finiteEigenvalueSommerfeldEigenvalues}
\ea
\ese
When $\gamma=\pm 1$ there are no eigenvalues.
Note that as $\gamma$ approaches $\pm 1$ the imaginary parts of the eigenvalues tend to $\pm \infty$.
Selected eigenfunctions are shown in Figure~\ref{fig:finiteDomainDirichletSommerfeldEigenfunctions}.
Note that the eigenfunctions will tend to grow in magnitude as $x$ increases, which can be understood from the $\cosh$ and $\sinh$ terms in~\cref{eq:sineSolution}.

\bigskip
Now consider the same problem but with a second-order Engquist-Majda RBC,
\bse
\label{eq:finiteEigenvalueEM}
\shadedBoxWithShadow{alignat=2}{orange}{
   & \p_x^2 \phi = -\lambda^2 \phi ,  \quad && x\in(0,L), \\
    & \phi(0) = 0, \\
   &  i \gamma \lambda \p_x \phi(x) + \p_x^2 \phi(x)= 0, \quad &&  x=L. \label{eq:finiteDomainEM1d}
}
\ese
The solution still takes the form~\cref{eq:sineSolution}.
Applying the EM RBC~\cref{eq:finiteDomainEM1d} at $x=L$ implies,
\ba
    i \gamma \lambda^2 \cos(\lambda L) - \lambda^2  \sin(\lambda L)  =0 .
\ea 
Dividing by $\lambda^2$ ($\lambda=0$ corresponds to the trivial solution) and rearranging gives
\shadedBoxWithShadow{alignat=2}{blue}{
  \cos(\lambda L) + \f{i}{\gamma}  \sin(\lambda L)  =0 ,
}
which is of a similar form to~\cref{eq:1dContinuousEigenValueEquation} but with $\gamma$ replaced by $1/\gamma$.
This leads to the following.

\mni
\textbf{Summary.} The eigenvalue problem~\eqref{eq:finiteEigenvalueEM}
has solutions 
\bse
\ba
    &  \phi_n(x) = A \sin(\lambda_n x), \\
    & \lambda_n = \dfrac{n\pi}{L} - \dfrac{i}{2L} \Log \left( \dfrac{1-\gamma }{1+\gamma} \right), \quad  n = 0, \pm 1, \pm 2, \ldots.   \label{eq:finiteEigenvalueEMEigenvalues}
\ea
\ese

\subsection{A finite domain eigenvalue problem in 1D with two radiation boundary conditions} \label{sec:finiteDomainEigenvalueTwoRaditionBCs}

Consider the following eigenvalue problem on the finite domain $x\in[-L,L]$
with Sommerfeld conditions at $x=-L$  and $x=L$,
\bse
\label{eq:finiteEigenvalueTwoSommerfeld}
\shadedBoxWithShadow{alignat=2}{orange}{
   & \p_x^2 \phi = -\lambda^2 \phi ,  \quad && x\in(-L,L), \label{eq:finiteDomainTwoSommerfeld1deqn} \\
   &  i \gamma \lambda \phi(x) - \p_x \phi(x)= 0, \quad &&  x=-L, \label{eq:finiteDomainTwoSommerfeld1dLeft} \\
   &  i \gamma \lambda \phi(x) + \p_x \phi(x)= 0, \quad &&  x=L.  \label{eq:finiteDomainTwoSommerfeld1dRight}
}
\ese
The solution to~\cref{eq:finiteDomainTwoSommerfeld1deqn} takes the form
\ba
   \phi = A e^{i\lambda x} + B e^{-i\lambda x} .
\ea
Imposing the boundary condition~\cref{eq:finiteDomainTwoSommerfeld1dRight} at $x=L$ implies
\ba
    i \gamma \lambda\Big( A e^{i\lambda L} + B e^{-i\lambda L}  \Big)
    +  \Big( i\lambda A e^{i\lambda L} - i\lambda B e^{-i\lambda L}   \Big) = 0.  \label{eq:eigConditionTwoRadBC}
\ea
From~\cref{eq:eigConditionTwoRadBC}, $\lambda = 0$ is an eigenvalue with the corresponding eigenfunction $\phi(x)=1$. 
For $\lambda\neq 0$, the above equation becomes (for $|\gamma|=1$, $\lambda=0$ is the only eigenvalue.) 
\ba
         (\gamma+1) A e^{i\lambda L} + (\gamma-1) B e^{-i\lambda L} = 0,
\ea
which implies
\ba
   \f{A}{B} e^{2i\lambda L} = \f{1-\gamma}{1+\gamma} .
\ea
The boundary condition~\cref{eq:finiteDomainTwoSommerfeld1dLeft} at $x=-L$ gives
\ba
    i \gamma \lambda\Big( A e^{-i\lambda L} + B e^{i\lambda L}  \Big)
    -  \Big( i\lambda A e^{-i\lambda L} - i\lambda B e^{i\lambda L}   \Big) = 0,  \label{eq:eigConditionTwoRadBCLeft}
\ea
which implies
\ba
   \f{B}{A} e^{2i\lambda L} = \f{1-\gamma}{1+\gamma} .
\ea
Whence $A/ B = B/A$ so that $A=B$ or $A=-B$.  For $A=B$ we have
\ba
e^{2i\lambda L} = \f{1-\gamma}{1+\gamma} , 
\ea
and 
\bse
\ba
   &  \phi(x) = \cos(\lambda_n x), \\
   & \lambda_n = \frac{ n \pi}{L} - \frac{i}{2L} \Log\left( \frac{1-\gamma}{1+\gamma} \right), \qquad n= 0, \pm 1, \pm 2, \ldots ~.
                 \label{eq:finiteEigenvalueTwoSommerfeldEigenvaluesI}
\ea
\ese

\mni
For $A=-B$,
\ba
e^{2i\lambda L} = \f{\gamma-1}{1+\gamma},  
\ea
and
\bse
\ba
   &  \phi(x) = \sin(\lambda_n x), \\
   & \lambda_n =    \frac{n\pi}{L} - \frac{i}{2L}  \Log\left( \frac{\gamma-1}{\gamma+1} \right) ,  \qquad  n= 0, \pm 1, \pm 2, \ldots , 
      \label{eq:finiteEigenvalueTwoSommerfeldEigenvaluesII}
\ea
\ese
\textbf{Summary.} The eigenvalue problem~\eqref{eq:finiteEigenvalueTwoSommerfeld}
 has solutions 
\bse
 \ba
   &  \phi(x) = 1, \\
   & \lambda =  0 , 
 \ea
and
 \ba
   &  \phi(x) = \cos(\lambda_n x), \\
   & \lambda_n = \frac{ n \pi}{L} - \frac{i}{2L} \Log\left( \frac{1-\gamma}{1+\gamma} \right), \qquad n= 0, \pm 1, \pm 2, \ldots ~.
 \ea
or
\ba
   &  \phi(x) = \sin(\lambda_n x), \\
   & \lambda_n =    \frac{n\pi}{L} - \frac{i}{2L}  \Log\left( \frac{\gamma-1}{\gamma+1} \right) ,  \qquad  n= 0, \pm 1, \pm 2, \ldots , 
\ea
\ese
\section{Continuous eigenvalue problems for open domains and truncated domains with RBCs in two  and three dimensions}  \label{sec:eigenvalueProblems2D}
In this section, we consider eigenvalue problems on open and truncated domains in two and three dimensions in Cartesian and polar coordinates.




\subsection{Eigenvalue problems in two-dimensional rectangular coordinates} \label{sec:finiteDomainEigenvalueBox}
\subsubsection{Quarter plane problem with Sommerfeld RBCs} \label{subsec:finiteDomainEigenvalueBoxSF}

Consider the following quarter-plane eigenvalue problem on the rectangle $\Omega=[0,L_x]\times[0,L_y]$
with Dirichlet boundary conditions at $x=0$ and $y=0$ and with Sommerfeld conditions at $x=L_x$  and $y=L_y$,
\bse
\label{eq:finiteEigenvalueSquare2D}
\shadedBoxWithShadow{alignat=2}{orange}{
   & \Delta \phi = -\lambda^2 \phi ,           \quad &&  \xv\in\Omega, \\
   &  \phi(\xv)=0,                             \quad && x=0,~ y\in[0,L_y], \\
   &  \phi(\xv)=0,                             \quad && y=0,~ x\in[0,L_x], \\
   &  i \gamma \lambda \phi + \p_x \phi= 0, \quad &&  x=L_x, \\
   &  i \gamma \lambda \phi + \p_y \phi= 0, \quad &&  y=L_y.
}
\ese
We proceed by looking for separable solutions of the form $\phi(x,y) = \phix(x) \phiy(y)$, which leads to 
\bse
\label{eq:finiteEigenvalueSquareInXDirection}
\ba
   &  \p_x^2 \phix = - \lambda_x^2 \phix  \quad && x\in(0,L_x) , \\
   &  \phix(0) = 0,                                              \\
   &  i \gamma \lambda \phix + \p_x \phix= 0, \quad &&  x=L_x,
\ea
\ese
and
\bse
\label{eq:finiteEigenvalueSquareInYDirection}
\ba
  &  \p_y^2 \phiy = - \lambda_y^2 \phiy  \quad && y\in(0,L_y) , \\
  &  \phiy(0) = 0,                                               \\
  &  i \gamma \lambda \phiy + \p_y \phiy= 0, \quad &&  y=L_y ,
\ea
\ese
where 
\ba
\label{eq:finiteEigenvalueSquareEigenvalueRelation}
   \lambda^2 = \lambda_x^2 + \lambda_y^2 .
\ea
 Note that the eigenvalue problems for $\phix$ and $\phiy$ have not been totally separated since $\lambda$ appears in the radiation BCs, not $\lambda_x$ and $\lambda_y$.
The subproblems~\eqref{eq:finiteEigenvalueSquareInXDirection} and~\eqref{eq:finiteEigenvalueSquareInYDirection} 
can be understood in a sense that if $(\phix, \lambda_x, \lambda)$, $(\phiy, \lambda_y, \lambda)$ and $(\lambda, \lambda_x, \lambda_y)$ 
satisfy~\eqref{eq:finiteEigenvalueSquareInXDirection},~\eqref{eq:finiteEigenvalueSquareInYDirection}, and~\eqref{eq:finiteEigenvalueSquareEigenvalueRelation} respectively, then $(\phi, \lambda)$ satisfies~\eqref{eq:finiteEigenvalueSquare2D}, where $\phi(x,y)=\phix(x)\phiy(y)$. 
It could be that~\cref{eq:finiteEigenvalueSquare2D} has eigenfunctions that are not separable, whether this is true depends on whether the set of separable eigenfunctions is complete.

The solution for $\phix$ is
\bse
\ba
   & \phix(x) = A_x \sin(\lambda_x x), \\
   & e^{2i\lambda_x L_x } = \f{\gamma- \f{\lambda_x}{\lambda}}{\gamma+\f{\lambda_x}{\lambda}} ,  \label{eq:phixEigEquation}
\ea
while the solution for $\phiy$ is
\ba
   & \phiy(y) = A_y \sin(\lambda_y y), \\
   & e^{2i\lambda_y L_y } = \f{\gamma- \f{\lambda_y}{\lambda} }{\gamma+ \f{\lambda_y}{\lambda} } .  \label{eq:phiyEigEquation}
\ea
\ese
This leads to a system of equations
\bse
\label{eq:continuosEigenvalueEquations}
   \ba
      & e^{2i\lambda_x L_x} = \dfrac{\gamma - \f{\lambda_x}{\lambda}}{\gamma + \f{\lambda_x}{\lambda}},  \label{eq:phixEigEquationII} \\
      & e^{2i\lambda_y L_y} = \dfrac{\gamma - \f{\lambda_y}{\lambda}}{\gamma + \f{\lambda_y}{\lambda}},  \label{eq:phiyEigEquationII} \\
      & \lambda^2 = \lambda_x^2 + \lambda_y^2 . \label{eq:lambdaphixyEigEquationII}
   \ea
\ese
It should be possible to show that equations~\eqref{eq:continuosEigenvalueEquations} have an infinite number of solutions
for any values of $\gamma$ and $L_x$ and $L_y$, except when either of the right-hand sides in~\cref{eq:phixEigEquationII} and~\cref{eq:phiyEigEquationII} is zero.
Solving the system of equations~\eqref{eq:continuosEigenvalueEquations} is equivalent to solving
\bse
\label{eq:continuosEigenvalueEquationsI}
\bat
   & 2i\lambda_x L_x = \log_{m_x} \left( \dfrac{\gamma - \f{\lambda_x}{\lambda}}{\gamma + \f{\lambda_x}{\lambda}} \right), \\
   & 2i\lambda_y L_y = \log_{m_y} \left( \dfrac{\gamma - \f{\lambda_y}{\lambda}}{\gamma + \f{\lambda_y}{\lambda}} \right), \\
   & \lambda^2 = \lambda_x^2 + \lambda_y^2,
\eat
\ese 
for each pair $\mv=(\mx,\my)$ with $m_x=0,\pm1,\pm2,\dots$ and $m_y=0,\pm1,\pm2,\dots$, and where $\log_n(z)$ is the $n$th branch of the logarithm, i.e.~$\log_n(z)= \Log(z) + 2n\pi i$. For each pair $\mv=(\mx,\my)$, let $(\lambda_{x,\mv}, \lambda_{y,\mv}, \lambda_{\mv})$ be a root of the system~\eqref{eq:continuosEigenvalueEquationsI}. Note that there could be more than one root or no roots for each branch, but we assume that equations in~\eqref{eq:continuosEigenvalueEquations} have an infinite number of solutions so we only need to focus on the pair with solution and if there is more than one solution, then  we just need a representative solution in each branch (it seems that there are two solutions for each $\mv$). Thus, it follows that
\bse
\label{eq:2dSommerfeldEigRelations}
\bat
   &  \lambda_{x,\mv} = \f{\mx\pi}{L_x} - \f{i}{2 L_x} \Log\left( \f{\gamma- \f{\lambda_{x,\mv}}{\lambda_{\mv}}}{\gamma+\f{\lambda_{x,\mv}}{\lambda_{\mv}}} \right), \quad&& \mx=0,\pm1,\pm2,\pm3,\ldots , \\
   &  \lambda_{y,\mv} = \f{\my\pi}{L_y} - \f{i}{2 L_y} \Log\left( \f{\gamma- \f{\lambda_{y,\mv}}{\lambda_{\mv}}}{\gamma+\f{\lambda_{y,\mv}}{\lambda_{\mv}}} \right), \quad&& \my=0,\pm1,\pm2,\pm3,\ldots , \\
   & \lambda_{\mv}^2 = \lambda_{x,\mv}^2 + \lambda_{y,\mv}^2.
\eat
\ese
This system in fact forms two subsystems of equations
\bse
\label{eq:2dSommerfeldEigRelationsI}
\bat
   &  \lambda_{x,\mv} = \f{\mx\pi}{L_x} - \f{i}{2 L_x} \Log\left( \f{\gamma- \f{\lambda_{x,\mv}}{\lambda_{\mv}}}{\gamma+\f{\lambda_{x,\mv}}{\lambda_{\mv}}} \right), \quad&& \mx=0,\pm1,\pm2,\pm3,\ldots , \\
   &  \lambda_{y,\mv} = \f{\my\pi}{L_y} - \f{i}{2 L_y} \Log\left( \f{\gamma- \f{\lambda_{y,\mv}}{\lambda_{\mv}}}{\gamma+\f{\lambda_{y,\mv}}{\lambda_{\mv}}} \right), \quad&& \my=0,\pm1,\pm2,\pm3,\ldots , \\
   & \lambda_{\mv} = \sqrt{\lambda_{x,\mv}^2 + \lambda_{y,\mv}^2}.
\eat
\ese
and
\bse
\label{eq:2dSommerfeldEigRelationsII}
\bat
   &  \lambda_{x,\mv} = \f{\mx\pi}{L_x} - \f{i}{2 L_x} \Log\left( \f{\gamma- \f{\lambda_{x,\mv}}{\lambda_{\mv}}}{\gamma+\f{\lambda_{x,\mv}}{\lambda_{\mv}}} \right), \quad&& \mx=0,\pm1,\pm2,\pm3,\ldots , \\
   &  \lambda_{y,\mv} = \f{\my\pi}{L_y} - \f{i}{2 L_y} \Log\left( \f{\gamma- \f{\lambda_{y,\mv}}{\lambda_{\mv}}}{\gamma+\f{\lambda_{y,\mv}}{\lambda_{\mv}}} \right), \quad&& \my=0,\pm1,\pm2,\pm3,\ldots , \\
   & \lambda_{\mv} = -\sqrt{\lambda_{x,\mv}^2 + \lambda_{y,\mv}^2}.
\eat
\ese
Here the square root is chosen to be the principal branch. One can show that if $(\lambda_{x,\mv}, \lambda_{y,\mv}, \lambda_{\mv})$ is the solution to~\eqref{eq:2dSommerfeldEigRelationsI} then $(\bar{\lambda}_{x,\mv}, \bar{\lambda}_{y,\mv}, -\bar{\lambda}_{\mv})$ solves~\eqref{eq:2dSommerfeldEigRelationsII}, and vice versa, where $\bar{z}$ is the complex conjugate of~$z$. Thus, without loss of generality, we only need to consider the system of equations in~\eqref{eq:2dSommerfeldEigRelationsI}.
Solutions to~\cref{eq:2dSommerfeldEigRelationsI} can be computed using the fixed-point iteration, $\mu=0,1,2,\ldots$,  
\bse
\label{eq:2dSommerfeldEigRelationsFPI}
\bat
   &  \lambda_{x,\mv}^{(\mu+1)} = \f{\mx\pi}{L_x} - \f{i}{2 L_x} 
        \Log\left( \f{\gamma- \f{\lambda_{x,\mv}^{(\mu)}}{\lambda_{\mv}^{(\mu)}}}{\gamma+\f{\lambda_{x,\mv}^{(\mu)}}{\lambda_{\mv}^{(\mu)}}} \right), \\
   &  \lambda_{y,\mv}^{(\mu+1)} = \f{\my\pi}{L_y} - \f{i}{2 L_y} 
      \Log\left( \f{\gamma- \f{\lambda_{y,\mv}^{(\mu)}}{\lambda_{\mv}^{(\mu)}}}{\gamma+\f{\lambda_{y,\mv}^{(\mu)}}{\lambda_{\mv}^{(\mu)}}} \right), \\
   & \lambda_{\mv}^{(\mu+1)} = \sqrt{ \left( \lambda^{(\mu)}_{x,\mv} \right)^2 + \left( \lambda^{(\mu)}_{y,\mv} \right)^2 }. 
\eat
\ese
with initial guess $\lambda_{x,\mv}^{(0)}= \f{\mx\pi}{L_x}$, and $\lambda_{y,\mv}^{(0)}= \f{\my\pi}{L_y}$.
This iteration seems to converge rapidly even for $\mx$ and~$\my$ small (e.g.~in $5$--$20$ iterations).

\mni

\mni
Equations~\cref{eq:2dSommerfeldEigRelationsI} are in a form that can be used to find the asymptotic form of the eigenvalues
for large $\mx\sp2+\my\sp2$.
If both $|\mx|$ and $|\my|$ are large then to leading order (take $|\gamma| \ge 1$ to avoid issues with the log terms in~\cref{eq:2dSommerfeldEigRelationsI})
\bse
\bat
   &  \lambda_{x,\mv} \sim \mHatx  , \\
   &  \lambda_{y,\mv} \sim \mHaty  , \\
   &  \lambda_{\mv} \sim  \sqrt{  \mHatx^2 + \mHaty^2   } 
\eat
where
\ba
   \mHatx \eqdef \f{\mx\pi}{L_x}, \qquad \mHaty \eqdef \f{\my\pi}{L_y} .
\ea
\ese
To next order
\bse
\label{eq:2dSommerfeldEigLeadingOrder}
\bat
   &  \lambda_{x,\mv} \sim \mHatx - \f{i}{2 L_x} \Log\left( \f{\gamma- \mTildex}{\gamma+\mTildex} \right) , \\
   &  \lambda_{y,\mv} \sim \mHaty - \f{i}{2 L_y} \Log\left( \f{\gamma- \mTildey}{\gamma+\mTildey} \right) ,
\eat
where
\ba
   \mTildex \eqdef \f{\mHatx}{ \sqrt{  \mHatx^2 + \mHaty^2}  }, \qquad
   \mTildey \eqdef \f{\mHaty}{ \sqrt{  \mHatx^2 + \mHaty^2}  }.
\ea
\ese
Note that $|\mTildex| < 1$, and $|\mTildey| < 1$ (since we assume $\mx$ and $\my$ both large hence they are nonzero) so that the log terms in~\cref{eq:2dSommerfeldEigLeadingOrder} will not have zero argument if $|\gamma| \ge 1$.
Using~\cref{eq:2dSommerfeldEigLeadingOrder} implies
\ba
  \lambda^2  =  \lambda_x^2 + \lambda_y^2 &\sim (\mHatx^2 + \mHaty^2) 
      - \f{i\mHatx}{L_x} \Log\Big( \f{\gamma- \mTildex}{\gamma+\mTildex} \Big) 
      - \f{i\mHaty}{L_y} \Log\Big( \f{\gamma- \mTildey}{\gamma+\mTildey} \Big), \nonumber\\
    &\sim (\mHatx^2 + \mHaty^2) \Big( 1 
      -  \f{i}{L_x} \f{\mHatx}{\mHatx^2 + \mHaty^2}  \Log\Big( \f{\gamma- \mTildex}{\gamma+\mTildex} \Big) 
      -  \f{i}{L_y} \f{\mHaty}{\mHatx^2 + \mHaty^2}  \Log\Big( \f{\gamma- \mTildey}{\gamma+\mTildey} \Big)
    \Big).
\ea
Thus, the eigenvalues for large $|\mx|$ and $|\my|$ have the asymptotic form (for $|\gamma| \ge 1$)
\bse
\label{eq:eig2Dsummary}
\shadedBoxWithShadow{align}{blue}{
    \lambda_{\mv}&\sim 
     \sqrt{\mHatx^2 + \mHaty^2} 
       -  \f{i}{2 L_x} \mTildex  \Log\Big( \f{\gamma- \mTildex}{\gamma+\mTildex} \Big) 
       -  \f{i}{2 L_y} \mTildey  \Log\Big( \f{\gamma- \mTildey}{\gamma+\mTildey} \Big) , \\
   & \mHatx \eqdef \f{\mx\pi}{L_x} , \qquad 
     \mHaty \eqdef \f{\my\pi}{L_y} , \qquad
     \mTildex \eqdef \f{\mHatx}{ \sqrt{  \mHatx^2 + \mHaty^2}  }, \qquad
     \mTildey \eqdef \f{\mHaty}{ \sqrt{  \mHatx^2 + \mHaty^2}  }.   \label{eq:somedefinitions}
}
\ese
Note that for $\gamma<0$
\begin{align}
   \dfrac{|\gamma - \mTildex|}{|\gamma + \mTildex|} > 1, \text{ when } m_x>0, \quad  \text{and} \quad  \dfrac{|\gamma - \mTildex|}{|\gamma + \mTildex|} < 1, \text{ when } m_x<0.
\end{align}
Since $m_x>0$ also implies $\mTildex>0$ and conversely, we get (similar argument for $m_y$ as well)
\begin{align}
   \mTildex  \Log\Big( \f{\gamma- \mTildex}{\gamma+\mTildex} \Big) > 0, \quad \text{and} \quad \mTildey  \Log\Big( \f{\gamma- \mTildey}{\gamma+\mTildey} \Big) > 0, \quad \text{for } \gamma < 0.
\end{align}
Hence, the imaginary part of $\lambda_{\mv}$ is always negative. Again, this is consistent with the property that the energy decays for open domain problems as shown later in Section~\ref{sec:energyEstimates}.
If only $|\mx|$ gets large but $|\my| \ll |\mx|$ then $\mTildex \sim 1$ and $\mTildey \sim 0$ (assume $m_x$ and $m_y$ are positive for simplicity, the other cases are similar). Thus, a similar argument shows the large eigenvalues take the form 
\bse
\shadedBoxWithShadow{align}{blue}{
  \lambda_{\mv} &\sim  \mHatx  -  \f{i}{2 L_x}  \Log\Big( \f{\gamma- 1}{\gamma+1} \Big)
}
while if only $|\my|$ gets large and $|\mx| \ll |\my|$ then
\shadedBoxWithShadow{align}{blue}{
  \lambda_{\mv} & \sim  \mHaty -  \f{i}{2 L_y} \Log\Big( \f{\gamma- 1}{\gamma+1} \Big)   .
}
\ese


\subsubsection{Quarter plane problem with Engquist-Majda RBCs}

Now consider the eigenvalue problem on the rectangle $\Omega=[0,L_x]\times[0,L_y]$
with Dirichlet boundary conditions at $x=0$ and $y=0$ and second-order Engquist-Majda radiation boundary conditions at $x=L_x$  and $y=L_y$,
\bse
\label{eq:finiteEigQuarterPlaneEngquistMajda}
\shadedBoxWithShadow{alignat=2}{orange}{
   & \Delta \phi = -\lambda^2 \phi ,                                      \quad &&  \xv\in\Omega, \\
   &  \phi(\xv)=0,                                                        \quad && x=0,~ y\in[0,L_y], \\
   &  \phi(\xv)=0,                                                        \quad && y=0,~ x\in[0,L_x], \\
   &  i \gamma \lambda \p_x \phi + \p_x^2 \phi + \half \p_y^2 \phi = 0,   \quad &&  x=L_x,   \label{eq:finiteEigQuarterPlaneEngquistMajdaEMx}\\
   &  i \gamma \lambda \p_y\phi  + \half \p_x^2 \phi + \p_y^2 \phi= 0,    \quad &&  y=L_y.   \label{eq:finiteEigQuarterPlaneEngquistMajdaEMy}
}
\ese
Making the ansatz of a separable solution,  $\phi(x,y) = \phix(x) \phiy(y)$ as was done for the Sommerfeld-type RBCs in~\cref{eq:finiteEigenvalueSquare2D}
leads to
\bse
\ba
   & \phix(x) = A_x \sin(\lambda_x x), \\
   & \phiy(y) = A_y \sin(\lambda_y y),
\ea
Substitution into the EM RBCs~\cref{eq:finiteEigQuarterPlaneEngquistMajdaEMx} and~\cref{eq:finiteEigQuarterPlaneEngquistMajdaEMy}
gives the following eigenvalue equations
\ba   
   & i \gamma \lambda \lambda_x \cos(\lambda_x L_x) - (\lambda_x^2 +\half\lambda_y^2) \sin(\lambda_x L_x ) = 0 , \\
   & i \gamma \lambda \lambda_y \cos(\lambda_y L_y) - (\lambda_y^2 +\half\lambda_x^2) \sin(\lambda_y L_y ) = 0 , \\
   & \lambda^2 = \lambda_x^2 + \lambda_y^2 .
\ea
\ese
These eigenvalue equations can also be written as 
\bse
\label{eq:2dEngquistMajdaEigRelations}
\shadedBoxWithShadow{alignat=2}{blue}{
   &  \lambda_{x,\mv} = \f{\mx\pi}{L_x} - \f{i}{2 L_x} 
        \Log\Big( \f{\lambda_{x,\mv}^2 +\half\lambda_{y,\mv}^2 - \gamma\lambda_{\mv}\lambda_{x,\mv}}{\lambda_{x,\mv}^2 +\half\lambda_{y,\mv}^2 + \gamma\lambda_{\mv}\lambda_{x,\mv}} \Big), 
           \quad&& \mx=0, \pm1,\pm2,\ldots , \\
   &  \lambda_{y,\mv} = \f{\my\pi}{L_y} - \f{i}{2 L_y} 
     \Log\Big( \f{\lambda_{y,\mv}^2 +\half\lambda_{x,\mv}^2 - \gamma\lambda_{\mv}\lambda_{y,\mv}}{\lambda_{y,\mv}^2 +\half\lambda_{x,\mv}^2 + \gamma\lambda_{\mv}\lambda_{y,\mv}}  \Big),
          \quad&& \my=0,\pm1,\pm2,\ldots , \\
   &  \lambda_{\mv}^2 = \lambda_{x,\mv}^2 + \lambda_{y,\mv}^2  ,  
}
\ese
which are of a form amenable to approximation for large $m_x$ and $m_y$.
Solutions to~\cref{eq:2dEngquistMajdaEigRelations} can be computed using the fixed-point iteration, $\mu=0,1,2,\ldots$,  
\bse
\label{eq:2dEngquistMajdaEigRelationsFPI}
\bat
   & r_x^{(\mu)} = \f{\mx\pi}{L_x} - \f{i}{2 L_x} 
       \Log\Big( \f{\lambda_{x,\mv}^2 +\half\lambda_{y,\mv}^2 - \gamma\lambda_{\mv}\lambda_{x,\mv}}{\lambda_{x,\mv}^2 +\half\lambda_{y,\mv}^2 + \gamma\lambda_{\mv}\lambda_{x,\mv}} \Big)^{(\mu)}
       -\lambda_{x,\mv}^{(\mu)},
     \qquad &&\text{(residual)},  \\
   & r_y^{(\mu)} = \f{\my\pi}{L_y} - \f{i}{2 L_y} 
      \Log\Big( \f{\lambda_{y,\mv}^2 +\half\lambda_{x,\mv}^2 - \gamma\lambda_{\mv}\lambda_{y,\mv}}{\lambda_{y,\mv}^2 +\half\lambda_{x,\mv}^2 + \gamma\lambda_{\mv}\lambda_{y,\mv}}  \Big)^{(\mu)}
       -\lambda_{y,\mv}^{(\mu)},
      \qquad &&\text{(residual)}, \\
   &  \lambda_{x,\mv}^{(\mu+1)} = \lambda_{x,\mv}^{(\mu)} +  r_x^{(\mu)}, \\
   &  \lambda_{y,\mv}^{(\mu+1)} = \lambda_{y,\mv}^{(\mu)} +  r_y^{(\mu)} 
\eat
\ese
with initial guess $\lambda_{x,\mv}^{(0)}= \f{\mx\pi}{L_x}$, and $\lambda_{y,\mv}^{(0)}= \f{\my\pi}{L_y}$.
Here $r_x^{(\mu)}$ and $r_y^{(\mu)}$ denote the residuals (which can be used to check convergence).
This iteration converges quite rapidly even for $\mx$ and $\my$ small (e.g.~in $5$--$50$ iterations). 

Using $\lambda_{\mv}^2 = \lambda_{x,\mv}^2 + \lambda_{y,\mv}^2$, then~\cref{eq:2dEngquistMajdaEigRelations} can be rewritten as
\bse
\shadedBoxWithShadow{alignat=2}{blue}{
   &  \lambda_{x,\mv} = \f{\mx\pi}{L_x} - \f{i}{2 L_x} 
        \Log\Big( \f{\f{1}{2}( \f{\lambda_{x,\mv}}{\lambda_{\mv}} + \f{\lambda_{\mv}}{\lambda_{x,\mv}}) - \gamma}{\f{1}{2}( \f{\lambda_{x,\mv}}{\lambda_{\mv}} + \f{\lambda_{\mv}}{\lambda_{x,\mv}}) + \gamma} \Big), 
           \quad&& \mx=0, \pm1,\pm2,\ldots , \\
   &  \lambda_{y,\mv} = \f{\my\pi}{L_y} - \f{i}{2 L_y} 
      \Log\Big( \f{\f{1}{2}( \f{\lambda_{y,\mv}}{\lambda_{\mv}} + \f{\lambda_{\mv}}{\lambda_{y,\mv}}) - \gamma}{\f{1}{2}( \f{\lambda_{y,\mv}}{\lambda_{\mv}} + \f{\lambda_{\mv}}{\lambda_{y,\mv}}) + \gamma} \Big),
          \quad&& \my=0,\pm1,\pm2,\ldots , \\
   &  \lambda_{\mv}^2 = \lambda_{x,\mv}^2 + \lambda_{y,\mv}^2  ,  
}
\ese
Thus, for large $\mx$ and $\my$ we find
\bse
\label{eq:quarterPlane2DEM}
\shadedBoxWithShadow{align}{blue}{
    \lambda_{\mv}&\sim 
    \sqrt{\mHatx^2 + \mHaty^2}  \\
    &\qquad     -  \f{i}{2 L_x} \mTildex  \Log\Big( \f{\half(\mTildex^{-1}+\mTildex)-\gamma}{\half(\mTildex^{-1}+\mTildex) + \gamma} \Big)  \\ 
    &\qquad     -  \f{i}{2 L_y} \mTildey  \Log\Big( \f{\half(\mTildey^{-1}+\mTildey)-\gamma}{\half(\mTildey^{-1}+\mTildey) + \gamma} \Big)  . 
}
\ese
Using similar arguments as in Section~\ref{subsec:finiteDomainEigenvalueBoxSF},
if only $|\mx|$ is large and $|\my| \ll |\mx|$, then
\shadedBoxWithShadow{align}{blue}{
  \lambda_{\mv} & \sim  \mHatx -  \f{i}{2 L_x} \Log\Big( \f{1 - \gamma}{1 + \gamma} \Big)   .
}
while if only $|\my|$ is large and $|\mx| \ll |\my|$, then
\shadedBoxWithShadow{align}{blue}{
  \lambda_{\mv} & \sim  \mHaty -  \f{i}{2 L_y} \Log\Big( \f{1-\gamma}{1+\gamma} \Big)   .
}



\subsubsection{Least damped mode for quarter plane problems}
In this section, we discuss approximations for eigenvalues with the least damping (eigenvalues with smallest imaginary part in magnitude) for the case when $\gamma=-1$. Without loss of generality, we assume $\mx$ and $\my$ are positive for  the remainder of the section.

\mni
\textbf{Quarter plane problem with Sommerfeld RBCs.} 

Recall that the approximation for the large eigenvalues when $\mx$ and $\my$ are large is given by
\ba
\label{eq:asymptoticApproximationQuarter2DS}
  \lambda_{\mv}  \sim \sqrt{\mHatx^2 + \mHaty^2} 
      - \f{i\mTildex}{2 L_x} \Log\Big( \f{\gamma- \mTildex}{\gamma+\mTildex} \Big) 
      - \f{i\mTildey}{2 L_y} \Log\Big( \f{\gamma- \mTildey}{\gamma+\mTildey} \Big).
\ea
If $\mx$ is large and $|\my| \ll |\mx|$, then
\bse
\ba
\label{eq:asymptoticApproximationQuarter2DSmx}
   \lambda_{\mv} &\sim  \mHatx  -  \f{i}{2 L_x}  \Log\Big( \f{\gamma- 1}{\gamma+1} \Big),
\ea
and if $\my$ large and $|\mx| \ll |\my|$, then
\ba
\label{eq:asymptoticApproximationQuarter2DSmy}
   \lambda_{\mv} & \sim  \mHaty -  \f{i}{2 L_y} \Log\Big( \f{\gamma- 1}{\gamma+1} \Big).
\ea
\ese
We observe that the approximations for either $|\my| \ll |\mx|$ in~\eqref{eq:asymptoticApproximationQuarter2DSmx} or $|\mx| \ll |\my|$ in~\eqref{eq:asymptoticApproximationQuarter2DSmy} lead to a large imaginary part (in magnitude) for $\lambda_{\mv}$ as $\gamma\to -1$. Consequently, the least damped modes occur when $\mx$ and $\my$ are both large and proportional to each other ($\mx= r\my$, for some constant $r$). 
The approximation of the imaginary part of $\lambda_\mv$ is thus found from~\eqref{eq:asymptoticApproximationQuarter2DS}
\ba
   \hat{f}(\mx,\my,L_x,L_y) \eqdef   
     -  \f{\mTildex}{2 L_x} \ln\Big( \f{1 + \mTildex}{1-\mTildex} \Big) 
     - \f{\mTildey}{2 L_y} \ln\Big( \f{1 + \mTildey}{1-\mTildey} \Big),
\ea
where we have substituted $\gamma=-1$ and changed to the real-valued natural logarithm since the arguments are now positive (since $0<\mTildex, \mTildey<1$).
Introduce the ratios $r$ and $s$,
\ba
    r \eqdef \f{\mx}{\my}, \qquad s \eqdef \f{L_x}{L_y} .
\ea
Then 
\bse
\label{eq:leastDampedEigenModesRS}
\ba
   & \f{\mHatx}{\mHaty} = \f{r}{s}, \\
   & \sqrt{\mHatx^2 + \mHaty^2} = \mHaty \sqrt{\f{r^2}{s^2} +1 }, \\
   & \mTildex = \f{(r/s)}{\sqrt{\f{r^2}{s^2} +1 }} = \f{r}{\sqrt{r^2 + s^2}}, \\
   & \mTildey = \f{1}{\sqrt{\f{r^2}{s^2} +1 }} = \f{s}{\sqrt{r^2 + s^2}}  , 
\ea
\ese
Whence $f =  L_y \hat{f}$ can be written as a function of $r$ and $s$
\ba
   f(r,s) \eqdef 
    - \half \f{r/s}{\sqrt{r^2 + s^2}} \ln\left( \f{1 +\f{r}{\sqrt{r^2 + s^2}}}{1 - \f{r}{\sqrt{r^2 + s^2}}} \right) 
    - \half \f{s}{\sqrt{r^2 + s^2}} \ln\left( \f{1 + \f{s}{\sqrt{r^2 + s^2}}}{1 - \f{s}{\sqrt{r^2 + s^2}}} \right)
\ea 
Note that $f(r,s)$ is almost a function of $r/s$. In fact, with $u=r/s$ then the above can be written as
\ba
\label{eq:leastDampedEigenModesEquationSF}
   f(r,s) =  - \dfrac{1}{2s} \f{u}{\sqrt{u^2 + 1}} \ln\left( \f{1 +\f{u}{\sqrt{u^2 + 1}}}{1 - \f{u}{\sqrt{u^2 + 1}}} \right) 
    - \half \f{1}{\sqrt{u^2 + 1}} \ln\left( \f{1 + \f{1}{\sqrt{u^2 + 1}}}{1 - \f{1}{\sqrt{u^2 + 1}}} \right)
\ea 
Given a domain $[0,L_x]\times[0,L_y]$, which defines the aspect ratio $s=L_x/L_y$, the maximum of $f(r,s)$,
\ba
      F_{\ssf SF}(s) \eqdef \max_{r>0} f(r,s)
\ea
then determines the smallest imaginary part (in magnitude) of $\lambda_\mv$ for the Sommerfeld RBC. In general, there is no closed-form formula for the maximum of $f(r,s)$ for a given $s$ due to the extra term $1/s$ in~\eqref{eq:leastDampedEigenModesEquationSF}. Figure~\ref{fig:leastDampedModeQuarterPlane} (top) illustrates the function $f$ as well as the maximum and the values where $f$ attains its maximum for different values of $s$.
For a special case, when $s=1$ (meaning $L_x=L_y=L$), it can be shown that $f$ attains its maximum at $r=1$ (where $\mx=\my$), giving the least damped mode with approximate eigenvalue
\ba
   \lambda_{\mv} & \sim \sqrt{\mHatx^2 + \mHaty^2} - \dfrac{i}{\sqrt{2}L}\ln \left ( \dfrac{1 + 1/\sqrt{2}}{1-1/\sqrt{2}} \right) \notag \\
   & \approx \sqrt{\mHatx^2 + \mHaty^2} -\dfrac{1.2465i}{L}.
\ea
As we can see, the estimate is consistent with the plots in Figure~\ref{fig:leastDampedModeQuarterPlane}.

\mni
\textbf{Quarter plane problem with Engquist-Majda RBCs.}

Similar to the Sommerfeld case, the least damped modes occur when $\mx$ and $\my$ are both large and proportional to each other. 
The approximation of the imaginary part of $\lambda_\mv$ from~\eqref{eq:quarterPlane2DEM} with $\gamma=-1$ is given by (again assume $\mx$ and $\my$ are positive)
\ba
   \hat{f}(\mx,\my,L_x,L_y) \eqdef   
      -  \f{1}{2 L_x} \mTildex  \ln \left( \f{\half(\mTildex^{-1}+\mTildex) + 1}{\half(\mTildex^{-1}+\mTildex) - 1} \right)
       -  \f{1}{2 L_y} \mTildey  \ln\left( \f{\half(\mTildey^{-1}+\mTildey) + 1}{\half(\mTildey^{-1}+\mTildey) - 1} \right)  .
\ea
Note that since $\mTildex^{-1}+\mTildex > 2$ for $0 < \mTildex <1$ (similar for $\mTildey$), the arguments in the logarithm are positive.
Using the same definitions for $r$ and $s$ as above, the function $f(r,s)$ in this case is given by
\ba
   f(r,s) &\eqdef 
    - \half \f{r/s}{\sqrt{r^2 + s^2}} \ln\left( \f{\half\left( \f{\sqrt{r^2 + s^2}}{r} + \f{r}{\sqrt{r^2 + s^2}} \right) + 1}{\half\left( \f{\sqrt{r^2 + s^2}}{r} + \f{r}{\sqrt{r^2 + s^2}} \right) - 1} \right) \notag \\
    &\qquad\quad - \half \f{s}{\sqrt{r^2 + s^2}} \ln\left( \f{\half\left( \f{\sqrt{r^2 + s^2}}{s} + \f{s}{\sqrt{r^2 + s^2}} \right) + 1}{\half\left( \f{\sqrt{r^2 + s^2}}{s} + \f{s}{\sqrt{r^2 + s^2}} \right) - 1} \right).
\ea
The maximum of $f$ (for given $s$)  determines the least damped modes. Again, there is no closed-form formula for a general $s$. The plots of $f(r,s)$ for some values of $s$ are given in Figure~\ref{fig:leastDampedModeQuarterPlane} (bottom). For the special case when $s=1$, again, it can be shown that the maximum is attained at $r=1$, giving
\ba
   \lambda_{\mv} & \sim \sqrt{\mHatx^2 + \mHaty^2} - \dfrac{i}{\sqrt{2}L}\ln \left ( \dfrac{\half (\sqrt{2} + 1/\sqrt{2}) + 1 }{\half (\sqrt{2} + 1/\sqrt{2}) - 1} \right), \notag \\
   & \approx \sqrt{\mHatx^2 + \mHaty^2} -\dfrac{2.49290i}{L}.
\ea
We see that the imaginary part of the least damped eigenvalue of EM RBC is twice that of Sommerfeld RBC. 
{
\newcommand{\figw}{4.9cm}
\newcommand{\figwb}{5.0cm}
\newcommand{\figh}{5.7cm}
\begin{figure}[htb]
\begin{center}
\begin{tikzpicture}
   \useasboundingbox (0,.65) rectangle (3.5*\figw,2*\figh);  

  \begin{scope}[yshift=1*\figh]
     \figByWidth{0.00*\figw}{0}{fig/LeastDampedModeQuarterPlaneSFCurves}{\figwb}[0.][0.][0.][0.]
     \figByWidth{1.10*\figw}{0}{fig/LeastDampedModeQuarterPlaneSFModeRatio}{\figw}[0.][0.][0.][0.]
     \figByWidth{2.20*\figw}{0}{fig/LeastDampedModeQuarterPlaneSFImagLambda}{\figw}[0.][0.][0.][0.]
   \end{scope} 
  \begin{scope}[yshift=0*\figh]
     \figByWidth{0.00*\figw}{0}{fig/LeastDampedModeQuarterPlaneEMCurves}{\figwb}[0.][0.][0.][0.]
     \figByWidth{1.10*\figw}{0}{fig/LeastDampedModeQuarterPlaneEMModeRatio}{\figw}[0.][0.][0.][0.]
     \figByWidth{2.20*\figw}{0}{fig/LeastDampedModeQuarterPlaneEMImagLambda}{\figw}[0.][0.][0.][0.]
   \end{scope} 
\end{tikzpicture}
\end{center}
\caption{Least damped modes for a quarter plane problem.
   Left: Curves $f(r,s)$ for $r=m_x/m_y$ and $s=L_x/L_y$. 
   Middle: mode ratio $m_x/m_y$ as function of $s=L_x/L_y$.
   Right: Imaginary part of the least damped mode as function of $s=L_x/L_y$.
    Top: Sommerfeld RBC.
    Bottom: EM RBC.
    }
\label{fig:leastDampedModeQuarterPlane}
\end{figure}
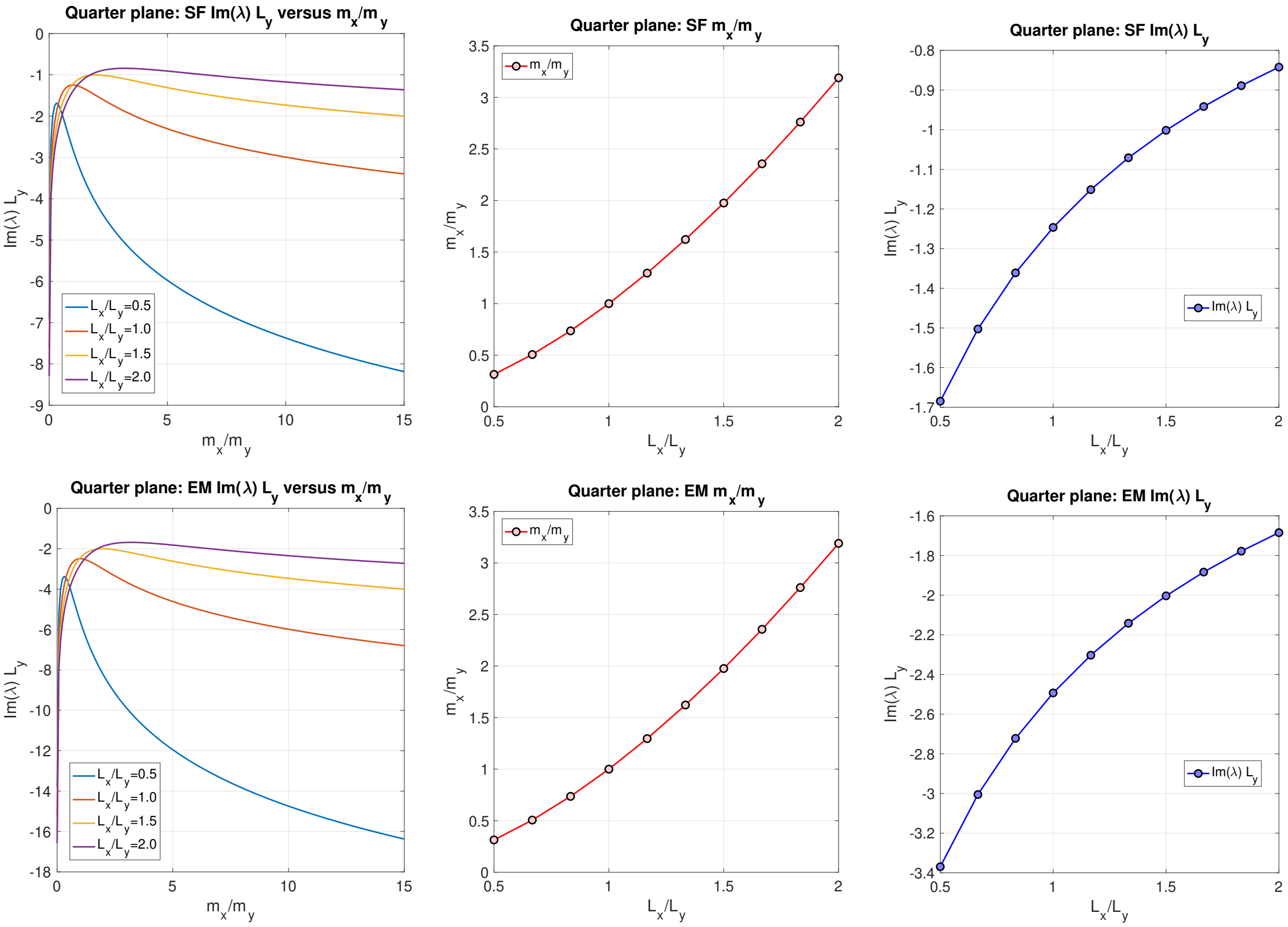
}


\subsubsection{Waveguide problem with Sommerfeld RBCs} \label{sec:waveGuideTwoDimensions}


Consider the following eigenvalue problem for a waveguide on the rectangular domain $\Omega=[-L_x,L_x]\times[0,L_y]$
with Dirichlet boundary conditions at $y=0$ and $y=L_y$ and Sommerfeld conditions at $x=-L_x$ and $x=L_x$,
\bse
\label{eq:finiteEigenvalueWaveGuide}
\shadedBoxWithShadow{alignat=3}{orange}{
   & \Delta \phi = -\lambda^2 \phi ,           \quad &&  \xv\in\Omega, \\
   &  \phi=0,                                  \quad &&  y=0,   ~&& x\in[-L_x,L_x], \\
   &  \phi=0,                                  \quad &&  y=L_y, ~&& x\in[-L_x,L_x], \\
   &  i \gamma \lambda \phi - \p_x \phi= 0,    \quad &&  x=-L_x,   ~&& y\in[0,L_y],    \\
   &  i \gamma \lambda \phi + \p_x \phi= 0,    \quad &&  x=L_x, ~&& y\in[0,L_y]   .
}
\ese
Making the ansatz $\phi(x,y) = \phix(x) \phiy(y)$ leads to 
\bse
\bat
   &  \p_x^2 \phix = - \lambda_x^2 \phix      \quad &&  x\in(-L_x,L_x) , \\
   &  i \gamma \lambda \phix - \p_x \phix= 0, \quad &&  x=-L_x,          \\
   &  i \gamma \lambda \phix + \p_x \phix= 0, \quad &&  x=L_x,
\eat
\ese
and
\bse
\bat
  &  \p_y^2 \phiy = - \lambda_y^2 \phiy,  \quad && y\in(0,L_y) , \\
  &  \phiy = 0,         \quad &&  y=0,                                     \\
  &  \phiy=0, \quad &&  y=L_y,
\eat
\ese
where 
\ba
   \lambda^2 = \lambda_x^2 + \lambda_y^2 .
\ea

\mni
The solution for $\phix$ is (see Section~\ref{sec:finiteDomainEigenvalueTwoRaditionBCs})
\bse
\ba
   &  \phix(x) = \cos(\lambda_{x,\mv} x), \\
   & \lambda_{x,\mv} = 
                   \dfrac{ \mx\pi}{L_x}  - \dfrac{i}{2L_x} \Log\left( \dfrac{ \f{\lambda_{x,\mv}}{\lambda_{\mv}}-\gamma  }{ \f{\lambda_{x,\mv}}{\lambda_{\mv}}+\gamma } \right) ,  &   \mx= 0, \pm 1, \pm 2, \ldots ,  \label{eq:finiteEigenvalueTwoSommerfeldWaveGuideA}
\ea
or 
\ba
   &  \phix(x) =  \sin(\lambda_{x,\mv} x), \\
   & \lambda_{x,\mv} = 
                   \dfrac{ \mx \pi}{ L_x}    - \dfrac{i}{2L_x} \Log\left( \dfrac{\gamma- \f{\lambda_{x,\mv}}{\lambda_{\mv}} }{\gamma+ \f{\lambda_{x,\mv}}{\lambda_{\mv}} } \right) ,  & \mx= 0, \pm 1, \pm 2, \ldots , 
  \label{eq:finiteEigenvalueTwoSommerfeldWaveGuideB}
\ea
\ese
The solution for $\phiy$ is 
\bse
\ba
   & \phiy(y) = \sin( \lambda_{y,\my} y), \\
   &  \lambda_{y,\my} = \f{\my \pi}{L_y} ,  \quad && \my=1,2,3,\ldots.  \label{eq:phiyEigEquationWaveGuide}
\ea
\ese
For each value of $\lambda_{y,\my}$ in~\cref{eq:phiyEigEquationWaveGuide}, 
equations~\cref{eq:finiteEigenvalueTwoSommerfeldWaveGuideA} or~\cref{eq:finiteEigenvalueTwoSommerfeldWaveGuideB} define values for $\lambda_{x,\mv}$
with $\lambda_{\mv}=\pm \sqrt{\lambda_{x,\mv}^2 + \lambda_{y,\my}^2}$.

\mni
The waveguide has modes with very little damping (the magnitude of the imaginary part is very small). These modes occur when $m_y$ is large and $m_x$ is small.
Assume then that $m_y \gg 1$ and $m_x$ is order one. Then using $\lambda_{\mv} \approx  \mHaty$  (or $\lambda_{\mv} \approx  -\mHaty$ but for simplicity we consider only one case here as the arguments for the other case are similar)
and $\Log((1-\eps)/(1+\eps)) = -2\eps + O(\eps^3)$ in~\cref{eq:finiteEigenvalueTwoSommerfeldWaveGuideB} (also similar procedure for the formula in \eqref{eq:finiteEigenvalueTwoSommerfeldWaveGuideA}) gives
\bse
\ba
   \lambda_{x,\mv} & \sim
                     \mHatx  - \dfrac{i}{2L_x} \Log\left( \dfrac{\gamma - \f{\lambda_{x,\mv}}{\mHaty} }{\gamma + \f{\lambda_{x,\mv}}{\mHaty} } \right) , \\
                   &= \mHatx  - \dfrac{i}{2L_x} \Log\left( \dfrac{1 - \f{\lambda_{x,\mv}}{\gamma \mHaty} }{1 + \f{\lambda_{x,\mv}}{\gamma\mHaty} } \right) , \\
                   &\sim \mHatx  - \dfrac{i}{2L_x} \Big( - 2 \f{\lambda_{x,\mv}}{\gamma \mHaty} \Big).
  \label{eq:finiteEigenvalueTwoSommerfeldWaveGuideC}
\ea
Solving~\cref{eq:finiteEigenvalueTwoSommerfeldWaveGuideC} for $\lambda_{x,\mv}$ gives
\ba
     \lambda_{x,\mv} & \sim  \f{ \mHatx }{ 1 - \dfrac{i}{L_x}\dfrac{1}{\gamma \mHaty}  }, \\
     & \sim  \mHatx \left( 1 + \dfrac{i}{L_x}   \f{1}{\gamma \mHaty} \right), \\
     & \sim  \mHatx + i \f{\mHatx}{\gamma L_x \mHaty}.
\ea
\ese
Now consider 
\ba
   \lambda_{\mv}^2 &= \lambda_{x,\mv}^2 + \lambda_{y, \mv}^2, \notag \\
   & \sim \mHaty^2 + \mHatx^2 + 2 i \f{\mHatx^2}{\gamma L_x \mHaty} - \f{\mHatx^2}{(\gamma L_x \mHaty)^2}, \notag \\
   &  \sim \mHaty^2 + 2 i \f{\mHatx^2}{\gamma L_x \mHaty},  \quad (\mHatx \ll \mHaty) \notag \\
   & = \mHaty^2 \left( 1 +   2 i \f{\mHatx^2}{\gamma L_x \mHaty^3} \right) .
\ea
Thus, with $\lambda_{\mv} = \sqrt{\lambda_{x,\mv}^2 + \lambda_{y, \mv}^2}$
\ba
   \lambda_{\mv} &=  \mHaty \sqrt{ 1 +   2 i \f{\mHatx^2}{\gamma L_x \mHaty^3} }, \notag \\
                 & \sim \mHaty \left( 1 + i \f{\mHatx^2}{\gamma L_x \mHaty^3} \right), \notag \\
                 & = \mHaty +  i \f{\mHatx^2}{\gamma L_x \mHaty^2} . 
\ea
Note that if we use the branch $\lambda_{\mv} = -\sqrt{\lambda_{x,\mv}^2 + \lambda_{y, \mv}^2}$ to start with, then $\lambda_{\mv} \sim -\mHaty$ and 
\begin{align}
   \lambda_{x,\mv} & \sim  \mHatx - i \f{\mHatx}{\gamma L_x \mHaty},
\end{align}
which gives the approximation for $\lambda_{\mv}$ as
\ba
   \lambda_{\mv} &=  -\mHaty \sqrt{ 1 -   2 i \f{\mHatx^2}{\gamma L_x \mHaty^3} }, \notag \\
                 & \sim -\mHaty \left( 1 - i \f{\mHatx^2}{\gamma L_x \mHaty^3} \right), \notag \\
                 & = -\mHaty +  i \f{\mHatx^2}{\gamma L_x \mHaty^2} . 
\ea
In summary, the leading order approximation to the imaginary part of $\lambda_{\mv}$ for $|m_y|\gg 1$ and $|m_x| \ll |m_y|$ derived from formula for $\lambda_{x,\mv}$ in \eqref{eq:finiteEigenvalueTwoSommerfeldWaveGuideB} is given by, 
\shadedBoxWithShadow{align}{blue}{
\lambda_{\mv} \sim \pm\mHaty  + i \f{\mHatx^2}{\gamma L_x \mHaty^2} = \pm \f{ m_y\pi}{L_y}  + i \f{ m_x^2 L_y^2}{\gamma m_y^2 L_x^3}  \qquad \text{(waveguide)}.  \label{eq:waveGuideEigenvalue}
}
The form of~\cref{eq:waveGuideEigenvalue} can be compared to~\cref{eq:eig2Dsummary}. For $\my\gg 1$,
the imaginary part of the eigenvalue in~\cref{eq:waveGuideEigenvalue} for the waveguide goes to zero like $1/\my^2$ while for the open domain the imaginary part is constant to leading order.

\subsection{Eigenvalue problems in three-dimensional rectangular coordinates} \label{sec:finiteDomainEigenvalueBox3D}

\newcommand{\lamxEM}{\half(\lambda_{\mv}^2 + \lambda_{x,\mv}^2)}
\newcommand{\lamyEM}{\half(\lambda_{\mv}^2 + \lambda_{y,\mv}^2)}
\newcommand{\lamzEM}{\half(\lambda_{\mv}^2 + \lambda_{z,\mv}^2)}

\subsubsection{Octant plane problem with Sommerfeld RBCs}
Consider the following octant eigenvalue problem on the cube $\Omega=[0,L_x]\times[0,L_y]\times[0,L_z]$
with Dirichlet boundary conditions at $x=0$, $y=0$, and $z=0$, and with Sommerfeld at $x=L_x$, $y=L_y$, and $z=L_z$,
\bse
\label{eq:finiteEigenvalueSquare}
\shadedBoxWithShadow{alignat=3}{orange}{
   & \Delta \phi = -\lambda^2 \phi ,           \qquad &&  \xv\in\Omega, \\
   &  \phi(\xv)=0,                             \qquad && x=0,~ y\in[0,L_y],~ z\in[0,L_z], \\
   &  \phi(\xv)=0,                             \qquad && y=0,~ x\in[0,L_x],~ z\in[0,L_z], \\
   &  \phi(\xv)=0,                             \qquad && z=0,~ x\in[0,L_x],~ y\in[0,L_y], \\
   &  i \gamma \lambda \phi + \p_x \phi= 0, \qquad &&  x=L_x,~ y\in[0,L_y],~ z\in[0,L_z],     \\ 
   &  i \gamma \lambda \phi + \p_y \phi= 0, \qquad &&  y=L_y,~ x\in[0,L_x],~ z\in[0,L_z],     \\
   &  i \gamma \lambda \phi + \p_z \phi= 0, \qquad &&  z=L_z,~ x\in[0,L_x],~ y\in[0,L_y].
}
\ese
Following the approach in Section~\cref{sec:finiteDomainEigenvalueBox} leads to the eigenvalue equations for 
Sommerfeld RBCs,
\bse
\label{eq:3dSommerfeldEigRelations}
\shadedBoxWithShadow{alignat=2}{blue}{
   &  \lambda_{x,\mv} = \f{\mx\pi}{L_x} - \f{i}{2 L_x} 
        \Log\Big( \f{\gamma - \f{\lamx}{\lambda}}{\gamma+\f{\lamx}{\lambda}} \Big), \quad&& \mx=0,\pm1,\pm2,\ldots , \\
   &  \lambda_{y,\mv} = \f{\my\pi}{L_y} - \f{i}{2 L_y} 
        \Log\Big( \f{\gamma - \f{\lamy}{\lambda}}{\gamma+\f{\lamy}{\lambda}} \Big),  \quad&& \my=0,\pm1,\pm2,\ldots , \\
   &  \lambda_{z,\mv} = \f{\mz\pi}{L_z} - \f{i}{2 L_z} 
         \Log\Big( \f{\gamma - \f{\lamz}{\lambda}}{\gamma+\f{\lamz}{\lambda}} \Big),   \quad&& \mz=0,\pm1,\pm2,\ldots , \\        
   &  \lambda_{\mv}^2 = \lambda_{x,\mv}^2 + \lambda_{y,\mv}^2 +\lambda_{z,\mv}^2 ,  
}
\ese
For large $\mx$, $\my$, and $\mz$
\bse
\label{eq:octantEigLargeSommerfeld}
\shadedBoxWithShadow{align}{blue}{
    \lambda_{\mv}&\sim 
    \pm \sqrt{\mHatx^2 + \mHaty^2+ \mHatz^2} \nonumber \\
   &\qquad     -  \f{i}{2 L_x} \mTildex  \Log\Big( \f{\gamma- \mTildex}{\gamma+\mTildex} \Big)   
               -  \f{i}{2 L_y} \mTildey  \Log\Big( \f{\gamma- \mTildey}{\gamma+\mTildey} \Big) 
               -  \f{i}{2 L_z} \mTildez  \Log\Big( \f{\gamma- \mTildez}{\gamma+\mTildez} \Big) ,  \\
   & \mHatx \eqdef \f{\mx\pi}{L_x} , \qquad 
     \mHaty \eqdef \f{\my\pi}{L_y} , \qquad
     \mHatz \eqdef \f{\mz\pi}{L_z} , \\
   &
     \mTildex \eqdef \f{\mHatx}{ \sqrt{  \mHatx^2 + \mHaty^2+ \mHatz^2} }, \qquad
     \mTildey \eqdef \f{\mHaty}{ \sqrt{  \mHatx^2 + \mHaty^2+ \mHatz^2} }, \qquad    
     \mTildez \eqdef \f{\mHatz}{ \sqrt{  \mHatx^2 + \mHaty^2+ \mHatz^2} }.   
}
\ese

\subsubsection{Octant plane problem with Engquist-Majda RBCs}

Now consider the octant eigenvalue problem on the cube $\Omega=[0,L_x]\times[0,L_y]\times[0,L_z]$,
with Dirichlet boundary conditions at $x=0$, $y=0$, and $z=0$,  EM conditions at $x=L_x$, $y=L_y$, and $z=L_z$,
\bse
\label{eq:finiteEigenvalueSquareEM}
\shadedBoxWithShadow{alignat=3}{orange}{
   & \Delta \phi = -\lambda^2 \phi ,           \quad &&  \xv\in\Omega, \\
   &  \phi(\xv)=0,                             \quad && x=0,~ y\in[0,L_y],~ z\in[0,L_z], \\
   &  \phi(\xv)=0,                             \quad && y=0,~ x\in[0,L_x],~ z\in[0,L_z], \\
   &  \phi(\xv)=0,                             \quad && z=0,~ x\in[0,L_x],~ y\in[0,L_y], \\
   &  i \gamma \lambda \phi_x + (\p_x^2 + \half(\p_y^2 + \p_z^2)) \phi= 0, \quad &&  x=L_x, \\
   &  i \gamma \lambda \phi_y + (\p_y^2 + \half(\p_x^2 + \p_z^2)) \phi = 0, \quad &&  y=L_y,  \\
   &  i \gamma \lambda \phi_z + (\p_z^2 + \half(\p_x^2 + \p_y^2)) \phi = 0, \quad &&  z=L_z . \\ 
}
\ese
For EM RBCs the eigenvalues are solutions to 
\bse
\label{eq:3dEngquistMajdaEigRelations}
\shadedBoxWithShadow{alignat=2}{blue}{
   &  \lambda_{x,\mv} = \f{\mx\pi}{L_x} - \f{i}{2 L_x} 
        \Log\Big( \f{\lamxEM - \gamma\lambda_{\mv}\lambda_{x,\mv}}{\lamxEM + \gamma\lambda_{\mv}\lambda_{x,\mv}} \Big), \quad&& \mx=0,\pm1,\pm2,\ldots , \\
   &  \lambda_{y,\mv} = \f{\my\pi}{L_y} - \f{i}{2 L_y} 
        \Log\Big( \f{\lamyEM- \gamma\lambda_{\mv}\lambda_{y,\mv}}{\lamyEM + \gamma\lambda_{\mv}\lambda_{y,\mv}}  \Big), \quad&& \my=0,\pm1,\pm2,\ldots , \\
   &  \lambda_{z,\mv} = \f{\mz\pi}{L_z} - \f{i}{2 L_z} 
        \Log\Big( \f{\lamzEM- \gamma\lambda_{\mv}\lambda_{z,\mv}}{\lamzEM + \gamma\lambda_{\mv}\lambda_{z,\mv}}  \Big), \quad&& \mz=0,\pm1,\pm2,\ldots , \\        
   &  \lambda_{\mv}^2 = \lambda_{x,\mv}^2 + \lambda_{y,\mv}^2 +\lambda_{z,\mv}^2 ,  
}
\ese
For large $\mx$, $\my$, and $\mz$
\label{eq:octantEigLargeEM}
\shadedBoxWithShadow{align}{blue}{
    \lambda_{\mv}&\sim 
    \pm \sqrt{\mHatx^2 + \mHaty^2+ \mHatz^2}  \nonumber \\
    &\qquad     -  \f{i}{2 L_x} \mTildex  \Log\Big( \f{\half(\mTildex^{-1}+\mTildex)-\gamma}{\half(\mTildex^{-1}+\mTildex) + \gamma} \Big) \nonumber  \\ 
    &\qquad\qquad     -  \f{i}{2 L_y} \mTildey  \Log\Big( \f{\half(\mTildey^{-1}+\mTildey)-\gamma}{\half(\mTildey^{-1}+\mTildey) + \gamma} \Big) \nonumber \\
    &\qquad\qquad\qquad     -  \f{i}{2 L_z} \mTildez  \Log\Big( \f{\half(\mTildez^{-1}+\mTildez)-\gamma}{\half(\mTildez^{-1}+\mTildez) + \gamma} \Big) . 
}

\subsection{Eigenvalue problems in two-dimensional polar coordinates} \label{sec:diskEigenvalueProblem}


\subsubsection{Eigenvalue problem in an open two-dimensional space}
Consider the eigenvalue problem on the whole plane $\Omega=\mathbb{R}^2$ with the radiation boundary condition at infinity,
\begin{subequations}
\label{eq:continuousEigenProblemOnEntirePlane}
    \begin{align}
        & c^2(\partial_x^2\phi + \partial_y^2\phi)=-\lambda^2\phi, \qquad \qquad \qquad \qquad \mathbf{x}\in \Omega, 
        \label{eq:continuousEigenProblemOnEntirePlaneA}
         \\
        & \lim_{\delta\to 0^{+}}\lim_{|\mathbf{x}| \to \infty} |\mathbf{x}|^{1/2-\delta} \left( c \partial_{\vert\mathbf{x}\vert}\phi (\mathbf{x}) + i \gamma \lambda \phi (\mathbf{x}) \right)  = 0,
        \label{eq:continuousEigenProblemOnEntirePlaneB}
    \end{align}
\end{subequations}
where the notation $\partial_{\vert\mathbf{x}\vert}$ represents the \textit{radial derivative}, i.e.~the directional derivative of $\phi$ along the unit vector $\hat{\mathbf{x}}=\mathbf{x}/|\mathbf{x}|$,
\begin{align}
    \partial_{\vert\mathbf{x}\vert}\phi = \nabla \phi \cdot \hat{\mathbf{x}}.
\end{align}
The normal Sommerfeld radiation condition corresponds to $\gamma=-1$ and omits the limit as $\delta\to 0^{+}$, taking the form
\begin{align}
    \lim_{|\mathbf{x}| \to \infty} |\mathbf{x}|^{1/2} \left( c \partial_{\vert\mathbf{x}\vert}\phi (\mathbf{x}) - i \lambda \phi (\mathbf{x}) \right)  = 0.
\end{align}
However, as we will show later, imposing this condition results in no eigenvalues for~\eqref{eq:continuousEigenProblemOnEntirePlane}. Thus, we introduce the $\delta$ limit as a regularization technique to ensure the problem admits eigenvalues.

We can convert the problem to polar coordinates using $x= r\cos \theta$ and $ y =r\sin \theta$, then $r=|\mathbf{x}|$ and $\partial_{\vert\mathbf{x}\vert}=\partial_r$.
The eigenvalue problem~\eqref{eq:continuousEigenProblemOnEntirePlane} reads 
\begin{subequations}
\label{eq:continuousEigenProblemOnEntirePlanePolarCoor}
\begin{align}
    &c^2 \left( \partial_r^2 \phi + \dfrac{1}{r}\partial_r\phi + \dfrac{1}{r^2}\partial_\theta^2\phi \right)= -\lambda^2 \phi(r,\theta), \quad 0<r<\infty, \; -\pi < \theta< \pi, 
    \label{eq:continuousEigenProblemOnEntirePlanePolarCoorA}
    \\
    & \phi(0, \theta) \text{ is bounded},
     \label{eq:continuousEigenProblemOnEntirePlanePolarCoorB}
    \\
    & \lim_{\delta\to 0^{+}}\lim_{r \to \infty} r^{1/2-\delta} \left(c\partial_r\phi(r, \theta) + i\gamma \lambda \phi(r, \theta) \right) = 0, 
    \label{eq:continuousEigenProblemOnEntirePlanePolarCoorC} 
    \\
    & \phi \; \text{is} \; 2\pi\text{-periodic in } \theta. 
    \label{eq:continuousEigenProblemOnEntirePlanePolarCoorD}
\end{align}
\end{subequations}
Since the problem is $2\pi$-periodic in $\theta$, we use $\phi(r,\theta)=R_m(r)e^{im\theta}$ to obtain the following eigenvalue problem for $R_m(r)$:
\begin{subequations}
\label{eq:continuousREigenProblemOnEntirePlaneI}
\shadedBoxWithShadow{alignat=2}{orange}{
   & c^2\left( \partial_r^2 R_m + \dfrac{1}{r}\partial_r R_m - \dfrac{m^2}{r^2} R_m \right)= -\lambda_m^2 R_m(r), \qquad 0 < r < \infty, \label{eq:continuousREigenProblemOnEntirePlaneIA} \\
    & R_m(0) \text{ is bounded},
    \label{eq:continuousREigenProblemOnEntirePlaneIB}\\
    & \lim_{\delta\to 0^{+}}\lim_{r \to \infty} r^{1/2-\delta} \left(c\partial_r R_m(r) + i\gamma \lambda_m R_m(r) \right) = 0. \label{eq:continuousREigenProblemOnEntirePlaneIC}
}
\end{subequations}
The general solution satisfying the boundedness condition in~\eqref{eq:continuousREigenProblemOnEntirePlaneIB} is
\begin{align}
    R_m (r) = J_m (\lambda_m r/c),
\end{align}
where $J_m(z)$ is the Bessel function of the first kind of integer order $m$.  We now make the definition
\begin{align}
    f(r, \delta) \stackrel{\text{def}}{=} r^{1/2-\delta} \left(c\partial_r R_m(r) + i\gamma\lambda_m R_m(r) \right) = \lambda_m r^{1/2-\delta} \big(  J'_m (\lambda_m r/c) + i \gamma J_m (\lambda_m r/c) \big).
\end{align}
For $m$ fixed and $z\to\infty$ with $-\pi<|\text{Arg}(z)| \leq \pi$, we have
\begin{subequations}
    \begin{align}
        & J_m(z) \sim \sqrt{\dfrac{2}{\pi z}} \Bigl\{ \cos\left(z -\phi\right)P_m(z) - \sin\left(z -\phi\right) Q_m(z)  \Bigr\},
        \\
        & J_m'(z) \sim  \sqrt{\dfrac{2}{\pi z}} \Bigl\{ -\sin\left(z -\phi\right)R_m(z) - \cos\left(z -\phi\right) S_m(z)  \Bigr\},
    \end{align}
\end{subequations}
where
\begin{subequations}
    \begin{align}
        &\phi =  \dfrac{m\pi}{2} + \dfrac{\pi}{4},
        \\
        & P_m(z) = \sum_{k=0}^{\infty} (-1)^k \dfrac{a_{2k}(m)}{z^{2k}} = 1 - \dfrac{(4m^2-1)(4m^2-9)}{128z^2} + \cdots, 
        \\
        & Q_m(z) = \sum_{k=0}^{\infty} (-1)^k \dfrac{a_{2k+1}(m)}{z^{2k+1}} = \dfrac{4m^2-1}{8z} - \dfrac{(4m^2-1)(4m^2-9)(4m^2-25)}{3072z^3} + \cdots, 
        \\
        & R_m(z) = \sum_{k=0}^{\infty} (-1)^k \dfrac{b_{2k}(m)}{z^{2k}} = 1 - \dfrac{(4m^2-1)(4m^2+15)}{128z^2} + \cdots, 
        \\
        & S_m(z) = \sum_{k=0}^{\infty} (-1)^k \dfrac{b_{2k+1}(m)}{z^{2k+1}} = \dfrac{4m^2+3}{8z} - \dfrac{(4m^2-1)(4m^2-9)(4m^2+35)}{3072z^3} + \cdots,
    \end{align}
\end{subequations}
with $a_0(m)=1$, $b_0(m)= 1,\; b_1(m)=\dfrac{4m^2+3}{8},\;$ and 
\begin{subequations}
    \begin{align}
        &  a_k(m) = \dfrac{(4m^2-1^2)(4m^2-3^2)\cdots(4m^2-(2k-1)^2)}{k!8^k}, \qquad   k \geq 1,
        \\
        &  b_k(m) = \dfrac{\left((4m^2-1^2)(4m^2-3^2)\cdots(4m^2-(2k-3)^2)\right)(4m^2+4k^2-1)}{k!8^k}, \qquad k\ge 2.
    \end{align}
\end{subequations}
Thus, 
\bse
\begin{align}
      J'_m(z) + i\gamma J_m(z)   & \sim \sqrt{\dfrac{2}{\pi z}} \left\{ -\sin\left(z -\phi\right)R_m(z) - \cos\left(z -\phi\right) S_m(z)  \right\} \notag
      \\
     & \qquad\quad+ i \gamma \sqrt{\dfrac{2}{\pi z}} \left\{ \cos\left(z -\phi\right)P_m(z) - \sin\left(z -\phi\right) Q_m(z)  \right\}, \\
    & \sim \sqrt{\dfrac{2}{\pi z}}\dfrac{e^{i(z-\phi)}}{2} \Big \{ i\big[R_m(z) + \gamma P_m(z) \big] - \big[S_m(z) + \gamma Q_m(z) \big] \Big \} \notag
    \\
    & \qquad\quad- \sqrt{\dfrac{2}{\pi z}} \dfrac{e^{-i(z-\phi)}}{2} \Big \{ i\big[ R_m(z) - \gamma P_m(z) \big] + \big[ S_m(z) - \gamma Q_m(z) \big] \Big \}.
\end{align}
\ese
Setting $z=\lambda_m r/c$ in the square-root prefactors gives
\begin{align}
    f(r, \delta) & \sim \dfrac{1}{r^\delta} \sqrt{\frac{ \lambda_m c}{2\pi}}e^{i(z-\phi)}\Big \{ i\big[R_m(z) + \gamma P_m(z) \big] - \big[S_m(z) + \gamma Q_m(z) \big] \Big \} \notag
    \\ 
    & \qquad\quad-\dfrac{1}{r^\delta}\sqrt{\frac{ \lambda_m c}{2\pi}}e^{-i(z-\phi)} \Big \{ i\big[ R_m(z) - \gamma P_m(z) \big] + \big[ S_m(z) - \gamma Q_m(z) \big] \Big \}.
\end{align}
Note that 
\begin{subequations}
\begin{align}
    & R_m(z) + \gamma P_m(z) = 1+ \gamma + \mathcal{O}(1/z^2),
    \\
    &  R_m(z) - \gamma P_m(z) = 1 - \gamma + \mathcal{O}(1/z^2),
    \\
    & S_m(z) + \gamma Q_m(z) = \dfrac{4m^2(1+\gamma) + (3-\gamma)} {8z} + \mathcal{O}(1/z^3), 
    \\
    & S_m(z) - \gamma Q_m(z) = \dfrac{4m^2(1-\gamma) + (3+\gamma)} {8z} + \mathcal{O}(1/z^3).
\end{align}
\end{subequations}
If $\lambda_m$ is complex then $z=\lambda_m r / c$ is also complex. As $r$ tends to infinity the exponential terms $e^{i(z-\phi)}$ or $e^{-i(z-\phi)}$ cause $f(r, \delta)$ to diverge to infinity for any value of $\gamma$ and $\delta>0$. Consequently, this would fail to satisfy the radiation condition~\eqref{eq:continuousREigenProblemOnEntirePlaneIC}, making a complex $\lambda_m$ is not an eigenvalue.
When $\lambda_m$ is real, the leading-order term of $f(r, \delta)$ is given by
\begin{align}
    f(r, \delta)\sim \dfrac{1}{r^{\delta}} \left[ \sqrt{\frac{ \lambda_m c}{2\pi}}e^{i(z-\phi)}(1+\gamma)i  -\sqrt{\frac{ \lambda_m c}{2\pi}}e^{-i(z-\phi)}(1-\gamma)i \right], \quad z = \lambda_m r / c.
\end{align}
Since $e^{i(z-\phi)}$ and $e^{-i(z-\phi)}$ remain bounded when $z$ is real, $f(r,\delta)$ converges to zero as $r\to \infty$ for any $\delta > 0$ and consequently vanishes in the limit $\delta\to 0^{+}$. Thus, any real value of $\lambda_m$ constitutes an eigenvalue of the problem in~\eqref{eq:continuousREigenProblemOnEntirePlaneI}.
 Note that without the $\delta$ limit, the standard Sommerfeld condition cannot be satisfied because the terms fail to converge to zero as $r\to \infty$.
\bigskip\noindent
\textbf{Boundedness condition}

\medskip\noindent
If we instead impose the boundedness condition at infinity
\begin{subequations}
\label{eq:continuousREigenProblemOnEntirePlaneBoundedBC}
\shadedBoxWithShadow{alignat=2}{orange}{
   & c^2\left( \partial_r^2 R_m + \dfrac{1}{r}\partial_r R_m - \dfrac{m^2}{r^2} R_m \right)= -\lambda_m^2 R_m(r), \qquad 0 < r < \infty,  \\
    & R_m(0) \text{ is bounded},
    \\
    &  |R_m(r)| < \infty, \quad r \to \infty.
}
\end{subequations}
Then it is straightforward to show that the eigenvalues lie on the real line, as in the previous case.
\subsubsection{Eigenvalue problem in two-dimensional space exterior to a disk}

Consider the eigenvalue problem on the unbounded annulus given in polar coordinates as follows
\begin{subequations}
\label{eq:continuousEigenProblemOnUnboundedAnnulusPolarCoor}
\begin{align}
    &c^2 \left( \partial_r^2 \phi + \dfrac{1}{r}\partial_r\phi + \dfrac{1}{r^2}\partial_\theta^2\phi \right)= -\lambda^2 \phi(r,\theta), \quad a<r<\infty, \; -\pi < \theta< \pi, 
    \label{eq:continuousEigenProblemOnUnboundedAnnulusPolarCoorA}
    \\
    & \phi(r,\theta) = 0, \qquad \qquad \qquad\qquad\qquad\qquad\qquad  r =a, 
    \label{eq:continuousEigenProblemOnUnboundedAnnulusPolarCoorB} \\
    & \lim_{\delta \to 0^{+}}\lim_{r \to \infty} r^{1/2-\delta} \left(c\partial_r\phi(r, \theta) + i\gamma \lambda \phi(r, \theta)\right) = 0, \label{eq:continuousEigenProblemOnUnboundedAnnulusPolarCoorC} 
    \\
    & \phi \; \text{is} \; 2\pi\text{-periodic in } \theta. 
    \label{eq:continuousEigenProblemOnUnboundedAnnulusPolarCoorD}
\end{align}
\end{subequations}
Since $\phi(r,\theta)$ is $2\pi-$periodic in $\theta$, we can use $\phi(r,\theta)=R_m(r)e^{i m\theta}$, $m=0,\pm1,\pm2,\dots$. The eigenvalue problem in~\eqref{eq:continuousEigenProblemOnUnboundedAnnulusPolarCoor} reduces to
\begin{subequations}
\label{eq:continuousREigenProblemOnUnboundedAnnulusI}
\shadedBoxWithShadow{alignat=2}{orange}{
   	& c^2\left( \partial_r^2 R_m + \dfrac{1}{r}\partial_r R_m - \dfrac{m^2}{r^2} R_m \right)= -\lambda_m^2 R_m(r), \qquad a<r<\infty, 
   	\label{eq:continuousREigenProblemOnUnboundedAnnulusIA} 
   	\\
	& R_m(a) = 0,
	\label{eq:continuousREigenProblemOnUnboundedAnnulusIB}
	\\
	& \lim_{\delta \to 0^{+}}\lim_{r \to \infty} r^{1/2-\delta} \Big(c\partial_r R_m(r) + i \gamma \lambda_m R_m(r) \Big) = 0. 
	\label{eq:continuousREigenProblemOnUnboundedAnnulusIC}
}
\end{subequations}
The general solution is given in terms of the Bessel functions of the form
\begin{align}
    R_m (r) = AJ_m (\lambda_m r/c) +  BY_m (\lambda_m r/c),
\end{align}
where $J_m(z)$ and $Y_m(z)$ are Bessel functions of the first and second kind, respectively, of integer order $m$.
Applying the boundary condition~\eqref{eq:continuousREigenProblemOnUnboundedAnnulusIB} yields
\begin{align}
    A J_m (\lambda_m a /c) +  B Y_m (\lambda_m a /c) = 0.
\end{align}
Thus,
\begin{align}
    B = -\dfrac{ J_m (\lambda_m a /c)}{Y_m (\lambda_m a /c)} A.
\end{align}
Hence the general solution becomes (we suppress the constant $A$ for simplicity)
\begin{align}
    R_m(r) = J_m (\lambda_m r/c) -\dfrac{ J_m (\lambda_m a /c)}{Y_m (\lambda_m a /c)} Y_m (\lambda_m r/c).
\end{align}
This gives
\begin{align}
 \partial_r R_m(r) = (\lambda_m/c) J'_m (\lambda_m r/c) -  (\lambda_m/c) \dfrac{ J_m (\lambda_m a /c)}{Y_m (\lambda_m a /c)} Y'_m (\lambda_m r/c).
\end{align}
Hence,
\bse
\begin{align}
    r^{1/2-\delta} \left(c\partial_r R_m(r) + i \gamma \lambda_m R_m(r) \right) & = \dfrac{1}{r^\delta} \lambda_m \sqrt{r} \left[  J'_m (\lambda_m r/c) -   \dfrac{ J_m (\lambda_m a /c)}{Y_m (\lambda_m a /c)} Y'_m (\lambda_m r/c)\right] \notag 
    \\
    &\quad\qquad+ i \gamma \dfrac{1}{r^\delta} \lambda_m \sqrt{r} \left[ J_m (\lambda_m r/c) -\dfrac{ J_m (\lambda_m a /c)}{Y_m (\lambda_m a /c)} Y_m (\lambda_m r/c)  \right] \\
   & = \dfrac{1}{r^\delta}\lambda_m \sqrt{r} \left[ J'_m (\lambda_m r/c) + i \gamma J_m (\lambda_m r/c) \right],  \notag
    \\
    &\quad\qquad- \dfrac{1}{r^\delta} \lambda_m \sqrt{r} \dfrac{ J_m (\lambda_m a /c)}{Y_m (\lambda_m a /c)} \left[ Y'_m (\lambda_m r/c) + i \gamma Y_m (\lambda_m r/c) \right]. 
\end{align}
\ese
We can compute the asymptotic expansions for $Y_m(z)$ and $Y'_m(z)$ for large $z$ to analyze when the limit in the radiation condition~\eqref{eq:continuousREigenProblemOnUnboundedAnnulusIC} converges to zero. We omit the details here; however, by arguments similar to the previous problem, any real $\lambda_m$ is an eigenvalue for problem~\eqref{eq:continuousREigenProblemOnUnboundedAnnulusI}.

\subsubsection{Eigenvalue problem in a truncated open two-dimensional space with Sommerfeld RBC}
Consider the eigenvalue problem on the disk given in polar coordinates as
\begin{subequations}
\label{eq:continuousEigenProblemOnBoundedDiskPolarCoor}
\begin{align}
    &c^2 \left( \partial_r^2 \phi + \dfrac{1}{r}\partial_r\phi + \dfrac{1}{r^2}\partial_\theta^2\phi \right)= -\lambda^2 \phi(r,\theta), \quad && 0<r<a, \; -\pi < \theta< \pi, 
    \label{eq:continuousEigenProblemOnBoundedDiskPolarCoorA}
    \\
    & \phi(0,\theta) \text{ is bounded}, 
    \label{eq:continuousEigenProblemOnBoundedDiskPolarCoorB} 
    \\
    & c\partial_r\phi(r, \theta) + i \gamma \lambda \phi(r, \theta) = 0, \qquad && r = a, 
    \label{eq:continuousEigenProblemOnBoundedDiskPolarCoorC} 
    \\
    & \phi \; \text{is} \; 2\pi\text{-periodic in } \theta,
    \label{eq:continuousEigenProblemOnBoundedDiskPolarCoorD}
\end{align}
\end{subequations}
where the original radiation condition in~\eqref{eq:continuousEigenProblemOnEntirePlanePolarCoorC} is approximated by~\eqref{eq:continuousEigenProblemOnBoundedDiskPolarCoorC}.
Using $\phi(r,\theta)=R_m(r)e^{im\theta}$, as before, the eigenvalue problem for $R_m(r)$ is given by
\begin{subequations}
\label{eq:continuousREigenProblemOnBoundedDiskI}
\shadedBoxWithShadow{alignat=2}{orange}{
   & c^2\left( \partial_r^2 R_m + \dfrac{1}{r}\partial_r R_m - \dfrac{m^2}{r^2} R_m \right)= -\lambda_m^2 R_m(r), \qquad 0<r<a, 
   \label{eq:continuousREigenProblemOnBoundedDiskIA} 
   \\
    & R_m(0) \text{ is bounded}, 
    \label{eq:continuousREigenProblemOnBoundedDiskIB}
    \\
    & c\partial_r R_m(r) +i\gamma\lambda_m R_m(r)  = 0, \qquad \quad \qquad \qquad \qquad \quad \; \; r=a,
    \label{eq:continuousREigenProblemOnBoundedDiskIC}
}
\end{subequations}
The general solution satisfying the boundedness condition in~\eqref{eq:continuousREigenProblemOnBoundedDiskIB} is
\begin{align}
    R_m (r) = A J_m (\lambda_m r/c),
\end{align}
and then the radiation boundary condition~\eqref{eq:continuousREigenProblemOnBoundedDiskIC} yields
\begin{align}
\label{eq:continuousREigenProblemOnBoundedDiskIRootEquation}
    J'_m (\lambda_m a/c) + i \gamma J_m (\lambda_m a/c) = 0,
\end{align}
assuming $\lambda_m\neq 0$ (one can consider the special case when $\lambda_m=0$ for problem~\eqref{eq:continuousREigenProblemOnBoundedDiskI}).
This equation determines the eigenvalues. Let $\lambda_{mn}$ be the $n$th root of~\eqref{eq:continuousREigenProblemOnBoundedDiskIRootEquation} then the eigenfunctions are given by
\begin{align}
    \phi_{mn}(r,\theta) = J_m (\lambda_{mn} r/c) e^{im\theta}, \quad m=0,\pm1, \pm2, \dots, \quad n=1,2,3,\dots.
\end{align}
It is of interest to find the asymptotic approximation of large eigenvalues.  Let
\begin{align}
\label{eq:continuousREigenProblemOnBoundedDiskIRootEquationI}
    f(z)= J'_m(z) - i J_m(z),
\end{align}
assuming $\gamma=-1$ here for simplicity (for general $\gamma$ the analysis is similar) and it is sufficient to find the roots of $f(z)$.

We are interested in the asymptotic behavior of the roots of the function $f(z)$ especially for large $z$ and $m$, and assuming $z$ is the same order as $m$ ($z\sim m$).
Suppose the roots $z$ of $f(z)$ in~\eqref{eq:continuousREigenProblemOnBoundedDiskIRootEquationI} take the asymptotic form $z=m+vm^{1/3}$, where $v = o(m^{2/3})$.  Note that this is just a heuristic assumption. If $v = o(m^{2/3})$ after completing the calculations, then this assumption may be reasonable. Under this assumption, $z\sim m$ as $m \to \infty$.
Consequently, it follows that ($v$ is not necessarily fixed, as long as $v = o(m^{2/3})$ the following still holds)
\begin{subequations}
\label{eq:polarCoordinatesSMApprox}
\begin{align}
    & J_{m}(m + vm^{1/3}) \sim \left(\dfrac{2}{m} \right)^{1/3}\text{Ai}(-2^{1/3}v), 
    \\
    & J'_{m}(m + vm^{1/3}) \sim -\left(\dfrac{2}{m} \right)^{2/3}\text{Ai}'(-2^{1/3}v),
\end{align}
\end{subequations}
where $\text{Ai}(v)$ is the Airy function of the first kind. Thus, the equation for the roots can be approximated as
\begin{align}
    -\left(\dfrac{2}{m} \right)^{2/3}\text{Ai}'(-2^{1/3}v) - i \left(\dfrac{2}{m} \right)^{1/3}\text{Ai}(-2^{1/3}v) = 0,
\end{align}
which can be simplified as
\begin{align}
\label{eq:continuousREigenProblemOnBoundedDiskIRootEquationII}
    \left(\dfrac{2}{m} \right)^{1/3}\text{Ai}'(u) + i \text{Ai}(u) = 0,
\end{align}
where $u=-2^{1/3}v$. Thus, it is sufficient to find the asymptotic approximations for the roots $u$ of~\eqref{eq:continuousREigenProblemOnBoundedDiskIRootEquationII} as $m$ goes to infinity. For large $m$, the term related to the derivative is very small compared to the second term (suppose $\text{Ai}'(u)$ is bounded at the roots). Thus, we can write the roots to~\eqref{eq:continuousREigenProblemOnBoundedDiskIRootEquationII} as
\begin{align}
    u \sim u_0 + \epsilon,
\end{align}
where $u_0\approx -2.33811$ is the smallest root (in magnitude) of the Airy function of the first kind  $\text{Ai}(u_0)=0$ and $\epsilon\ll u_0$ (note that all the roots of the Airy function are negative), and note that $\text{Ai}'(u_0) \neq 0$. Also, by Taylor series expansion,
\begin{align}
    \text{Ai}(u_0 + \epsilon) \approx  \text{Ai}(u_0) + \epsilon \text{Ai}'(u_0) = \epsilon \text{Ai}'(u_0).
\end{align}
In addition, since $\text{Ai}'(u_0) \neq 0$ and $\epsilon \ll u_0$, we can approximate
\begin{align}
    \text{Ai}'(u_0 + \epsilon) \approx \text{Ai}'(u_0).
\end{align}
Thus, substituting into equation~\eqref{eq:continuousREigenProblemOnBoundedDiskIRootEquationII} yields
\begin{align}
    \left(\dfrac{2}{m} \right)^{1/3}\text{Ai}'(u_0) + i \epsilon \text{Ai}'(u_0) = 0.
\end{align}
Solving for $\epsilon$ gives
\begin{align}
    \epsilon = i \left(\dfrac{2}{m} \right)^{1/3}.
\end{align}
Hence
\begin{align}
    u \sim u_0 + i \left(\dfrac{2}{m} \right)^{1/3}.
\end{align}
Recall that $u=-2^{1/3}v$, this gives
\begin{align}
    v = \dfrac{-1}{2^{1/3}} u \sim \dfrac{-1}{2^{1/3}} \left(u_0 + i \dfrac{2^{1/3}}{m^{1/3}} \right) = \dfrac{-u_0}{2^{1/3}} - i \dfrac{1}{m^{1/3}}.
\end{align}
With $z=m + vm^{1/3}$, we get
\begin{align}
    z_m \sim m + \left( \dfrac{-u_0}{2^{1/3}} - i \dfrac{1}{m^{1/3}} \right) m^{1/3} = m - \left(\dfrac{m}{2} \right)^{1/3}u_0 - i.
\end{align}

\subsubsection{Eigenvalue problem in a truncated open two-dimensional space with Engquist-Majda RBC}

For the Engquist-Majda radiation condition, the Sommerfeld condition in~\eqref{eq:continuousEigenProblemOnBoundedDiskPolarCoorC} is replaced by
\ba
   c i\gamma\lambda \partial_r \phi + c^2 \left( \partial_r^2 + \dfrac{1}{2} (\Delta - \partial_r^2) \right)\phi = 0, \quad r = a, 
\ea
where
\ba
    \Delta \phi = \partial_r^2 \phi + \dfrac{1}{r}\partial_r \phi + \dfrac{1}{r^2}\partial_\theta^2 \phi.
\ea
Thus, the EM RBC reads
\ba
   c i\gamma\lambda \partial_r \phi + c^2\left( \partial_r^2 \phi + \dfrac{1}{2r} \partial_r\phi + \dfrac{1}{2r^2}\partial_\theta^2 \phi \right) = 0.
\ea
With $\phi(r,\theta) = R_m(r)e^{im\theta}$, the EM RBC becomes
\ba
    c i\gamma\lambda \partial_r R_m(r) + c^2 \left( \partial_r^2R_m(r) +  \dfrac{1}{2r} \partial_r R_m(r) - \dfrac{m^2}{2{}r^2}R_m(r) \right) = 0.
\ea
Using~\eqref{eq:continuousREigenProblemOnBoundedDiskIA}, we get
\ba
    \left( c i\gamma\lambda  - \dfrac{c^2}{2r} \right) \partial_r R_m(r)  + \left( -\lambda^2 + \dfrac{c^2m^2}{2r^2} \right)R_m(r) = 0.
\ea
Thus, the eigenvalue problem with the Engquist-Majda radiation condition for $R_m(r)$ reads
\begin{subequations}
\label{eq:continuousREigenProblemOnBoundedDiskIEM}
\shadedBoxWithShadow{alignat=2}{orange}{
   & c^2\left( \partial_r^2 R_m + \dfrac{1}{r}\partial_r R_m - \dfrac{m^2}{r^2} R_m \right)= -\lambda_m^2 R_m(r), \qquad && 0<r<a, 
   \label{eq:continuousREigenProblemOnBoundedDiskIEMA} 
   \\
    & R_m(0) \text{ is bounded}, 
    \label{eq:continuousREigenProblemOnBoundedDiskIEMB}
    \\
    & \left( c i\gamma\lambda_m  - \dfrac{c^2}{2r} \right) \partial_r R_m(r)  + \left( -\lambda_m^2 + \dfrac{c^2m^2}{2r^2} \right)R_m(r) = 0, \qquad   && r=a.
    \label{eq:continuousREigenProblemOnBoundedDiskIEMC}
}
\end{subequations}
Following a similar procedure as in the Sommerfeld case, the eigenvalues are determined by the roots of the following equation
\ba
    \lambda_m^2\left ( i\gamma - \dfrac{c}{2\lambda_m a} \right )J_m'(\lambda_m a/c) -\lambda_m^2 \left(1 - \dfrac{m^2c^2}{2\lambda_m^2 a^2} \right )J_m (\lambda_m a/c) = 0.
\ea 
Let $z=\lambda_m a/c$ (assume $\lambda_m\neq 0$) to obtain
\ba
    \left( i\gamma - \dfrac{1}{2z} \right )J'_m(z) - \left( 1 - \dfrac{m^2}{2z^2} \right) J_m(z) = 0.
\ea
To find the asymptotic approximation for the large roots with $z\sim m$, we proceed as before (again with $\gamma=-1$). Let $z = m + vm^{1/3}$, where $v=o(m^{2/3})$, to find 
\ba
    \dfrac{1}{2z}\ll 1, \quad \dfrac{m^2}{2z^2}\sim \dfrac{1}{2}.
\ea
Thus, using the asymptotic forms in~\eqref{eq:polarCoordinatesSMApprox}, the equation for the roots can be approximated as
\begin{align}
    -\left(\dfrac{2}{m} \right)^{2/3}\text{Ai}'(-2^{1/3}v) - \dfrac{i}{2} \left(\dfrac{2}{m} \right)^{1/3}\text{Ai}(-2^{1/3}v) = 0,
\end{align}
giving the approximation for large roots as
\begin{align}
    z_m \sim  m - \left(\dfrac{m}{2} \right)^{1/3}u_0 - 2i.
\end{align}

\subsubsection{Eigenvalue problem in a truncated two-dimensional space exterior to a disk with Sommerfeld RBC}\label{sec:openAnnulusSM}

Next, we consider the eigenvalue problem on a bounded annulus of inner radius $a_1$ and outer radius $a_2$.
The Dirichlet boundary condition is applied on the boundary at $a_1$, and the radiation boundary condition is applied at the outer boundary $a_2$. In terms of polar coordinates, the problem is given by
\begin{subequations}
\label{eq:continuousEigenProblemOnBoundedAnnulusPlanePolarCoor}
\begin{align}
    &c^2 \left( \partial_r^2 \phi + \dfrac{1}{r}\partial_r\phi + \dfrac{1}{r^2}\partial_\theta^2\phi \right)= -\lambda^2 \phi(r,\theta), \quad && a_1<r<a_2, \; -\pi < \theta< \pi, 
    \label{eq:continuousEigenProblemOnBoundedAnnulusPlanePolarCoorA}
    \\
    & \phi(a_1,\theta) = 0,
    \label{eq:continuousEigenProblemOnBoundedAnnulusPlanePolarCoorB} 
    \\
    &  c\partial_r\phi(r, \theta) + i \gamma \lambda\phi(r, \theta) = 0, && r = a_2,
    \label{eq:continuousEigenProblemOnBoundedAnnulusPlanePolarCoorC} 
    \\
    & \phi \; \text{is} \; 2\pi\text{-periodic in } \theta. \label{eq:continuousEigenProblemOnBoundedAnnulusPlanePolarCoorD}
\end{align}
\end{subequations}
Using $\phi(r,\theta)=R_m(r)e^{im\theta}$, the eigenvalue problem for $R_m(r)$ now becomes
\begin{subequations}
\label{eq:continuousREigenProblemOnBoundedAnnulusI}
\shadedBoxWithShadow{alignat=2}{orange}{
   & c^2\left( \partial_r^2 R_m + \dfrac{1}{r}\partial_r R_m - \dfrac{m^2}{r^2} R_m \right)= -\lambda_m^2 R_m(r), \qquad a_1<r<a_2, 
   \label{eq:continuousREigenProblemOnBoundedAnnulusIA} 
   \\
    & R_m(r) = 0, \qquad \qquad \qquad \qquad \qquad \qquad \qquad \qquad \quad \; \; r=a_1, \label{eq:continuousREigenProblemOnBoundedAnnulusIB}
    \\
    & c\partial_r R_m(r) + i \gamma \lambda_m R_m(r)  = 0, \qquad \quad \qquad \qquad \qquad \quad  r=a_2.
    \label{eq:continuousREigenProblemOnBoundedAnnulusIC}
}
\end{subequations}
The general solution is
\begin{align}
    R_m (r) = A J_m (\lambda_m r/c) +  B Y_m (\lambda_m r/c).
\end{align}
The boundary condition~\eqref{eq:continuousREigenProblemOnBoundedAnnulusIB} at $r=a_1$ yields
\begin{align}
    A J_m (\lambda_m a_1/c) +  B Y_m (\lambda_m a_1/c) = 0.
\end{align}
The radiation condition in~\eqref{eq:continuousREigenProblemOnBoundedAnnulusIC} gives (suppose $\lambda_m\neq 0$)
\begin{align}
    A \Big( J'_m (\lambda_m a_2/c) + i \gamma J_m (\lambda_m a_2/c)\Big) + B \Big( Y'_m (\lambda_m a_2/c) + i \gamma Y_m (\lambda_m a_2/c)\Big) = 0.
\end{align}
Thus, for nontrivial solution, we require
\begin{align}
    \label{eq:continuousREigenProblemOnBoundedAnnulusIRootEquation}
    J_m (\lambda_m a_1/c)\Big( Y'_m (\lambda_m a_2/c) + i \gamma Y_m (\lambda_m a_2/c)\Big) - Y_m (\lambda_m a_1/c)\Big( J'_m (\lambda_m a_2/c) + i \gamma J_m (\lambda_m a_2/c)\Big) = 0,
\end{align}
which determines the eigenvalues. For each integer $m$, there should be infinitely many roots of~\eqref{eq:continuousREigenProblemOnBoundedAnnulusIRootEquation}.  Let $\lambda_{mn}$ be the $n$th root of~\eqref{eq:continuousREigenProblemOnBoundedAnnulusIRootEquation}.
Then 
\begin{align}
    R_{mn}(r) = J_m(\lambda_{mn} r/c) - \dfrac{J_m (\lambda_{mn} a_1/c)}{Y_m (\lambda_{mn} a_1/c)} Y_m (\lambda_{mn} r/c).
\end{align}
Hence, the eigenfunctions are
\begin{align}
    \phi_{mn}(r,\theta) = \left[J_m(\lambda_{mn} r/c) - \dfrac{J_m (\lambda_{mn} a_1/c)}{Y_m (\lambda_{mn} a_1/c)} Y_m (\lambda_{mn} r/c) \right] e^{im\theta}, \quad m=0,\pm1, \pm2, \dots, \quad n=1,2,3,\dots.
\end{align}
Let $z=\lambda_m a_2 / c$ then equation~\eqref{eq:continuousREigenProblemOnBoundedAnnulusIRootEquation} can be written as (again take $\gamma=-1$)
\begin{align}
\label{eq:continuousREigenProblemOnBoundedAnnulusIRootEquationI}
    f(z)=J_m (\alpha z)\Big( Y'_m (z) - i Y_m (z)\Big)  - Y_m (\alpha z)\Big( J'_m (z)-i J_m (z)\Big),
\end{align}
where $\alpha=a_1 / a_2 < 1$. To find the eigenvalues, it is sufficient to find the roots of $f(z)$. We are interested in the asymptotic behavior of the roots of $f(z)$ especially for large $z$ and $m$, with $z$ the same order as $m$ ($z\sim m$).
Suppose that the roots have the form $z=m + vm^{1/3}$, where $|v|\ll m$ ($v=o(m^{2/3})$). We have
\begin{subequations}
    \begin{align}
        & J_{m}(m + vm^{1/3}) \sim \left(\dfrac{2}{m} \right)^{1/3}\text{Ai}(-2^{1/3}v), 
        \\
         & J'_{m}(m + vm^{1/3}) \sim -\left(\dfrac{2}{m} \right)^{2/3}\text{Ai}'(-2^{1/3}v),
        \\
        & Y_{m}( m + v m^{1/3}) \sim -\left(\dfrac{2}{m} \right)^{1/3}\text{Bi}(-2^{1/3}v),
        \\
        & Y'_{m}( m + vm^{1/3}) \sim \left(\dfrac{2}{m} \right)^{2/3}\text{Bi}'(-2^{1/3}v),
    \end{align}
\end{subequations}
where $\text{Bi}(z)$ is the Airy function of the second kind.  Note that $\alpha z = \alpha m + \alpha vm^{1/3}$ and we do not have the asymptotic approximation for $J_{m}(\alpha z)$ and $Y_{m}(\alpha z)$ in terms of Airy functions anymore. Instead we use Debye's expansions, which are given by
\begin{subequations}
\begin{align}
    & J_{m}\left (m \;\text{sech}\; \beta \right ) \sim \dfrac{e^{m( \tanh{\beta} - \beta) }}{(2 \pi m \tanh {\beta} )^{1/2}}, \\
    & Y_{m}\left (m \;\text{sech} \;\beta \right ) \sim \dfrac{e^{m(\beta - \tanh{\beta} ) }}{\left (\dfrac{1}{2} \pi m \tanh {\beta} \right )^{1/2}}.
\end{align}
\end{subequations}
Let $\beta=\text{sech}^{-1}(\alpha)$ then since $v\ll m$, we have $\alpha m + \alpha v m^{1/3}\sim \alpha m$. Thus it follows that
\begin{subequations}
    \begin{align}
         & J_{m}(\alpha z) \sim J_{m}\left (\alpha m  \right ) \sim \dfrac{e^{m \left( \tanh{(\text{sech}^{-1}\;\alpha)} - \text{sech}^{-1}\;\alpha \right ) }}{(2 \pi m \tanh {(\text{sech}^{-1}\;\alpha)} )^{1/2}}, \\
    &Y_{m}(\alpha z) \sim Y_{m}\left ( \alpha m  \right ) \sim \dfrac{ \sqrt{2} e^{m \left (\text{sech}^{-1}\;\alpha - \tanh{(\text{sech}^{-1}\;\alpha )} \right) }}{\left ( \pi m \tanh {(\text{sech}^{-1}\;\alpha)} \right )^{1/2}}.
    \end{align}
\end{subequations}
Using $\tanh{(\text{sech}^{-1}\;\alpha)} = \sqrt{1-\alpha^2} $ for $\alpha\in(0,1)$, then the above become
\begin{subequations}
\begin{align}
    & J_{m}\left (\alpha m  \right ) \sim \dfrac{e^{m \left( \sqrt{1-\alpha^2} - \text{sech}^{-1}\;\alpha \right ) }}{\left (2 \pi m \sqrt{1-\alpha^2} \right )^{1/2}} =  \dfrac{1}{\sqrt{2 \pi m \sqrt{1-\alpha^2}}} e^{-m \gamma(\alpha) },
    \\
    & Y_{m}\left ( \alpha m  \right ) \sim \dfrac{\sqrt{2} e^{m \left (\text{sech}^{-1}\;\alpha - \sqrt{1-\alpha^2} \right) }}{\left ( \pi m \sqrt{1-\alpha^2} \right )^{1/2}} =  \dfrac{\sqrt{2} }{\sqrt{ \pi m \sqrt{1-\alpha^2}}}e^{m\gamma(\alpha) },
\end{align}
\end{subequations}
where $\gamma(\alpha)= \text{sech}^{-1}\;\alpha - \sqrt{1-\alpha^2} $. Note that  $\gamma(\alpha)>0$ for $\alpha\in (0,1)$, hence $J_{m}\left (\alpha m  \right )$ is exponentially decaying, while $Y_{m}\left (\alpha m  \right )$ grows exponentially.
Hence, the roots of the equation~\eqref {eq:continuousREigenProblemOnBoundedAnnulusIRootEquationI} can be approximated as
\begin{align}
    & \dfrac{1}{\sqrt{2 \pi m \sqrt{1-\alpha^2}}} e^{-m \gamma(\alpha) } \left[\left(\dfrac{2}{m} \right)^{2/3}\text{Bi}'(-2^{1/3}v) + i \left(\dfrac{2}{m} \right)^{1/3}\text{Bi}(-2^{1/3}v) \right] \nonumber \\
   &\qquad\qquad + \dfrac{\sqrt{2} }{\sqrt{ \pi m \sqrt{1-\alpha^2}}}e^{m\gamma(\alpha) } \left[\left(\dfrac{2}{m} \right)^{2/3}\text{Ai}'(-2^{1/3}v) + i\left(\dfrac{2}{m} \right)^{1/3}\text{Ai}(-2^{1/3}v)  \right] = 0,
\end{align}
or equivalently,
\begin{align}
    \dfrac{1}{2}e^{-2 m \gamma(\alpha)}\left[\left(\dfrac{2}{m} \right)^{1/3}\text{Bi}'(-2^{1/3}v) + i \text{Bi}(-2^{1/3}v) \right] + \left[\left(\dfrac{2}{m} \right)^{1/3}\text{Ai}'(-2^{1/3}v) + i\text{Ai}(-2^{1/3}v)  \right] = 0.
\end{align}
Note that for large $m$, the first term decays exponentially. Thus, we can just drop the term with  $e^{-2 m \gamma(\alpha)}$ and approximate the solution as
\begin{align}
    \left(\dfrac{2}{m} \right)^{1/3}\text{Ai}'(-2^{1/3}v) + i\text{Ai}(-2^{1/3}v) = 0,
\end{align}
giving the approximation for the leading root for $m$ large similar to the disk problem
\begin{align}
    z_m \sim m - \left(\dfrac{m}{2} \right)^{1/3}u_0 - i.
\end{align}

\subsubsection{Eigenvalue problem in a truncated two-dimensional space exterior to a disk with Engquist-Majda RBC}

Now consider the truncated problem with Engquist-Majda RBC given as 
\begin{subequations}
\label{eq:continuousREigenProblemOnBoundedAnnulusEMI}
\shadedBoxWithShadow{alignat=2}{orange}{
   & c^2\left( \partial_r^2 R_m + \dfrac{1}{r}\partial_r R_m - \dfrac{m^2}{r^2} R_m \right)= -\lambda_m^2 R_m(r), \qquad && a_1<r<a_2, 
   \label{eq:continuousREigenProblemOnBoundedAnnulusIEMA} 
   \\
    & R_m(r) = 0, \qquad && r=a_1, \label{eq:continuousREigenProblemOnBoundedAnnulusIEMB}
    \\
    & \left( c i\gamma\lambda_m  - \dfrac{c^2}{2r} \right) \partial_r R_m(r)  + \left( -\lambda_m^2 + \dfrac{c^2m^2}{2r^2} \right)R_m(r) = 0, \qquad   && r=a_2.
    \label{eq:continuousREigenProblemOnBoundedAnnulusIEMC}
}
\end{subequations}
Similar to the problem in Section~\ref{sec:openAnnulusSM}, the eigenvalues are determined by the roots of the following equation
\ba
    & J_m(\lambda_m a_1/c) \left[ \left( i\gamma - \dfrac{c}{2\lambda_m a_2}\right) Y'_m(\lambda_m a_2/c) - \left( 1-\dfrac{c^2m^2}{2\lambda_m^2 a_2^2} \right)Y_m(\lambda_m a_2/c) \right] \notag \\
    &\qquad\qquad -Y_m(\lambda_m a_1/c) \left[ \left( i\gamma - \dfrac{c}{2\lambda_m a_2}\right) J'_m(\lambda_m a_2/c) - \left( 1-\dfrac{c^2m^2}{2\lambda_m^2 a_2^2} \right)J_m(\lambda_m a_2/c) \right] = 0.
\ea
Again, with $z=\lambda_m a_2 /c$ and $\alpha = a_1 / a_2$ the above constraint can be written as
\ba
    & J_m(\alpha z) \left[ \left( i\gamma - \dfrac{1}{2 z}\right) Y'_m(z) - \left( 1-\dfrac{m^2}{2 z^2} \right)Y_m(z) \right] \notag \\
    & \qquad\qquad -Y_m(\alpha z) \left[ \left( i\gamma - \dfrac{1}{2 z}\right) J'_m(z) - \left( 1-\dfrac{m^2}{2 z^2} \right)J_m(z) \right] = 0.
\ea
A similar procedure can be followed to find the asymptotic approximation for large roots. Omitting the details, for $z \sim m$ we obtain
\ba
    z_m \sim m - \left(\dfrac{m}{2} \right)^{1/3}u_0 - 2 i.
\ea


%
%

\section{Discretized eigenvalue problems for open domains in one dimension}  \label{sec:discretized_eigenvalue_problems_on_open_domains}

In this section, we discuss numerical approximations of one-dimensional eigenvalue problems that employ a radiation boundary condition on a truncated domain.
We consider second- and fourth-order accurate approximations with Sommerfeld and Engquist-Majda RBCs.
\subsection{Direct solution to a problem with Sommerfeld RBCs} \label{sec:finiteDomainEigenvalueRaditionBCsDiscrete}
\subsubsection{Second-order accurate approximation}\label{sec:finiteDomainEigenvalueRaditionBCsDiscreteSecondOrder}
Numerical approximations are carried out using standard finite differences on uniform grids.  Let $U_j$ be a grid function that approximates a generic function $u(x)$ on the grid $x_j=j\dx$, $\dx=L/N$, for a positive integer $N$.  Define forward, backward and centered first difference operators as
\bse
\ba
\Dpx U_j \eqdef  {U_{j+1}-U_j\over\dx},\qquad \Dmx U_j \eqdef  {U_{j}-U_{j-1}\over\dx},\qquad \Dzx U_{j}  \eqdef  \dfrac{U_{j+1}-U_{j-1}}{2\dx},
\ea
respectively, and the centered second difference operator as
\ba
\Dpx\Dmx U_j  \eqdef \f{ U_{j+1} -2  U_{j} +  U_{j-1}}{\dx^2}. 
\ea
\ese
%
Now consider the second-order accurate approximation of the eigenvalue problem in~\eqref{eq:finiteEigenvalueSommerfeld} for $\phi(x)$ as
\bse
\label{eq:discreteFiniteEigenvalueSommerfeld}
\shadedBoxWithShadow{alignat=2}{orange}{
   & \Dpx\Dmx \phi_j = -\lambda^2 \phi_j,  \quad && j=1,2,\ldots,N, 
   \label{eq:discreteFiniteEigenvalueSommerfeldA} \\
    & \phi_0 = 0, 
    \label{eq:discreteFiniteEigenvalueSommerfeldB}\\
   & i \gamma \lambda \phi_N +  \Dzx \phi_N  = 0, \quad &&  x=L. \label{eq:discreteFiniteDomainSommerfeld1d}
}
\ese
While the problem can be solved numerically by forming a regular matrix eigenvalue problem (see Section~\ref{sec:finiteDomainEigenvalueEMRBCsMatrix} for a similar treatment), here we consider a direct solution of the difference equations.
The discrete solution satisfying the interior equation and Dirichlet BC is ($k=k_r + i k_i$)
\shadedBoxWithShadow{align}{blue}{
   &  \phi_j = A \sin( k x_j ) =  A\Big( \sin(k_r x_j)\cosh(k_i x_j) + i \, \cos(k_r x_j) \sinh(k_i x_j) \Big), \label{eq:discreteFiniteDomainSommerfeld1dEV}
}
where $k$ and $\lambda$ are related by
\ba
     \lambda = \pm  \f{\sin(k\Delta x/2)}{\Delta x/2}.  \label{eq:lambdaFromkDiscrete}
\ea
Applying the boundary condition~\eqref{eq:discreteFiniteDomainSommerfeld1d}
gives (using $x_N=L$), 
\ba
   \f{\sin(k\dx)}{\dx} \cos(k L) + i \gamma \lambda \sin( k L) = 0,  \label{eq:discreteRadBC}
\ea
where we have used the imaginary part of 
\ba
   \Dzx e^{ikx} = i \f{\sin(k \dx)}{\dx} e^{i k x},
\ea
to evaluate $\Dzx \sin(k x_j)$.
Substituting~\eqref{eq:lambdaFromkDiscrete} into~\eqref{eq:discreteRadBC} leads to transcendental equations for $k\in\Complex$ depending on the sign of $\lambda$,
\bse
\label{eq:discreteRadBCeigEqnPlus}
\shadedBoxWithShadow{align}{blue}{
    &  \lambda =  \f{\sin(k\Delta x/2)}{\Delta x/2}, \\
    & \sin(k\dx) \cos(k L) + 2 i \gamma \sin(k\dx/2) \sin( k L) = 0 , \label{eq:discreteRadBCeigEqnPlusB}
}
\ese
or,
\bse
\label{eq:discreteRadBCeigEqnMinus}
\shadedBoxWithShadow{align}{blue}{
    &  \lambda =  -\f{\sin(k\Delta x/2)}{\Delta x/2}, \\
    & \sin(k\dx) \cos(k L) - 2 i \gamma \sin(k\dx/2) \sin( k L) = 0 . \label{eq:discreteRadBCeigEqnMinusB}
}
\ese
Note that equations~\eqref{eq:discreteRadBCeigEqnPlus} and~\eqref{eq:discreteRadBCeigEqnMinus} are equivalent, in the sense that if $k$ satisfies~\eqref{eq:discreteRadBCeigEqnPlusB} then $-k$ satisfies ~\eqref{eq:discreteRadBCeigEqnMinusB} with the same eigenvalue $\lambda$ and eigenvector (up to a minus sign) and vice versa. Thus, we only need to consider the set of equations in~\eqref{eq:discreteRadBCeigEqnPlus}.
 Equation~\eqref{eq:discreteRadBCeigEqnPlusB} has an infinite number of roots, $k_n$. 
Note that if $k$ is a root to~\eqref{eq:discreteRadBCeigEqnPlusB}, then so is $k + 4n\pi/\dx$ for any $n \in \mathbb{Z}$.
There are however a finite number of roots $\lambda_n$ from
\ba
    \lambda_n \eqdef  \f{\sin(k_n\dx/2)}{\dx/2}.  \label{eq:discreteFiniteDomainSommerfeld1dLambda}
\ea
Equation~\eqref{eq:discreteRadBCeigEqnPlusB} can also be written in the form of the continuous eigenvalue equation~\eqref{eq:1dContinuousEigenValueEquation},
\begin{align}
    \cos(k L)  + i  \gammat(k) \sin( k L) = 0 , \label{eq:discreteRadBCeigEqnII}
\end{align}
or equivalently,
\shadedBoxWithShadow{align}{blue}{
    e^{2ikL} = \dfrac{\gammat(k) - 1}{\gammat(k) + 1}, \label{eq:discreteRadBCeigEqnIII}
} 
where
\shadedBoxWithShadow{align}{blue}{
\gammat(k) \eqdef \f{2 \gamma \sin(k\dx/2)}{\sin(k\dx)}= \f{2\gamma \sin(k\dx/2)}{2\sin(k\dx/2)\cos(k\dx/2)} = \f{\gamma }{\cos(k\dx/2)}.  \label{eq:discreteRadBCeigEqnIIIwithStuff}
}
We can rewrite the root $k_n$ in~\eqref {eq:discreteRadBCeigEqnIII} implicitly as
\begin{align}
k_n = \f{n \pi}{L} - \f{i}{2L} \Log\left( \f{\gammat(k_n)-1}{\gammat(k_n)+1} \right) , \qquad \text{ $ n= 0,\pm 1, \pm 2, \ldots$}, \label{eq:discreteRadBCeigEqnIIImplicit}
\end{align}
and then use a fixed-point iteration to solve for the roots $k_n$ as in Section \ref{sec:finiteDomainEigenvalueBox}.

Figure~\ref{fig:eigs1dBCds} shows some computed eigenvalues from~\eqref{eq:discreteRadBCeigEqnPlus}  for the cases $\gamma>-1$, $\gamma=-1$, and $\gamma<-1$. Figure~\ref{fig:eigs1dBCdsConvergence}  demonstrates the convergence of discrete eigenvalues to their continuous counterparts as the mesh is  refined, for the cases $|\gamma| \neq 1$. The domain is restricted to $\Re(\lambda)\in[-20,20]$ to focus on well-resolved modes.
Some observations can be made.
\begin{itemize}
    \item [$\bullet$] The imaginary parts of the eigenvalues are all less than or equal to zero. This implies no growth in time for the corresponding wave equation.
    \item [$\bullet$] There are $2N$ distinct eigenvalues corresponding to $2N$ eigenvectors.
    \item [$\bullet$]  For the case $\gamma=-1.05$, the discrete problem has one spurious eigenvalue (highlighted in red) whose imaginary part is around $-13$, which is irrelevant to the continuous problem.
\end{itemize}

{
\newcommand{\figw}{5.5cm}
\newcommand{\figh}{5.0cm}
\begin{figure}[htb]
    \begin{center}
        \begin{tikzpicture}
            \useasboundingbox (0,.5) rectangle (3.3*\figw,1*\figh);  
            \begin{scope}[yshift=0*\figh]
                
                \figByWidth{0.0*\figw}{0}{fig/eigs1DBCDSN20gamma0p95}{\figw}[0.0][0.0][0.0][0.0]
                \figByWidth{1.03*\figw}{0}{fig/eigs1DBCDSN20gamma1}{\figw}[0.0][0.0][0.0][0.0]
                \figByWidth{2.06*\figw}{0}{fig/eigs1DBCDSN20gamma1p05}{\figw}[0.0][0.0][0.0][0.0]
                \draw[->, thick, red] (13.14,1.8) -- (14.16,1);
                \node[above] at (13.5,1.8) {\textcolor{red}{Spurious eigenvalue}};
            \end{scope}                 
        \end{tikzpicture}
    \end{center}
    \caption{Eigenvalues for the 1D discrete problem~\eqref{eq:discreteFiniteEigenvalueSommerfeld} on the domain $[0,1]$ with a Dirichlet BC at $x=0$ and a Sommerfeld BC at $x=1$
        for $\gamma=-0.95$ (left), $\gamma=-1$ (middle), and $\gamma=-1.05$ (right). 
    }
    \label{fig:eigs1dBCds}
\end{figure}
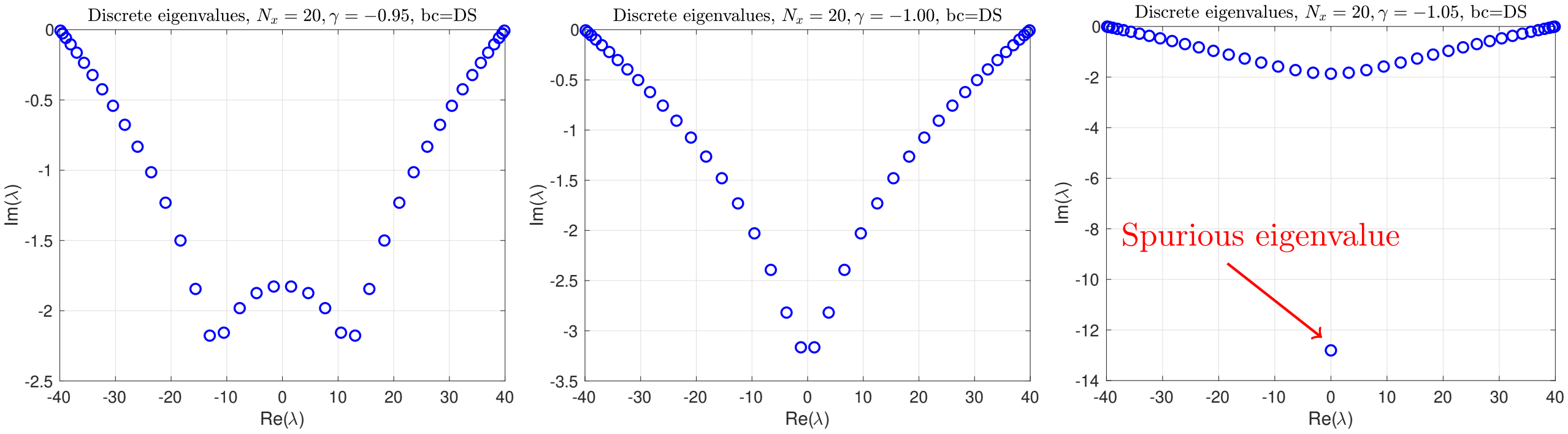
}

{
    \newcommand{\figw}{5.5cm}
    \newcommand{\figh}{4.5cm}
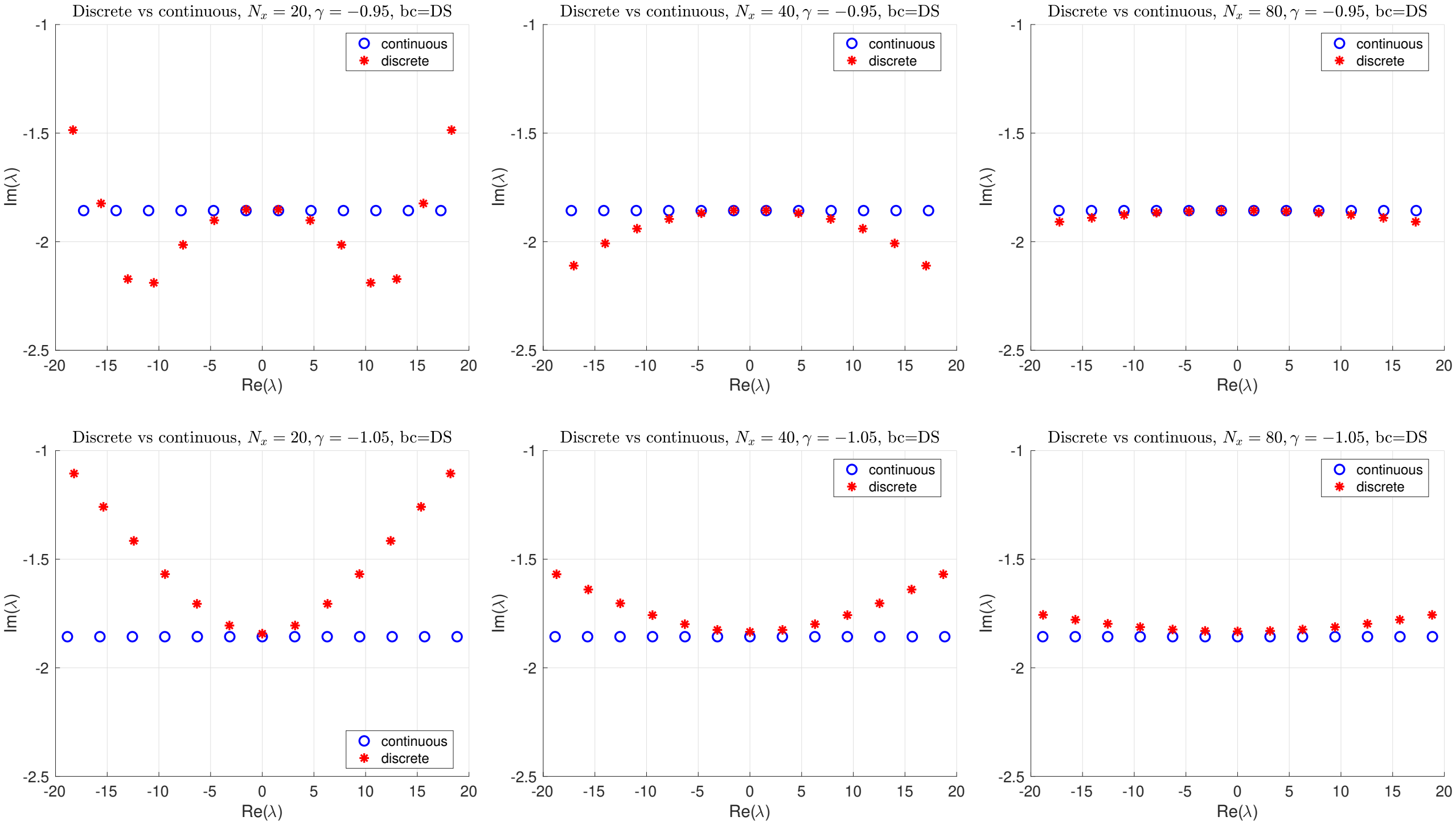
\begin{figure}[htb]
    \begin{center}
        \begin{tikzpicture}
            \useasboundingbox (0,.4) rectangle (3.3*\figw,2.2*\figh);  
            \begin{scope}[yshift=1.1*\figh]
                
                \figByWidth{0.0*\figw}{0}{fig/eigs1DBCdsN20gamma0p95Compare}{\figw}[0.0][-0.0][-0.0][-0.0]
                \figByWidth{1.03*\figw}{0}{fig/eigs1DBCdsN40gamma0p95Compare}{\figw}[0.][0.][0.][0.] 
                \figByWidth{2.06*\figw}{0}{fig/eigs1DBCdsN80gamma0p95Compare}{\figw}[0.][0.][0.][0.] 
            \end{scope} 
            
            \begin{scope}[yshift=0*\figh]
                
                \figByWidth{0.0*\figw}{0}{fig/eigs1DBCdsN20gamma1p05Compare}{\figw}[-0.0][-0.0][-0.0][-0.0]
                \figByWidth{1.03*\figw}{0}{fig/eigs1DBCdsN40gamma1p05Compare}{\figw}[0.][0.][0.][0.] 
                \figByWidth{2.06*\figw}{0}{fig/eigs1DBCdsN80gamma1p05Compare}{\figw}[0.][0.][0.][0.] 
            \end{scope}                 
        \end{tikzpicture}
    \end{center}
    \caption{Convergence of discrete eigenvalues to continuous ones for the 1D discrete problem~\eqref{eq:discreteFiniteEigenvalueSommerfeld} on the domain $[0,1]$ 
   with a Dirichlet BC at $x=0$ and a Sommerfeld BC at $x=1$ for $\gamma=-0.95$ (top row) and $\gamma=-1.05$ (bottom row).
    }
    \label{fig:eigs1dBCdsConvergence}
\end{figure}
}
Figure~\cref{fig:eigenvectors1dBCdr} shows plots of the first $18$ eigenvectors for the case of $N=40$ grid points (there are $80$ eigenvectors in total).
The eigenvectors are roughly similar in form to a problem that uses more traditional Dirichlet or Neumann boundary conditions on the right,  
becoming more oscillatory as the magnitude of $\lambda_n$ increases. 
Note, however, that the eigenvectors tend to grow in magnitude as $x$ increases which can be understood from~\cref{eq:discreteFiniteDomainSommerfeld1dEV}.

{
\newcommand{\figw}{6.5cm}
\newcommand{\figh}{6.0cm}

\begin{figure}[htb]
\begin{center}
\begin{tikzpicture}
  \useasboundingbox (0,.5) rectangle (2.2*\figw,0.95*\figh);  
 \begin{scope}[yshift=0*\figh]
    \figByWidth{0.0*\figw}{0}{fig/eigenvectors/eigvectors1DBCDSN40gamma1fist1to9}{\figw}[0.][0.][0.][0.]
    \figByWidth{1.1*\figw}{0}{fig/eigenvectors/eigvectors1DBCDSN40gamma1fist10to18}{\figw}[0.][0.][0.][0.]
  \end{scope}      

\end{tikzpicture}
\end{center}
\caption{The first few eigenvectors (real and imaginary parts in blue and red, respectively) for the 1D discrete problem~\eqref{eq:discreteFiniteEigenvalueSommerfeld} on the domain $[0,1]$ with a Dirichlet BC on the left and a Sommerfeld BC on the right for $\gamma=-1$ and $N_x=40$.
   }
\label{fig:eigenvectors1dBCdr}
\end{figure}
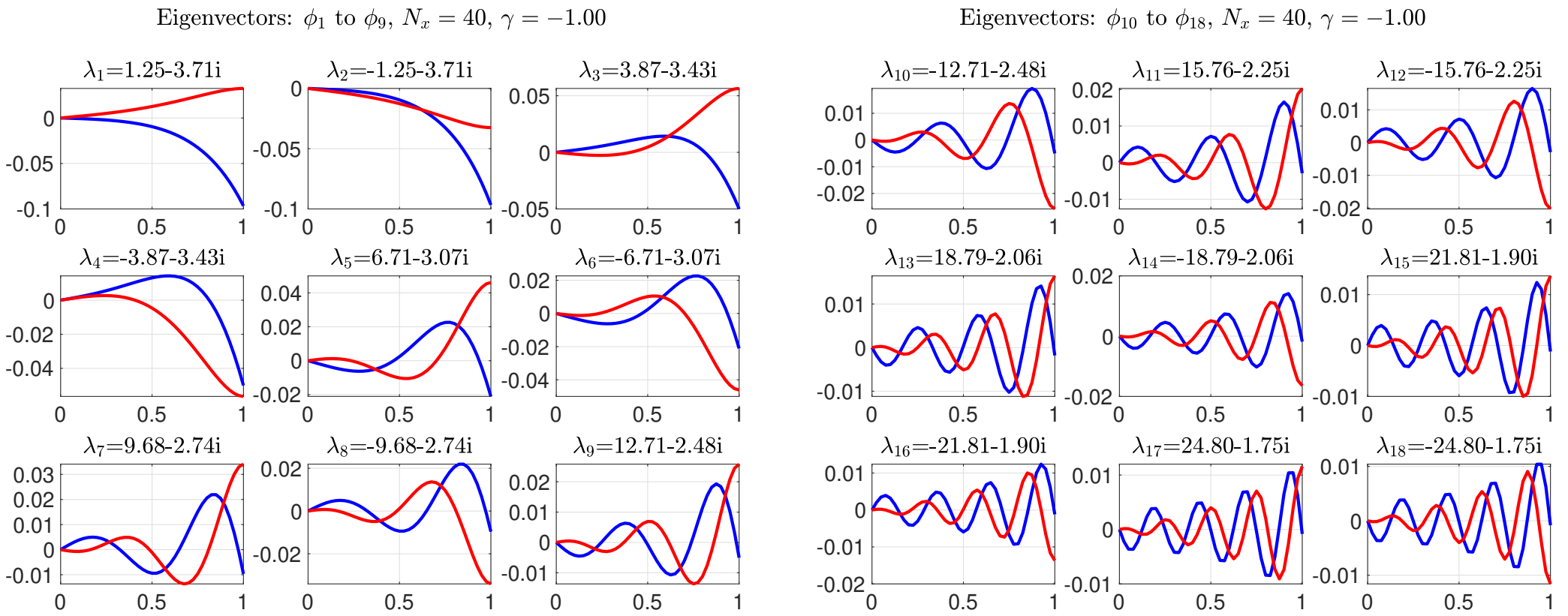
}

\mni
 \textbf{Approximations.} We are interested in the asymptotic behavior of the discrete eigenvalue $\lambda_n$ for large values of $\lambda_n$, especially for the case $\gamma=-1$, since the continuous problem does not have any eigenvalues for this value of $\gamma$. Note that for $|k\Delta x| \ll 1$,
\ba
    \gammat(k) = \gamma \left(1 + \dfrac{1}{8}(k\Delta x)^2 + \mathcal{O}((k\Delta x)^4)  \right).
\ea 
Also, for large $n$ but $|k_n \Delta x| \ll 1$ (well-resolved modes), from~\eqref {eq:discreteRadBCeigEqnIIImplicit} we have (for $\gamma=-1$)
\begin{align} 
k_n \approx \dfrac {n\pi}{L}, \qquad \dfrac{\tilde{\gamma}(k_n) - 1}{\tilde{\gamma}(k_n) + 1} \approx \dfrac{16}{(n\pi\Delta x/L)^2},
\end{align}
so that
\begin{align}
    k_n \approx \dfrac{n\pi}{L}  - \dfrac{i}{2L} \Log \left( \dfrac{16}{(n\pi\Delta x/L)^2} \right).
\end{align}
In addition, when $|k_n\Delta x| \ll 1$, it follows that $\lambda_n\approx k_n$ by the  relation in~\eqref{eq:discreteFiniteDomainSommerfeld1dLambda}, giving the approximations for large values of $\lambda_n$, but well-resolved, as
\shadedBoxWithShadow{align}{blue}{
    \lambda_n \approx \dfrac{n\pi}{L}  - \dfrac{i}{2L} \Log \left( \dfrac{16}{(n\pi\Delta x/L)^2} \right).
}
\subsubsection{Fourth-order accurate approximation}

Now consider the fourth-order accurate approximation
\bse
\label{eq:discreteFiniteEigenvalueSommerfeldOrder4}
\shadedBoxWithShadow{alignat=2}{orange}{
   & \Dpx\Dmx\Bigl( I - \f{\dx^2}{12} \Dpx\Dmx \Bigr) \phi_j = -\lambda^2 \phi_j,                              \quad && j=1,2,\ldots,N,   \label{eq:discreteEigenvalueEqn}\\
   & \phi_0 = 0, \\
   & \Dpx\Dmx\phi_0 = 0, \\
   & i \gamma \lambda \phi_j +  \Dzx\Bigl( I - \f{\dx^2}{6} \Dpx\Dmx \Bigr) \phi_j  = 0,                         \quad && j=N, \label{eq:discreteEigenvalueSFOrder4BC} \\
   & i \gamma \lambda \Dpx\Dmx\phi_j  -  \Dzx( \Dpx\Dmx + 2 \lambda^2) \phi_j  = 0                     \quad && j=N. \label{eq:discreteEigenvalueSFOrder4RBCCBC}
}
\ese
The compatibility condition in~\cref{eq:discreteEigenvalueSFOrder4RBCCBC} is obtained as follows.  Apply the $\Dpx\Dmx$ operator to the left-hand side of the RBC~\cref{eq:discreteEigenvalueSFOrder4BC} to find
\bat
   i \gamma \lambda \Dpx\Dmx\phi_j +  \Dzx( \Dpx\Dmx - \f{\dx^2}{6} (\Dpx\Dmx)^2 ) \phi_j  = 0, \qquad&& j=N.  \label{eq:discreteEigenvalueSFOrder4RBCCBCI}
\eat
Note that~\cref{eq:discreteEigenvalueSFOrder4RBCCBCI} has a wider stencil than desired, 
but from~\cref{eq:discreteEigenvalueEqn} we have
\ba
  \f{\dx^2}{6} (\Dpx\Dmx)^2 \phi_j = 2( \Dpx\Dmx  + \lambda^2 ) \phi_j,  
\ea
which when substituted into~\cref{eq:discreteEigenvalueSFOrder4RBCCBCI} leads to the five-point stencil approximation in~\cref{eq:discreteEigenvalueSFOrder4RBCCBC}.
It can be shown that solutions to~\cref{eq:discreteFiniteEigenvalueSommerfeldOrder4} take the form 
\bse
\ba
   &  \phi_j = A \sin( k x_j ),  \label{eq:phiSFOrder4}
\ea
where $k$ is related to $\lambda$ by (as mentioned in Section~\ref{sec:finiteDomainEigenvalueRaditionBCsDiscreteSecondOrder}, we only need to consider the plus sign case)
\ba
    \lambda = \f{\sin(k\dx/2)}{(\dx/2)} \sqrt{ 1 + \f{1}{3} \sin^2(k\dx/2) } ,  \label{eq:lambdaSFO4}
\ea
\ese
and where we must still satisfy the RBC~\cref{eq:discreteEigenvalueSFOrder4BC}.
Note that if $\phi_j = A \sin( k x_j )$ satisfies the RBC~\cref{eq:discreteEigenvalueSFOrder4BC} it will also satisfy the CBC~\cref{eq:discreteEigenvalueSFOrder4RBCCBC}.
This can be seen by substituting $\phi_j = A \sin( k x_j )$ into~\cref{eq:discreteEigenvalueSFOrder4RBCCBCI}
\ba
    & \Dpx\Dmx\Big[ i \gamma \lambda \phi_j +  \Dzx( I - \f{\dx^2}{6} \Dpx\Dmx ) \phi_j \Big]  
      = \widehat{\Dpx\Dmx} \Big[ i \gamma \lambda \phi_j +  \Dzx( I - \f{\dx^2}{6} \Dpx\Dmx ) \phi_j \Big],   \label{eq:RBC_CBC}
\ea
where $\widehat{\Dpx\Dmx}$ is the Fourier symbol of $\Dpx\Dmx$. 
Note that the term in square brackets in~\cref{eq:RBC_CBC} is just the RBC~\cref{eq:discreteEigenvalueSFOrder4BC}  when $j=N$.
Thus if $\phi_j = A \sin( k x_j )$ satisfies~\cref{eq:discreteEigenvalueSFOrder4BC} it will also satisfy the CBC~\cref{eq:discreteEigenvalueSFOrder4RBCCBC}.

\mni
Substitution of~\cref{eq:phiSFOrder4} and~\cref{eq:lambdaSFO4} into the Sommerfeld RBC~\cref{eq:discreteEigenvalueSFOrder4BC} leads to
\ba
  i \gamma \f{\sin(k\dx/2)}{(\dx/2)} \sqrt{ 1 + \f{1}{3} \sin^2(k\dx/2) } \, \sin(kL)  + \f{\sin(k\dx)}{\dx} \Big(1 + \f{2}{3} \sin^2(k\dx/2) \Big) \, \cos(k L)  = 0 .
\ea
Simplifying and rearranging leads to
\bse
\shadedBoxWithShadow{align}{blue}{
  & \cos(kL) + i \gammat(k) \sin(k L)  = 0, \\
  & \gammat(k) = \gamma  \f{\sqrt{ 1 + \f{1}{3} \sin^2(k\dx/2) }}{1 + \f{2}{3} \sin^2(k\dx/2) }  \f{1}{\cos(k\dx/2)}, 
}
\ese
which has a similar form to the second-order accurate case but with a different formula for $\gammat(k)$.

\mni
 \textbf{Approximations.} Expressions for the asymptotic behavior of the eigenvalues follow a similar procedure as in the second-order accurate case.  For $|k\dx| \ll 1$,
\begin{align}
    \tilde{\gamma}(k) = \gamma\left(1+\dfrac{1}{36}(k\Delta x)^4 + \mathcal{O}\left((k\Delta x)^6 \right)\right).
\end{align}
Consequently, for large $n$ but $|k_n\Delta x| \ll 1$, we have the following approximation for $\lambda_n$ (with $\gamma=-1$)
\shadedBoxWithShadow{align}{blue}{
    \lambda_n \approx k_n \approx \dfrac{n\pi}{L} - \dfrac{i}{2L}\Log \left( \dfrac{72}{(n\pi \Delta x / L)^4}\right).
}
\subsection{Direct solution to a problem with Engquist-Majda RBCs} \label{sec:finiteDomainEigenvalueEMdiscrete}

\subsubsection{Second-order accurate approximation}


A second-order accurate approximation of the eigenvalue problem in~\eqref{eq:finiteEigenvalueEM} is
\bse
\label{eq:discreteEigenvalueEMOrder2}
\shadedBoxWithShadow{align}{orange}{
    & \Dpx\Dmx \phi_j = -\lambda^2 \phi_j,  \quad && j=1,2,\ldots,N, \\
    & \phi_0 = 0,  \label{eq:discreteEigenvalueEMOrder2B}\\
    & i \gamma \lambda \Dzx \phi_N +  \Dpx\Dmx \phi_N = 0. \quad &&   \label{eq:discreteEigenvalueEMOrder2BC}
}
\ese
The discrete solution satisfying the interior equation and Dirichlet BC is the same as that given in~\eqref{eq:discreteFiniteDomainSommerfeld1dEV} and~\eqref{eq:lambdaFromkDiscrete}, but then
%
%
%
%
%
%
applying the EM RBC~\eqref{eq:discreteEigenvalueEMOrder2BC}
gives (using $x_N=L$), 
\ba
    i \gamma \lambda \f{\sin(k\dx)}{\dx} \cos(k L) - \lambda^2 \sin( k L) = 0 . \label{eq:discreteEMRadBC}
\ea
Using $\sin(k\dx) =2 \sin(k\dx/2)\cos(k\dx/2)$ in~\cref{eq:discreteEMRadBC} and dividing by $\lambda^2$ leads to 
\ba
     i \gamma \cos(k\dx/2) \cos(k L) - \sin( k L)  = 0 ,  \label{eq:EmOrder2EigEquation}
\ea
which implies
\bse
\label{eq:discreteEMEigEqn} 
\shadedBoxWithShadow{align}{blue}{
    & e^{2ik L} = \frac{1- \gammat(k)}{1+\gammat(k)},  \\
    & \gammat(k) \eqdef \gamma \cos(k\dx/2).
}
\ese
The formulas for the eigenvalues in~\cref{eq:discreteEMEigEqn}  can be compared to the corresponding ones in~\eqref{eq:discreteRadBCeigEqnIII} and~\eqref{eq:discreteRadBCeigEqnIIIwithStuff} for the discretized problem with 
a Sommerfeld-type condition. 
Solutions to~\cref{eq:discreteEMEigEqn} can also be written in an implicit form as 
\bse
\ba
  & k_n = \f{n\pi}{L} - \f{i}{2 L}\Log\left( \frac{1- \gammat(k_n)}{1+\gammat(k_n)} \right),  \quad n=0,\pm 1, \pm2, \pm 3, \ldots \label{eq:discreteEMEigEqnII} , \\
  & \lambda_n = \f{\sin(k _n\Delta x/2)}{\Delta x/2}.
\ea
\mni
 \textbf{Approximations.} 
Note that
for $k\dx \ll 1$,
\ba
  \gammat(k) =  \gamma \Big( 1 - \f{1}{8} (k\dx)^2 + O( (k\dx)^4 ) \Big).
\ea
Equation~\cref{eq:discreteEMEigEqnII} is in a form that is amenable to an asymptotic analysis for large eigenvalues.
Suppose, that $n$ is large and $|k_n \dx| \ll 1$ and $\gamma=-1$. Then $\lambda_n \approx k_n$ and this gives the approximation
\shadedBoxWithShadow{align}{blue}{
   & \lambda_n \approx \f{n\pi}{L} - \f{i}{2 L}\Log\Big( \frac{16}{(n\pi\dx/L)^2}  \Big) .
}
\ese

\subsubsection{Fourth-order accurate approximation}

Now consider a fourth-order accurate discretization,
\bse
\label{eq:discreteEigenvalueEMOrder4}
\shadedBoxWithShadow{align}{orange}{
    & \Dpx\Dmx(I-\f{\dx^2}{12}\Dpx\Dmx) \phi_j = -\lambda^2 \phi_j,  \quad && j=1,2,\ldots,N, \\
    & \phi_0 = 0,  \label{eq:discreteEigenvalueEMOrder4B}\\
    & \Dpx\Dmx\phi_0 = 0,  \label{eq:discreteFiniteEigenvalueEMOrder4C}\\
    & i \gamma \lambda \Dzx(I-\f{\dx^2}{6}\Dpx\Dmx) \phi_j +  \Dpx\Dmx(I-\f{\dx^2}{12}\Dpx\Dmx) \phi_j = 0, \quad &&  j=N, \label{eq:discreteEigenvalueEMOrder4BC} \\
    & i \gamma \lambda \Dzx(\Dpx\Dmx + 2 \lambda^2)\phi_j  + \lambda^2  \Dpx\Dmx \phi_j  = 0                     \quad && j=N. \label{eq:discreteEigenvalueSFOrder4EMCBC}
}
\ese
The compatibility condition~\eqref{eq:discreteEigenvalueSFOrder4EMCBC} is derived in the same manner as the fourth-order scheme for the problem with a Sommerfeld RBC.
The solution to~\eqref{eq:discreteEigenvalueEMOrder4} takes the form 
\bse
\ba
   &  \phi_j = A \sin( k x_j ),  \label{eq:phiEMOrder4}
\ea
where
\ba
    \lambda = \f{\sin(k\dx/2)}{(\dx/2)} \sqrt{ 1 + \f{1}{3} \sin^2(k\dx/2) } .
\ea
\ese
Substitution of~\cref{eq:phiEMOrder4} into the EM RBC~\cref{eq:discreteEigenvalueEMOrder4BC} leads to
\bse
\ba
  i \gamma \lambda  \f{\sin(k\dx)}{\dx} \Big(1 + \f{2}{3} \sin^2(k\dx/2) \Big) \cos(k L)  -\lambda^2 \sin(kL) = 0.
\ea
\ese
Rearranging gives
\ba
  & i \gammat(k) \cos(k L)  - \sin(kL) = 0, \\
  & \gammat(k) = \gamma \cos(k\dx/2) \f{1 + \f{2}{3} \sin^2(k\dx/2)}{\sqrt{ 1 + \f{1}{3} \sin^2(k\dx/2) } }.
\ea
or,
\bse
\shadedBoxWithShadow{align}{blue}{
&  e^{2ik L} = \frac{1- \gammat(k)}{1+\gammat(k)}, \\
& \gammat(k) = \gamma \cos(k\dx/2) \f{1 + \f{2}{3} \sin^2(k\dx/2)}{\sqrt{ 1 + \f{1}{3} \sin^2(k\dx/2) } },
}
\ese
which is of a similar form to~\cref{eq:EmOrder2EigEquation} but with a different form for $\gammat(k)$.

\mni
 \textbf{Approximations.}
Note that for $k\dx \ll 1$,
\ba
  \gammat(k) = \gamma \Big(1 - \f{1}{36} (k\dx)^4 + O( (k\dx)^6 ) \Big).
\ea
This leads to the approximation with $\gamma=-1$
\shadedBoxWithShadow{align}{blue}{
\lambda_n \approx \f{n\pi}{L} - \f{i}{2 L}\Log\Big( \frac{72}{(n\pi\dx/L)^4}  \Big).  
}

\subsection{A matrix approach for a problem with Engquist-Majda RBCs} \label{sec:finiteDomainEigenvalueEMRBCsMatrix}

Consider again the discrete eigenvalue problem in~\eqref{eq:discreteEigenvalueEMOrder2}
\bse
\label{eq:discreteFiniteEigenvalueEM}
\shadedBoxWithShadow{align}{orange}{
    & \Dpx\Dmx \phi_j = -\lambda^2 \phi_j,  \quad && j=1,2,\ldots,N, \\
    & \phi_0 = 0,  \label{eq:discreteFiniteEigenvalueEMB}\\
    & i \gamma \lambda \Dzx \phi_N +  \Dpx\Dmx \phi_N = 0, \quad &&  x=L. \label{eq:discreteFiniteEigenvalueEMC}
}
\ese
Here, we consider a matrix-based approach to compute the eigenvalues.
The discrete approximation in~\eqref{eq:discreteFiniteEigenvalueEM} forms a quadratic eigenvalue problem.  However, we can linearize it by setting $\varphi_j=-i\lambda \phi_j$ and eliminating the Dirichlet boundary condition in~\eqref{eq:discreteFiniteEigenvalueEMB}, then the system~\eqref{eq:discreteFiniteEigenvalueEM} can be rewritten as
\begin{subequations}
    \label{eq:discreteFiniteEigenvalueEMLinear}
    \begin{align}
        & \varphi_j= -i\lambda  \phi_j, \quad &&  j = 1,2,\dots, N, \\
        & \dfrac{2}{\gamma \Delta x} \big( \phi_{N-1} - 2\phi_N + \phi_{N+1} \big) + \varphi_{N-1}  =  -i\lambda \phi_{N+1}, \label{eq:discreteFiniteEigenvalueEMLinearB}\\
        & \dfrac{-2\phi_1 + \phi_2}{\Delta x^2}  = -i\lambda  \varphi_1, \\
        & \dfrac{\phi_{j-1} - 2\phi_j + \phi_{j+1}}{\Delta x^2}  = -i\lambda \varphi_j, \quad && j = 2,\dots, N,
    \end{align}
\end{subequations}
where~\eqref{eq:discreteFiniteEigenvalueEMLinearB} is derived from the EM RBC in~\eqref{eq:discreteFiniteEigenvalueEMC} and using $\varphi_{N-1}=-i\lambda \phi_{N-1}$.
 This leads to the regular eigenvalue problem
\begin{align}
    \mathbf{A} \boldsymbol{\Psi }= -i\lambda \boldsymbol{\Psi },
\end{align}
where
\begin{align}
\mathbf{A}= \left[ \begin{array}{c|c}
    \mathbf{0}_{N\times (N+1)} & \mathbf{I}_{N\times N} \\
    \hline
    \mathbf{L}_{(N+1)\times (N+1)} & \mathbf{D}_{(N+1) \times N}
    \end{array} \right], \qquad
\boldsymbol{\Psi }= \begin{bmatrix}
        \boldsymbol{\phi }\\
        \boldsymbol{\varphi }
    \end{bmatrix}.
\end{align}
Note that $\boldsymbol{\phi}=[\phi_1,\phi_2,\ldots,\phi_{N+1}]\sp{T}$ is a vector of length $N+1$ while $\boldsymbol{\varphi}=[\varphi_1,\varphi_2,\ldots,\varphi_{N}]\sp{T}$ is a vector of length $N$, and the formulas for $\Lv$ and $\Dv$ are 
\begin{align}
    \mathbf{L} = \dfrac{1}{\Delta x^2} \begin{bmatrix}
        0 & \cdots & 2 \Delta x/\gamma & -4 \Delta x/\gamma & 2 \Delta x/\gamma  \\
        -2 & 1 & 0 & \cdots & 0\\
        1 & -2 & 1 & \cdots & 0\\
        \vdots & \ddots & \ddots & \ddots & \vdots \\
        0 & \cdots & 1 & -2 & 1
    \end{bmatrix}, \qquad
    \mathbf{D} = \begin{bmatrix}
        0 & \cdots & 1 & 0\\
        0 & 0 & \cdots & 0\\
        0 & 0 & \cdots & 0\\
        \vdots & \ddots & \ddots & \vdots \\
        0 & 0 & 0 & 0
    \end{bmatrix}.
\end{align}
This problem has $2N+1$ eigenvalues $\lambda_{m}$ with composite eigenvectors of the form $\boldsymbol{\Psi}_m$. 
Figure \ref{fig:eigs1dBCde} graphs the discrete eigenvalues for different values of $\gamma$
and Figure~\cref{fig:eigenvectors1dBCde}
shows plots of the first $18$ eigenvectors for the case $N=40$. Several observations can be made from these figures.
\begin{itemize}
    \item [$\bullet$] For $\gamma=-1$, the continuous problem only has one eigenvalue $\lambda=0$ with the corresponding eigenfunction $\phi(x)=x$. The equations for the eigenvalues are very similar to the problem~\eqref{eq:finiteEigenvalueSommerfeld}. However, $\gamma$ is now associated with $\cos(\lambda L)$ rather than $\sin(\lambda L)$
    \shadedBoxWithShadow{align}{blue}{
        \gamma\cos(\lambda L) + i   \sin(\lambda L) =0. \label{eq:1dContinuousEigenValueEquationDE}
    }
\item [$\bullet$] The eigenvalues of problem~\eqref{eq:discreteFiniteEigenvalueEM} are very similar to those in the problem~\eqref{eq:discreteFiniteEigenvalueSommerfeld} except for the extra zero eigenvalue. The difference is that the spectra are swapped according to the parameter $\gamma$. The eigenvalues for $|\gamma|<1$ in this problem correspond to those for $|\gamma|>1$ in the previous problem and vice versa.
    
    \item [$\bullet$]  The eigenvectors of this problem also coincide with those of the previous case, as illustrated in Figures~\ref{fig:eigenvectors1dBCdr} and~\ref{fig:eigenvectors1dBCde},  except for the extra mode corresponding  to the zero eigenvalue.
\end{itemize}
{
    \newcommand{\figw}{5.5cm}
    \newcommand{\figh}{5.0cm}
    
    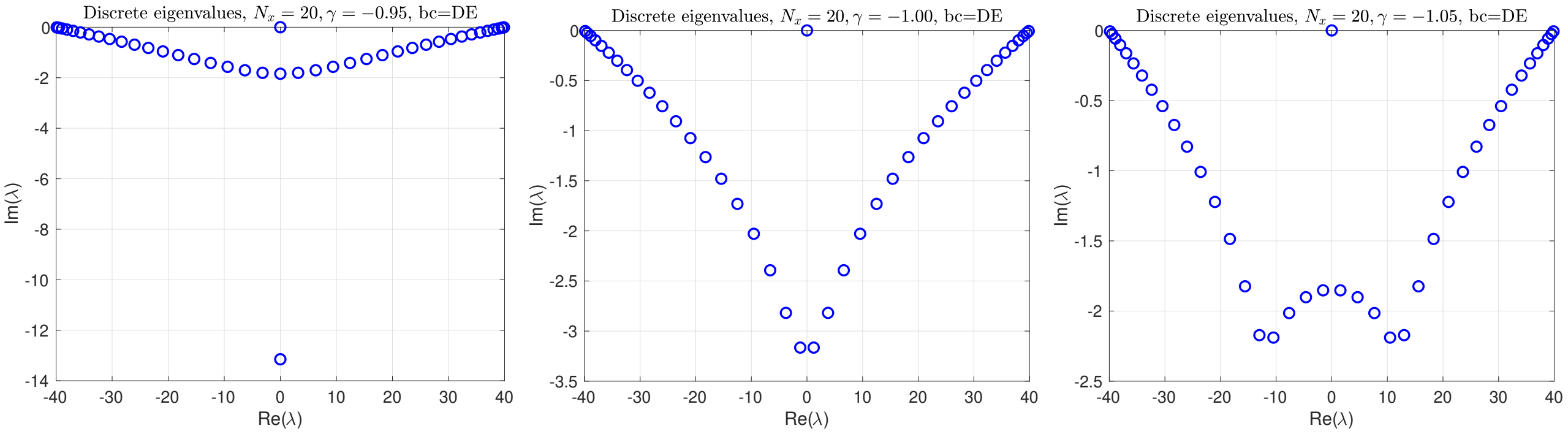
\begin{figure}[htb]
        \begin{center}
            \begin{tikzpicture}
                \useasboundingbox (0,.5) rectangle (3.3*\figw,1*\figh);  
                \begin{scope}[yshift=0*\figh]
                    
                    \figByWidth{0.0*\figw}{0}{fig/eigs1DBCDEN20gamma0p95}{\figw}[0.0][0.0][0.0][0.0]
                    \figByWidth{1.03*\figw}{0}{fig/eigs1DBCDEN20gamma1}{\figw}[0.0][0.0][0.0][0.0]
                    \figByWidth{2.06*\figw}{0}{fig/eigs1DBCDEN20gamma1p05}{\figw}[0.0][0.0][0.0][0.0]
                \end{scope}                 
            \end{tikzpicture}
        \end{center}
        \caption{Eigenvalues for the 1D discrete problem~\eqref{eq:discreteFiniteEigenvalueEM} on the domain $[0,1]$ with a Dirichlet BC on the left and an Engquist-Majda BC on the right.
        }
        \label{fig:eigs1dBCde}
    \end{figure}
    
}

{
    \newcommand{\figw}{7.5cm}
    \newcommand{\figh}{6.7cm}
    
    \begin{figure}[htb]
        \begin{center}
            \begin{tikzpicture}
                \useasboundingbox (0,.5) rectangle (2.1*\figw,0.95*\figh);  
                \begin{scope}[yshift=0*\figh]
                    
                    
                    \figByWidth{0.0*\figw}{0}{fig/eigenvectors/eigvectors1DBCDEN40gamma1fist1to9}{\figw}[0.][0.][0.][0.]
                    \figByWidth{1.05*\figw}{0}{fig/eigenvectors/eigvectors1DBCDEN40gamma1fist10to18}{\figw}[0.][0.][0.][0.]
                \end{scope}      
                
            \end{tikzpicture}
        \end{center}
        \caption{The first few eigenvectors (real and imaginary parts in blue and red, respectively) for the 1D discrete problem~\eqref{eq:discreteFiniteEigenvalueEM} on the domain $[0,1]$ with a Dirichlet BC on the left and an Engquist-Majda BC on the right for $\gamma=-1$ and $N=40$.
        }
        \label{fig:eigenvectors1dBCde}
    \end{figure}
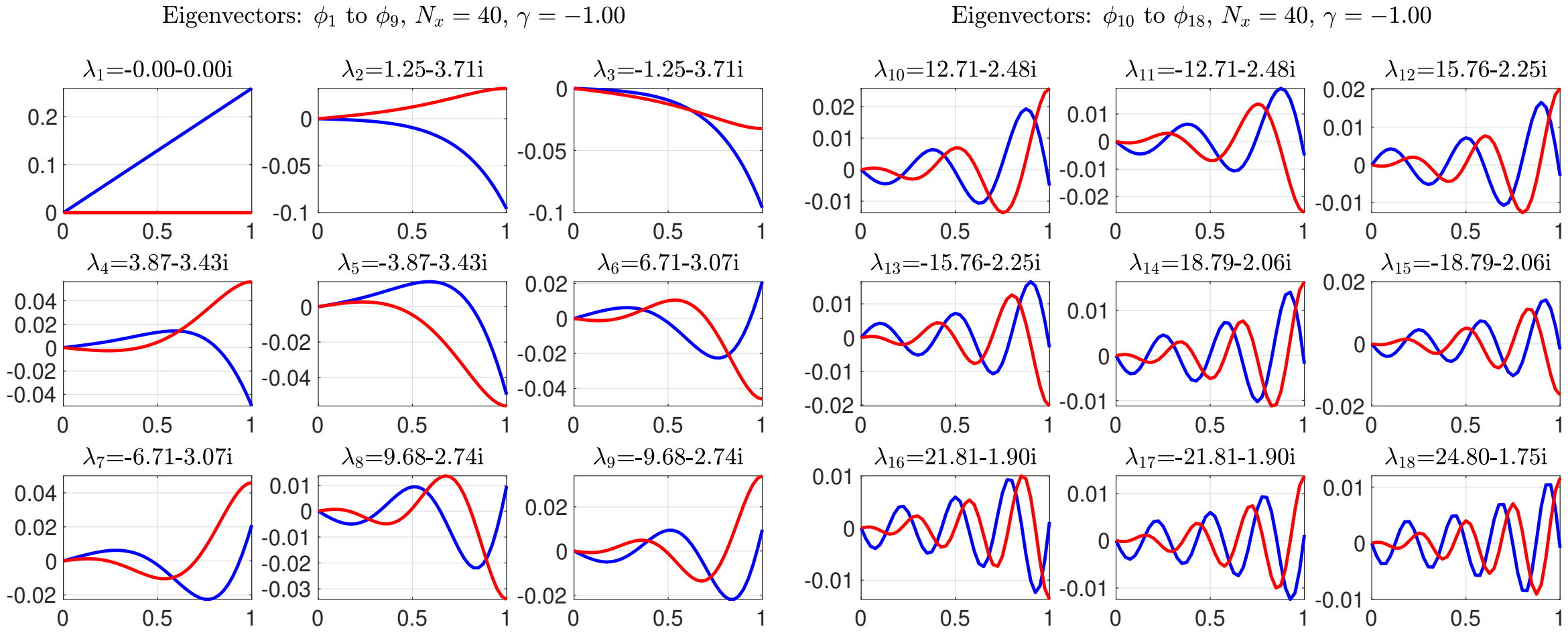
    
}

\newcommand{\gammas}{\gamma_s}

\section{Notes on energy estimates}\label{sec:energyEstimates}

Consider solving the wave equation for problems with damping, 
such as the damping that arises due to radiation boundary conditions.
We use the energy method to show that a certain \textsl{energy} (a non-negative quantity depending on norms of the solution and its derivatives)
is decreasing in time for problems with homogeneous boundary conditions and no forcing, but where the solution is non-zero 
at the radiation boundary.
This allows us to show that the eigenvalue $\nu$ corresponding to an eigenfunction (or eigenvector in the discrete case) must have $\Re(\nu)< 0$.

\newcommand{\Omegas}{\Omega_s}
\subsection{Energy method for the continuous problem}

Consider the continuous IBVP for $w=w(\xv,t)$ (complex valued) on a connected domain $\Omega$,
\bse
\label{eq:WaveProp}
\bat
    & \p_t^2 w = c^2 \Delta w - \gammad(\xv) \p_t w ,        ~&& \xv\in\Omega,              ~~&&t>0, \label{eq:WavePropPDE} \\
    & w(\xv,0) = w_0(\xv), \quad \p_t w(\xv,0) = w_1(\xv),   ~&& \xv\in\Omega ,              &&        \label{eq:WavePropIC} \\
    & w(\xv,t) = 0   ,                                       ~&& \xv\in\p\Omega_d ,  ~~&&t>0, \\
    & a_m w(\xv,t) + \p_n w(\xv,t)  = 0   ,                  ~&& \xv\in\p\Omega_m ,  ~~&&t>0, \\
    & \gammas \, \p_t w(\xv,t) + c\, \p_n w(\xv,t)  = 0   ,  ~&& \xv\in\p\Omegas,  ~~&&t>0, 
\eat
\ese
where we assume, $\gammad(x)\ge 0$, $a_m\ge 0$ and $\gammas >0$.
Here $\p\Omega_d$, $\p\Omega_m$ and $\p\Omegas$ denote the portions of the boundary where the Dirichlet, mixed, or Sommerfeld boundary conditions
are applied.
Define the $L_2$ inner product for scalar or vector functions in the usual way as
\ba
   (f,g) = \int_{\Omega} \bar{f}(\xv) \, g(\xv) \, d\xv, \qquad
   (\fv,\gv) = \int_{\Omega} \bar{\fv}(\xv)^T \, \gv(\xv) \, d\xv.
\ea
To obtain an energy estimate take the inner product of~\cref{eq:WavePropPDE} with $\p_t w$,
\ba
   (\p_t w, \p_t^2 w ) = (\p_t w , c^2 \grad\cdot(\grad w)) - (\p_t w, \gammad(x) \p_t w) ,
\ea
which, upon integration by parts, becomes
\ba
   (\p_t w, \p_t^2 w ) = - (\p_t \grad w , c^2 \grad w) - (\p_t w, \gammad(x) \p_t w) 
      + \int_{\p\Omegas} c^2 \, \p_t \bar{w} \, \p_n w \, dS + \int_{\p\Omega_m} c^2 \, \p_t \bar{w} \, \p_n w \, dS .
\ea
Substituting the boundary conditions leads to
\ba
   (\p_t w, \p_t^2 w ) = - (\p_t \grad w , c^2 \grad w) - \| \sqrt{\gammad} \p_t w\|^2 
      -  \int_{\p\Omegas} c \, \gammas \, \p_t \bar{w} \, \p_t w \, dS -  \int_{\p\Omega_m}  a_m  c^2 \, \p_t \bar{w} \, w \,  dS .
      \label{eq:waveIBP1}
\ea
Adding~\cref{eq:waveIBP1} to the complex conjugate of~\cref{eq:waveIBP1} and re-arranging terms gives
\ba
 \p_t \Big\{ \| \p_t w \|^2 +  \| c \grad w\|^2 + \int_{\p\Omega_m}  a_m c^2 \,  |w|^2 \, dS \Big\} =  - 2 \| \sqrt{\gammad} \p_t w\|^2 
    - 2 \int_{\p\Omegas} c  \, \gammas \, |\p_t w|^2 \, dS  .
    \label{eq:waveEEa}
\ea
Define the non-negative quantity $\Ec(t)$ (called the \textsl{energy}) to be 
\ba
  \Ec(t) \eqdef \| \p_t w \|^2 + \| c \grad w\|^2  + \int_{\p\Omega_m}  a_m c^2 \,  |w|^2 \, dS ,
\ea
and then~\cref{eq:waveEEa} becomes 
\ba
 \p_t \Ec  =  - 2 \| \sqrt{\gammad} \p_t w\|^2 
    - 2 \int_{\p\Omegas}  c  \, \gammas \, |\p_t w|^2 \, dS  .
     \label{eq:waveEEdot}
\ea
The terms on the right-hand side of~\cref{eq:waveEEdot} are less than or equal to zero 
and thus $\Ec(t)$ is non-increasing in time.
Integrating~\cref{eq:waveEEdot} in time implies 
\ba
  \Ec(t) = \Ec(0) - 2 \int_{0}^t  \| \sqrt{\gammad} \p_t w\|^2 \, dt 
        - 2 \int_{0}^t  \int_{\p\Omegas}  c \, \gammas \,|\p_t w|^2 \, dS \, dt .
\label{eq:waveEnergyEstimate}        
\ea
The energy strictly decreases towards zero when the bulk damping term involving $\gammad$ or the Sommerfeld boundary condition term is non-zero.

Suppose the eigenvalue problem corresponding to~\cref{eq:WaveProp} has an eigenfunction $\phi(\xv)$ with eigenvalue $\nu$. Then
$w(\xv,t) = e^{\nu t} \phi(\xv)$ is a solution to~\cref{eq:WaveProp} with initial conditions $w(\xv,0)=\phi(\xv)$ and $\p_tw(\xv,0)=\nu\phi(\xv)$.
The energy for this solution is (using $|e^{\nu t}| = e^{\Re(\nu) t}$)
\ba
   \Ec(t) = e^{2 \Re(\nu) t} \left\{ \| \nu \phi\|^2 + \| c \grad \phi \|^2  + \int_{\p\Omega_m}  a_m c^2 \,  |\phi|^2 \, dS  \right\} .
\ea
Since $\Ec(t)$ is non-increasing, it follows that $\Re(\nu)$ must be less than or equal to zero, 
and strictly less than zero if $\phi(\xv)$ is nonzero on the Sommerfeld boundary.
Note that with a Sommerfeld-type RBC or Engquist-Majda RBC there can be eigenmodes with $\nu=0$. 
The energy for these eigenmodes will not decay.

\subsection{Energy method for the semi-discrete problem in one dimension}

Consider the IBVP for the wave equation on the unit interval $x\in[0,1]$ with a Sommerfeld condition at $x=0$
and Dirichlet boundary condition at $x=1$.
We  discretize this problem using a method-of-lines approach.
By using an energy argument we can show that all eigenvalues $\nu$, of the corresponding discrete eigenvalue problem,
must satisfy $\Re(\nu) < 0$ (without actually explicitly finding the eigenvalues).

Discretizing to second-order accuracy in space and keeping time continuous gives the method-of-lines approximation
for $U_j(t)$ and $V_j(t)$, 
\bse
\label{eq:wave1dMOL}
\bat
  &  \f{d}{dt} V_j = c^2 \Dpx\Dmx U_j - \gamma_{d,j} V_j,  \quad && j=0,1,\ldots,N-1,  \label{eq:Wave1Dv} \\
  &  \f{d}{dt} U_j = V_j,               \quad && j=-1,0,1,\ldots,N, \\
  &  \gammas V_0 - c \Dzx U_0 = 0,                                  \label{eq:Wave1Ds} \\
  &  U_N = 0 .
\eat
\ese
The Sommerfeld condition~\cref{eq:Wave1Ds} can be used to solve for $U_{-1}$,
\ba
   U_{-1} = U_{1} - \f{2\gammas\dx}{c} V_0, 
\ea
which can be used to eliminate the ghost point value in~\cref{eq:Wave1Dv},
\ba
   \f{d}{dt} V_0 = c^2 \f{ 2 U_0 - 2 U_1}{\dx^2} - \f{2 \gammas c}{\dx} V_0 - \gamma_{d,0} V_0 .
\ea
The Dirichlet boundary condition can be used to eliminate the values at $j=N$. 
Whence~\cref{eq:wave1dMOL} can be written in matrix-vector form as
\ba
  \Mv \f{d}{dt} \Vv + \Bv \Vv + \Av \Uv =0, \label{eq:wave1dVectorEqn}
\ea
where $\Uv=[U_0, U_1, \ldots, U_{N-1}]^T$,  $\Vv=[V_0, V_1, \ldots, V_{N-1}]^T$,
\bse
\ba
   \Mv = \begin{bmatrix}
          \half &   &   &   &  \\
                & 1 &   &   &  \\
                &   & 1 &   &  \\
                &   &   &\ddots &  \\
                &   &   &   &  1 \\
        \end{bmatrix},
    \qquad 
    \Av = \f{c^2}{\dx^2}
        \begin{bmatrix}
             1  & -1  &   &   &  \\
             -1 & 2  & -1  &   &  \\
                & \ddots  &\ddots & \ddots  & \\
                &   & -1 &  2 & -1  \\
                &   &   & -1  &  2 \\
        \end{bmatrix},  
\ea
and
\ba
    \Bv = 
        \begin{bmatrix}
              \f{\gammas c}{\dx}+\f{\gamma_{d,0}}{2} &   &   &   &  \\
                & \gamma_{d,1}&   &   &  \\
                &   & \gamma_{d,2} &   &  \\
                &   &   &\ddots &  \\
                &   &   &   &  \gamma_{d,N-1} \\
        \end{bmatrix}.
\ea
\ese
The mass matrix $\Mv$ is symmetric and positive definite (SPD). 
The stiffness matrix $\Av$ is also SPD, while the damping matrix $\Bv$ is symmetric positive semi-definite (or SPD if 
all diagonal terms in $\Bv$ are positive).
Note that $\Mv$ was introduced to symmetrize the stiffness matrix.
To get an energy estimate, apply $\Vv^*$ to~\cref{eq:wave1dVectorEqn} giving
\ba
  \Vv^* \Mv \f{d}{dt} \Vv + \Vv^* \Bv \Vv + \Vv^* \Av \Uv =0. \label{eq:wave1dVectorEqnII}
\ea
Adding~\cref{eq:wave1dVectorEqnII} to its complex conjugate gives
\ba
\f{d}{dt}\left\{ \Vv^* \Mv \Vv + \Uv^* \Av \Uv  \right\} = -2 \Vv^* \Bv \Vv,  \label{eq:wave1dEE}
\ea
where the non-negative energy $\Ec$ is
\ba
  \Ec(t) \eqdef \Vv^* \Mv \Vv + \Uv^* \Av \Uv . 
\ea
From~\cref{eq:wave1dEE}, $\Ec(t)$ is non-increasing in time and decreasing when $\Vv^* \Bv \Vv >0$.

\mni
Now suppose $\phi_j$ is an eigenvector with eigenvalue $\nu$. 
Let $\Phiv=[\phi_0, \phi_1, \ldots, \phi_{N-1}]^T$ , 
then $\Uv = e^{\nu t} \Phiv$
is a solution to~\cref{eq:wave1dMOL} with energy
\ba
   \Ec(t) = e^{2 \Re(\nu) t} \left\{ |\nu|^2 \Phiv^* \Mv \Phiv + \Phiv^* \Av \Phiv  \right\} . 
\ea
Suppose that $\Re(\nu)\ne 0$, then since $\Ec(t)$ decays in time, it follows that $\Re(\nu) < 0$.
However, if $\Re(\nu)=0$, then the energy in that mode does not change.




	\section{Conclusions}
	In this note, we considered various eigenvalue problems involving the Laplacian operator on infinite and semi-infinite domains. It was found that in some cases the spectrum was the whole real line, lower/upper half plane, or the spectrum was the empty set.
	 We also studied the corresponding problems on truncated domains using radiation boundary conditions. In these cases, the spectrum was found to be discrete or sometimes the eigenvalues are located at infinity.
	 Discretized versions of the truncated domain problems were also studied. Here the spectrum was always discrete and generally as the size of the truncated domain gets bigger, spectrum approaches those of the infinite domain problems. 
\bibliographystyle{elsart-num}
\bibliography{journal-ISI,ngan,henshaw,helmholtz}

\begin{thebibliography}{1}
\expandafter\ifx\csname url\endcsname\relax
  \def\url#1{\texttt{#1}}\fi
\expandafter\ifx\csname urlprefix\endcsname\relax\def\urlprefix{URL }\fi

\bibitem{StraussBook2007}
W.~A. Strauss, Partial differential equations: an introduction, 2nd Edition,
  Wiley, United States of America, 2008.

\bibitem{Haberman}
R.~Haberman, Elementary Applied Partial Differential Equations, Prentice-Hall,
  1983.

\bibitem{EngquistMajda}
B.~Engquist, A.~Majda, Absorbing boundary conditions for the numerical
  simulation of waves, Mathematics of Computation 31~(139) (1977) 629--651.
\newline\urlprefix\url{http://www.jstor.org/stable/2005997}

\end{thebibliography}

\end{document}